\documentclass[11pt,a4paper]{article}
\usepackage[T1]{fontenc}
\usepackage[utf8]{inputenc}
\usepackage{lmodern}
\input{glyphtounicode}
\usepackage{amsmath,amssymb,amsthm,mathtools}
\usepackage[a4paper,margin=23.5mm]{geometry}
\usepackage{needspace,etoolbox,xurl}
\usepackage{tikz}
\usetikzlibrary{arrows.meta,calc}
\definecolor{ink}{HTML}{19374B}
\definecolor{sea}{HTML}{087F83}
\definecolor{clay}{HTML}{BA542C}
\usepackage{microtype}
\usepackage[hidelinks,unicode,hyperfootnotes=false,bookmarksnumbered]{hyperref}
\hypersetup{pdftitle={Branched Covers of Spheres and Exceptional Sets of Codimension Four},
  pdfauthor={Ti Ren Huang, Bian Yao Kai, Jia jie Zheng},pdflang={en},
  pdfkeywords={branched coverings, topological manifolds, PL structures, Kirby-Siebenmann class}}
\hypersetup{bookmarksopen,bookmarksopenlevel=1,bookmarksdepth=3}
\allowdisplaybreaks[1]
\theoremstyle{plain}

\newtheorem{theorem}{Theorem}[section]
\newtheorem{lemma}[theorem]{Lemma}
\newtheorem{proposition}[theorem]{Proposition}
\newtheorem{corollary}[theorem]{Corollary}
\numberwithin{equation}{section}
\BeforeBeginEnvironment{theorem}{\Needspace{5\baselineskip}}
\BeforeBeginEnvironment{lemma}{\Needspace{4\baselineskip}}
\BeforeBeginEnvironment{proposition}{\Needspace{4\baselineskip}}
\BeforeBeginEnvironment{corollary}{\Needspace{4\baselineskip}}
\BeforeBeginEnvironment{proof}{\Needspace{3\baselineskip}}

\newcommand{\RR}{\mathbb R}
\newcommand{\ZZ}{\mathbb Z}
\newcommand{\Sp}{\mathbb S}
\newcommand{\FF}{\mathbb F}
\newcommand{\Int}{\operatorname{int}}
\newcommand{\ord}{\mathcal{O}}
\newcommand{\sd}{\operatorname{sd}}
\newcommand{\id}{\mathrm{id}}
\newcommand{\sgn}{\operatorname{sgn}}

\newcommand{\lk}{\operatorname{lk}}
\newcommand{\relint}{\operatorname{relint}}

\newcommand{\rk}{\operatorname{rank}}

\newcommand{\sym}{\mathfrak S}
\theoremstyle{definition}
\newtheorem{definition}[theorem]{Definition}
\newtheorem{remark}[theorem]{Remark}
\newtheorem*{shortremark}{Remark}
\newcommand{\paperdoi}[1]{\href{https://doi.org/#1}{DOI: \nolinkurl{#1}}}

\makeatletter
\renewcommand{\section}{\@startsection{section}{1}{0pt}%
  {-3.1ex plus -1ex minus -.3ex}{1.65ex plus .3ex}%
  {\centering\normalfont\large\scshape}}
\renewcommand{\subsection}{\@startsection{subsection}{2}{0pt}%
  {-2.5ex plus -.6ex minus -.3ex}{-0.6em}%
  {\normalfont\normalsize\bfseries}}
\renewcommand{\@seccntformat}[1]{\csname the#1\endcsname.\enspace}
\let\paper@subsection\subsection
\renewcommand{\subsection}[1]{\paper@subsection[#1]{#1.}}
\renewenvironment{abstract}{\small\begin{list}{}{\setlength{\leftmargin}{1.5em}%
  \setlength{\rightmargin}{1.5em}\setlength{\listparindent}{1em}%
  \setlength{\parsep}{0pt}}\item\relax\textsc{Abstract.}\enspace}%
  {\end{list}\par\smallskip}

\renewcommand{\@maketitle}{%
  \newpage\null\vskip .5em%
  \begin{center}%
    {\Large\bfseries\@title\par}%
    \ifx\@author\@empty\else
      \vskip 1.5em%
      {\normalsize\lineskip .5em\begin{tabular}[t]{c}\@author\end{tabular}\par}%
    \fi
  \end{center}%
  \par\vskip .2em}

\makeatother
\title{Branched Covers of Spheres and\\Exceptional Sets of Codimension Four}
\author{ Bian Yao Kai$^1$, Jia jie Zheng$^2$\\[0.6em]
\small $^1$School of Mathematical Sciences, East China Normal University, Shanghai 200241, China\\
\small $^2$School of Science, Zhejiang Sci-Tech University, Hangzhou 310018, China\\
[0.3em]
\footnotesize E-mail: 
\href{mailto:bianyaokai0322@163.com}{bianyaokai0322@163.com}\quad
\href{mailto:17770269983@163.com}{17770269983@163.com}.}
\date{}

\begin{document}

\maketitle

\begin{abstract}
We prove that every nonempty closed oriented topological
$n$-manifold $M$, $n\ge4$, admits a branched covering
$f:M\to\Sp^n$, answering Question~31 of Heinonen and Semmes.
We can choose $f$ piecewise linear (PL) off a finite
polyhedron $A$ of pure dimension $n-4$ in its singular set,
with $f(A)$ a single $(n-4)$-simplex $\Sigma$.
If $M$ admits no PL structure, both dimension bounds are sharp.

Suppose $M=X^4\times N$ has connected factors, $N$ is PL,
and $X$ has nonzero Kirby--Siebenmann class. We can take
$A=f^{-1}(\Sigma)=\{a\}\times N$, minimizing all mod-two
\v{C}ech Betti numbers among closed sets with PL complement.
For $N=\Sp^d$, $d\ge1$, one subdivision of $\Sigma$ suffices
for every degree $8m$, $m\ge1$, with maximum local degree eight.

For connected $M$ and $D=\deg f\ge2$, we can realize arbitrary
partitions of $D$ by local degrees over finitely many prescribed
points outside $\Sigma$ and obtain full symmetric monodromy,
keeping $f$ fixed over a neighborhood of $\Sigma$.
\end{abstract}

{\raggedright\noindent\textit{Keywords.} Branched coverings, topological manifolds,
piecewise linear structures, Kirby--Siebenmann class, monodromy.\par}
\par\smallskip
\noindent\textit{2020 Mathematics Subject Classification.} 57M12, 57Q15, 57N65.

\section{Introduction}\label{sec:intro}

Alexander's theorem~\cite{Alex} gives a branched covering of
$\Sp^n$ by any closed oriented triangulable $n$-manifold. In
1997 Heinonen and Semmes~\cite[Question~31]{HS} asked
whether every closed oriented topological $n$-manifold, $n\ge4$,
admits such a covering. See also the survey of David, Pankka
and Tyson~\cite[Section~9]{DPT}.

In dimension four Piergallini and Zuddas~\cite[Theorem~2.3]{PZ}
constructed a fourfold branched covering for every closed connected
oriented topological four-manifold, using a piecewise linear (PL)
structure off one point. In dimension five every closed oriented
manifold admits a simplicial triangulation~\cite[Final remarks, (b)]{DFL}.
In each dimension $n\ge6$, however, there are closed oriented
manifolds with no such triangulation, by Manolescu's disproof of
the triangulation conjecture~\cite[Corollary~1.3]{ManTri}, \cite[Section~2]{Man}.

We answer Question~31 in the affirmative. To see how to dispense
with the triangulation, recall that Alexander colors the barycenters
by simplex dimension. This gives a map to $\Delta^n$ taking each
open $n$-simplex of the subdivision affinely and bijectively onto
$\Int\Delta^n$. The sign on that simplex selects one of the two
copies of $\Delta^n$ in the double $\Sp^n$.

For $n\ge5$ we construct $p:M\to\Delta^n$ directly. To lift $p$
to the double it suffices that $p$ be continuous with finite
fibers, that $p^{-1}(\Int\Delta^n)$ be dense, and that the
local degree there be nonzero with locally constant sign.
Choosing the copy according to this sign makes the local degree
positive over both interiors. A nearby interior value then
computes the local degree on the common boundary
(Lemma~\ref{degree}).

A triangulation of a closed manifold gives a PL structure
only when all vertex links are PL spheres. Even when $M$ admits
no PL structure, we can make the covering PL off a set of
codimension four. We determine how small this set can be and,
for connected $M$, which fibers we can prescribe away from its image.

Let $M$ and $Y$ be oriented manifolds of the same dimension,
both without boundary. As in Heinonen and Semmes~\cite[after Question~27]{HS}, a \emph{branched covering} $f:M\to Y$
is a continuous, open, discrete surjection with local degree $i(x,f)>0$
at every $x\in M$.
Following Piergallini and Zuddas~\cite[Section~2]{PZ}, we call
$S_f=\{x\in M:f\text{ is not a local homeomorphism at }x\}$
the \emph{singular set} of $f$ and $B_f=f(S_f)\subset Y$ its
\emph{branch set}. The points of $B_f$ are the \emph{branch values}.

We use the definition of a PL branched covering given
in~\cite[Definition~1.1]{PZ} for manifolds with boundary. We
take local degrees in the interiors and give the boundaries
their induced orientations.

All manifolds are Hausdorff and second countable. A closed
manifold is compact and has empty boundary. We give $\Sp^n$
its standard PL structure. We write $\Int$ and $\relint$ for
interior and relative interior. A PL map is locally piecewise
linear in PL charts. By an embedded finite polyhedron we mean a
subset homeomorphic to the realization of a finite simplicial
complex. The triangulation is intrinsic, and the embedding need
not be locally flat.

\Needspace{6\baselineskip}
\pdfbookmark[2]{Theorem 1.1. The covering and its exceptional set}{map.main}%
\begin{theorem}\label{main}
Let $M$ be a nonempty closed oriented topological $n$-manifold,
$n\ge4$. There exist a branched covering
\[
                        f_0:M\longrightarrow\Sp^n
\]
and an embedded finite polyhedron $A\subset S_{f_0}$ of pure dimension
$n-4$ with the following properties.
\begin{enumerate}
\item There is a PL structure on $M\setminus A$ with respect to
which $f_0|_{M\setminus A}$ is PL. This structure admits a
compatible locally finite triangulation.
\item The image $\Sigma=f_0(A)$ is a closed PL $(n-4)$-simplex.
The full inverse image $C=f_0^{-1}(\Sigma)$ has a finite
triangulation of pure dimension $n-4$ in which $A$ is a subcomplex
and $f_0|_C$ is a non-degenerate simplicial map onto $\Sigma$.
\item If $\tau$ is an $(n-4)$-simplex of $A$, then $i(x,f_0)=4$
for every $x\in\relint\tau$.
\end{enumerate}
If $M$ admits a PL structure, one may alternatively take $f_0$ to
be PL on $M$ and $A=\Sigma=C=\varnothing$, omitting the conditions
on dimensions and simplices.
\end{theorem}

Since the coloring can identify distinct simplices, $C$ may
strictly contain $A$. Deleting $\Sigma$ removes all of $C$,
including points of $C\setminus A$ where $f_0$ is already PL.
The local degree in \textup{(3)} is taken in $M$.

\Needspace{5\baselineskip}
\pdfbookmark[2]{Why the exceptional set has codimension four}{map.idea}%
For $n\ge5$ we cut $M$ into faces so that every face of
dimension at least five is a ball (Proposition~\ref{decomp}).
Once we have compatible maps on the four-faces, we can extend
them by coning. A distinguished point in a four-face then gives
a segment in a five-face, a triangle in a six-face, and an
$(n-4)$-simplex for each chain of dimensions $4,5,\ldots,n$.

Remove a collar from a four-face with $r$ boundary components.
The remaining piece admits a fourfold branched covering of
$\Sp^4$ minus $r$ open balls, PL off a point of local degree four.
Triangulate the collar using the given triangulation of the lower
faces at one end and making the boundary covering simplicial and
non-degenerate at the other. Since a non-degenerate simplicial map
preserves barycentric colors, the coloring matches both boundary maps.

Why does the local degree remain four? We put the distinguished
value on a common facet of two four-simplices. The coloring folds
them together, and the lift to the double separates them again.
Along each open $(n-4)$-simplex of $A$ the covering is thus locally
the original fourfold covering times the identity in the cone
parameters (see \eqref{pl:model}). We arrange that the coloring
sends the distinguished values to the same point. All these
simplices then map onto a single simplex $\Sigma$.

Can one lower either of the two dimensions in Theorem~\ref{main}?
Write $\dim$ for covering dimension, with $\dim\varnothing=-1$.
For a branched covering $f:M\to\Sp^n$ and a closed subset
$E\subset\Sp^n$, consider the restriction
\begin{equation}\label{restricted}
 f:M\setminus f^{-1}(E)\longrightarrow\Sp^n\setminus E .
\end{equation}
We say that $(f,E)$ satisfies the PL condition if $M\setminus f^{-1}(E)$
admits a PL manifold structure for which \eqref{restricted} is PL.

\Needspace{6\baselineskip}
\pdfbookmark[2]{Theorem 1.2. Sharpness of the dimension bound}{map.233}%
\begin{theorem}\label{optimal}
Suppose $M$ is as in Theorem~\ref{main} and admits no PL structure.
If $P$ is a closed subset of $M$ with PL complement, then
$\dim P\ge n-4$. If, in addition, $f:M\to\Sp^n$ is a branched
covering whose restriction to $M\setminus P$ is PL for some such
structure, then $\dim(S_f\cap P)\ge n-4$. In particular, if
$(f,E)$ satisfies the PL condition, then
\begin{equation}\label{lower}
       n-4\le \dim\bigl(S_f\cap f^{-1}(E)\bigr)
           \le \dim\bigl(B_f\cap E\bigr)\le \dim E .
\end{equation}
All these bounds are attained simultaneously for $P=A$ and
$(f,E)=(f_0,\Sigma)$.

For arbitrary $M$ as in Theorem~\ref{main}, let $P$ range over
the closed subsets of $M$ with PL complement and let $(f,E)$ range
independently over the pairs satisfying the PL condition. Then
\begin{equation}\label{minimum}
  \min_P\dim P=\min_{f,E}\dim E=
  \begin{cases}
  -1,&M\text{ admits a PL structure},\\
  n-4,&M\text{ admits no PL structure}.
  \end{cases}
\end{equation}
\end{theorem}

The obstruction to a PL structure also detects the topology of
the exceptional set. If $\beta\in H^j(M;\FF_2)$ vanishes on a
closed set $K$, its Poincar\'e dual can be represented in
$M\setminus K$. When this complement is PL, the Kirby--Siebenmann
class $\kappa(M)$ vanishes there, so $\kappa(M)\smile\beta=0$.
On the product below every nonzero class pulled back from $N$
has nonzero cup product with $\kappa(M)$. Hence $K$ must carry
all the cohomology of $N$, and one copy of $N$ suffices.

\Needspace{6\baselineskip}
\pdfbookmark[2]{Theorem 1.3. Cohomology of exceptional sets}{map.265}%
\begin{theorem}\label{product}
Let $X$ be a closed connected oriented topological four-manifold
with nonzero Kirby--Siebenmann class $\kappa(X)$ and let $N$ be
a closed connected oriented PL $d$-manifold. Put $M=X\times N$
and $n=d+4$. Write $p_2:X\times N\to N$ for the second projection.
For every closed $K\subset M$ with PL complement we have an
injection of graded algebras
\[
 (p_2|_K)^*:H^*(N;\FF_2)\hookrightarrow\check H^*(K;\FF_2).
\]
In particular, writing $b_j(N)$ for the mod-two Betti numbers, we have
\begin{equation}\label{product:lower}
              \dim_{\FF_2}\check H^j(K;\FF_2)\ge b_j(N),\qquad 0\le j\le d .
\end{equation}
For any $a\in X$ the covering in Theorem~\ref{main} can be chosen so that
\begin{equation}\label{product:fiber}
       A=C=f_0^{-1}(\Sigma)=S_{f_0}\cap f_0^{-1}(\Sigma)=\{a\}\times N .
\end{equation}
The projection $p_2$ identifies $C$ with $N$. Thus equality holds
in \eqref{product:lower} for $K=C$ in all degrees at once.
\end{theorem}

More generally, for a closed oriented $n$-manifold $M$ and any
closed $K\subset M$ with PL complement, Lemma~\ref{ks:cup} gives
\[
 \dim_{\FF_2}\check H^j(K;\FF_2)\ge
 \rk\bigl(\kappa(M)\smile-:H^j(M;\FF_2)\longrightarrow H^{j+4}(M;\FF_2)\bigr)
\]
for $0\le j\le n-4$.

For example, let $X$ be Freedman's $E_8$ four-manifold and
$N=\mathbb T^d$. Cup product with $\kappa(M)$ carries the
classes from the torus injectively to the summand with
$X$-degree four and kills the summands of positive $X$-degree.
Thus the rank is $\binom{d}{j}$. In \eqref{product:fiber}
we have $\dim_{\FF_2}\check H^j(C;\FF_2)=\binom{d}{j}$ for
$0\le j\le d$.

How does $C=\{a\}\times N$ constrain the degree? Berstein
and Edmonds~\cite[Theorem~2.5]{BE} proved that the degree of
a branched covering from a closed connected oriented manifold
onto a sphere is at least the rational cup length of the source.
Since $C=f_0^{-1}(\Sigma)$, its triangulation lets us count
the sheets over $\Sigma$ directly.

For a branched covering $f$ of a closed oriented manifold onto
a connected closed oriented manifold, the local degrees in each
fiber sum to $\deg f$. For a disconnected source we take the sum
of the fundamental classes of its components, so the degrees add.
Each fiber is finite and $1\le i(x,f)\le\deg f$. Put
\[
                         I(f)=\max_x i(x,f).
\]
By the local criterion following \eqref{degreefacts},
$x\in S_f$ if and only if $i(x,f)\ge2$.

Fix $X,N$ as in Theorem~\ref{product}, with $d\ge1$, and $a\in X$.
For the lower bounds let $\Sigma\subset\Sp^{d+4}$ be any PL
$d$-simplex and $T$ any finite subdivision of $\Sigma$. Denote
by $\mathcal B(N,T)$ the class of branched coverings
$f_0:X\times N\to\Sp^{d+4}$ satisfying \eqref{product:fiber}
and the conditions of Theorem~\ref{main}, with $T$ in place of
$\Sigma$ in \textup{(2)}. Thus $A=C=\{a\}\times N$,
$f_0|_C$ is simplicial and non-degenerate over $T$, and the
ambient local degree is four on each open $d$-simplex of $C$.
The triangulation of $C$ may vary.

For the existence and sharpness assertions we fix the following
standard simplex. Write $\Delta^j$ for a $j$-simplex and realize
$\Sp^{d+4}$ as the double of $\Delta^4\times\Delta^d$ along its
boundary. Take $\Sigma=\{b\}\times\Delta^d$, where $b$ is a vertex
of $\Delta^4$ (Section~\ref{sec:products}).

Consider $N=\Sp^1$. The endpoints of an unsubdivided interval
give alternating colors around the circle, so there are at least
four edges. Each covers the entire interval and contributes four
to the degree. The least degree is therefore $16$. Now bisect
the interval and double it. The circle still has four edges, but
only two cover either half. This gives degree $2\cdot4=8$
(Section~\ref{sec:triangles}).

In any dimension, only the $d$-simplices of $C$ mapping onto
a chosen $d$-simplex of $T$ contribute to the degree over its
interior.

\Needspace{6\baselineskip}
\pdfbookmark[2]{Theorem 1.4. The effect of subdividing the simplex}{map.336}%
\begin{theorem}\label{product:degrees}
Let $X,N,a$ be as above, with $d\ge1$. Write $D=\deg f_0$
for $f_0\in\mathcal B(N,T)$.

\textup{(i) Arbitrary finite subdivisions.}
For every finite subdivision $T$ and every $f_0\in\mathcal B(N,T)$,
we have $8\mid D$ and $I(f_0)\ge8$.

For $N=\Sp^d$ there is a single subdivision $T_d$ of the
standard simplex, depending only on $d$, for which the possible
degrees are precisely the positive multiples of eight and
\[
 \min_{\substack{f_0\in\mathcal B(\Sp^d,T_d)\\ \deg f_0=8m}} I(f_0)=8
                 \qquad(m=1,2,\ldots).
\]

\textup{(ii) The trivial subdivision.}
If $T$ consists of $\Sigma$ and its faces, then every
$f_0\in\mathcal B(N,T)$ satisfies
\[
 I(f_0)\ge 2^{d+2},\qquad
 D=2^{d+3}\quad\text{or}\quad D\ge3\cdot2^{d+2}.
\]
For $d\ge2$ the second alternative forces $I(f_0)\ge3\cdot2^{d+1}$.
For each fixed $N$, all sufficiently large multiples of eight
occur with $\Sigma$ unsubdivided.

For $N=\Sp^d$ the two least degrees in $\mathcal B(\Sp^d,T)$
and the corresponding minima of $I(f_0)$ are
\[
\begin{array}{c|cc}
D & 2^{d+3} & 3\cdot 2^{d+2}\\ \hline
\min I(f_0)\quad(d\ge2) & 2^{d+2} & 3\cdot 2^{d+1}\\
\min I(f_0)\quad(d=1) & 8 & 8
\end{array}
\]
\end{theorem}

For the trivial subdivision, the first two pairs
$(D,\min I(f_0))$ are $(16,8)$ and $(24,8)$ for $N=\Sp^1$,
and $(32,16)$ and $(48,24)$ for $N=\Sp^2$.

The bounds in Theorem~\ref{product:degrees} come from fibers
over $\Sigma$. If $M$ is connected and $D=\deg f_0\ge2$, we can
prescribe the partition of $D$ given by the local degrees over
each of finitely many points outside $\Sigma$ while keeping
$f_0$ fixed over a neighborhood of $\Sigma$.

Let $g:M\to\Sp^n$ be a branched covering of degree $D$ with $M$
connected. For $y\in\Sp^n$ the identity
\[
                    \sum_{x\in g^{-1}(y)}i(x,g)=D
\]
gives a partition $\lambda_g(y)$ of $D$ by the local degrees.
Write $\lambda_{a,1},\ldots,\lambda_{a,\ell(\lambda_a)}$ for
the parts of a partition $\lambda_a$, counted with multiplicity.
A labeling of the sheets over a regular value $b$ determines
the monodromy homomorphism
\[
 \omega_g:\pi_1(\Sp^n\setminus B_g,b)\longrightarrow\sym_D .
\]
Its image, the monodromy group, is well defined up to conjugacy.

\Needspace{7\baselineskip}
\pdfbookmark[2]{Theorem 1.5. Prescribed fibers and monodromy}{map.399}%
\begin{theorem}\label{profiles}
Suppose $M$ is connected and let $f_0,A,\Sigma$ be as in
Theorem~\ref{main}. Put $d_0=\deg f_0$ and let $D\ge\max\{d_0,2\}$
be an integer. Given distinct points $y_1,\ldots,y_r$ of
$\Sp^n\setminus\Sigma$ and partitions $\lambda_1,\ldots,\lambda_r$
of $D$, there is a $D$-fold branched covering $g:M\to\Sp^n$
satisfying Theorem~\ref{main} with the same $A$ and $\Sigma$.
Its monodromy group is $\sym_D$, its fibers satisfy
$\lambda_g(y_a)=\lambda_a$ for $1\le a\le r$, and
\begin{equation}\label{maxindex}
 I(g)=\max\bigl(\{I(f_0),2\}\cup
       \{\lambda_{a,j}:1\le a\le r,\ 1\le j\le\ell(\lambda_a)\}\bigr).
\end{equation}
For $r=0$ we have $I(g)=\max\{I(f_0),2\}$.

At fixed degree $D=d_0$ there is an open neighborhood $U$ of
$\Sigma$ over which $g$ agrees with $f_0$. More precisely,
$g^{-1}(U)=f_0^{-1}(U)$ and $g=f_0$ on this preimage.
In particular, $g^{-1}(\Sigma)=f_0^{-1}(\Sigma)$.

The assertion holds also with any prescribed finite subdivision
$T$ of $\Sigma$ in place of $\Sigma$ in Theorem~\ref{main}\textup{(2)},
for both $f_0$ and $g$. Thus $C=f_0^{-1}(\Sigma)$ is required to
have a finite pure $(n-4)$-dimensional triangulation containing $A$
as a subcomplex, with $f_0|_C$ non-degenerate and simplicial over
$T$ and with \textup{(3)} holding on the open $(n-4)$-simplices
of $A$. The same requirements hold for $g^{-1}(\Sigma)$.
\end{theorem}

At fixed degree we factor the monodromy permutations of
selected meridians into transpositions. Their products generate
the original transitive group, so the transpositions generate
$\sym_D$. To realize a part $k$, we join $k$ sheets along a
tree and cone the resulting boundary map of degree $k$.

In particular, at fixed degree $D=d_0\ge2$ we can prescribe
the partitions over finitely many points outside $\Sigma$
for a product covering while preserving \eqref{product:fiber}
(Corollary~\ref{simultaneous}). If
$d_0=1$, the initial map is a homeomorphism. Whenever we raise
the degree by one, stabilization adds one ordinary sheet over
$\Sigma$ (cf.~\cite[Section~4]{PZ}). Thus in dimension four the
fourfold covering yields a fiber of type $(4,1^{D-4})$ for
every $D\ge4$ (see \eqref{fourfiber}).

Sections~\ref{sec:faces}--\ref{sec:cuts} give the face decomposition.
Section~\ref{sec:construction} constructs the covering and computes
its degree in \eqref{count}. We complete the proof of Theorem~\ref{main}
in Sections~\ref{pl:sec}--\ref{pl:offA}. Theorems~\ref{optimal}--\ref{product:degrees}
concern exceptional sets and the fibers over $\Sigma$
(Sections~\ref{ks:section}--\ref{sec:triangles}). Theorem~\ref{profiles}
and Corollary~\ref{simultaneous} concern the other fibers
(Sections~\ref{regularsec}--\ref{sec:simul}).

\section{Normal microbundles of the open faces}\label{sec:faces}

For $E<F<W$ we choose normal projections with
$r_Er_F=r_E$ (Lemma~\ref{collar}). Projecting onto $F^\circ$
thus preserves the $E^\circ$ coordinate. This lets us make
a cut in $W$ transverse to all the open faces at once.

\subsection{Faces and their links}
Let $M$ be a closed topological $n$-manifold.

\begin{definition}\label{faces}
A \emph{face decomposition} of $M$ is a finite family $\mathcal F$
of nonempty compact connected manifolds, possibly with boundary,
embedded in $M$. Their intrinsic interiors $F^\circ$ are pairwise
disjoint and cover $M$. We require that $\partial F$ be a
union of faces of strictly smaller dimension and that each face be
contained in an $n$-dimensional face. We call $F^\circ$ the open face
of $F$ and write $F<G$ for strict inclusion.
\end{definition}

A face need not be a ball. We record two properties of the
inclusion order. First, if $x\in F^\circ\cap G$,
then $F\le G$. Indeed, as long as $x$ is on the boundary of $G$,
pass to a face of smaller dimension in $\partial G$ containing
$x$. This process ends at the unique face containing $x$ in its
interior, namely $F$.

Consequently, if $F<G$, then $\dim F<\dim G$. Also
$F^\circ\subseteq\partial G$, since the open faces are disjoint,
and hence $F=\overline{F^\circ}\subseteq\partial G$.
Second, the intersection of two faces is the union of their
common faces. Indeed, each point of the intersection belongs to
a unique open face, and the first property applies to both inclusions.

Adjoin to the face poset a greatest element $\hat 1$ of dimension
$n+1$. We use $\hat 1$ only in the order relation and do not regard
it as a face of $M$. For a finite poset $P$, let $\ord(P)$ be its
order complex, whose nonempty simplices are the nonempty chains of
$P$. Write
\[
 (F,G)=\{H:F<H<G\},\qquad L(F,G)=|\ord((F,G))|.
\]
We say that the decomposition satisfies the \emph{interval
condition} if for all $F<G$, including $G=\hat 1$, we have,
with $f=\dim F$ and $g=\dim G$,
\begin{equation}\label{link}
 L(F,G)\ \cong_{\mathrm{PL}}\ \Sp^{g-f-2}\qquad (F<G).
\end{equation}
Here $\cong_{\mathrm{PL}}$ denotes a piecewise linear homeomorphism.
For consecutive dimensions the interval is empty. We use the
convention that $\Sp^{-1}$ is empty, its cone is a point and its
suspension consists of two points.

The interval $(F,W)$ records the directions out of $F^\circ$
in $\partial W$. The open cone on $L(F,W)$ gives the normal
coordinates of Lemma~\ref{collar}.
For $W=\hat 1$ the same sphere describes the directions out
of $F$ in $M$. In \eqref{pl:total} we join it to the link of
a simplex inside $F$ to obtain its link in the ambient complex.

\subsection{Compatible projections}
We use the same collar of a face in every chain through it.
This makes the projections compatible.
\begin{lemma}\label{collar}
Suppose that \eqref{link} holds. Fix a face $W$ and put $Y=\partial W$.
For each $F<W$, the open face $F^\circ$ has a trivial normal
microbundle of rank $\dim W-1-\dim F$ in $Y$. Its open neighborhood
$N_F$ and projection $r_F$ can be chosen simultaneously for all $F$ so
that incomparable faces have disjoint neighborhoods. If $E<F<W$, then
$r_F$ maps $N_E\cap N_F$ into itself and $r_Er_F=r_E$ on this intersection.
\end{lemma}

\begin{proof}
For each face $H$ with nonempty boundary, apply~\cite[Theorem~2.16]{FNOP}
with the prescribed set empty to choose an open collar
\[
 c_H:\partial H\times[0,1)\longrightarrow H,\qquad c_H(z,0)=z .
\]
The collars may be chosen independently.

Starting at $x\in F^\circ$, we can move into $H^\circ$ by
following the collar $c_H$ for a positive time whenever
$F<H<W$. A second such move must be into a face strictly
larger than $H$. Thus the possible times form the space
$T(F,W)$ of vectors $t\in[0,1)^{(F,W)}$ for which
$\{H:t_H>0\}$ is a chain, possibly empty. To identify this
space with the open cone on $L(F,W)$, put, for $t\ne0$,
\[
 u_H=\frac{t_H}{1-t_H},\qquad
 \lambda=\sum_H u_H,\qquad \theta_H=\frac{u_H}{\lambda}.
\]
The support condition gives $\theta\in L(F,W)$, and the inverse
is $t_H=\lambda\theta_H/(1+\lambda\theta_H)$. As $t\to0$ the
finite sum defining $\lambda$ tends to zero. Conversely,
$0\le t_H\le\lambda$ uniformly in $\theta$. Thus the origin
corresponds to the cone point, and \eqref{link} gives
\begin{equation}\label{eucl}
 T(F,W)\cong\RR^{\dim W-\dim F-1}.
\end{equation}
If $(F,W)$ is empty, both spaces are singletons.
For instance, when $\dim W-\dim F=2$, the two points of
$L(F,W)\cong_{\mathrm{PL}}\Sp^0$ represent incomparable faces.
At most one collar parameter can be positive. The two rays
meet at the origin to form the normal line to $F^\circ$ in
$\partial W$.

Given a chain $F<H_1<\cdots<H_s<W$, set the coordinates outside
the chain equal to zero. For $x\in F^\circ$ define
\begin{equation}\label{chart}
 x_0=x,\qquad x_\ell=c_{H_\ell}(x_{\ell-1},t_{H_\ell})
 \quad (1\le\ell\le s),\qquad \Phi_{F,W}(x,t)=x_s .
\end{equation}
Each $x_{\ell-1}$ lies in $\partial H_\ell$. Terms with zero
parameter may be omitted, so the definitions agree on overlaps.
Since the parameter sets for the chains form a finite closed
cover of $T(F,W)$, the map $\Phi_{F,W}$ is continuous.

The image point determines the moves in reverse order.
Discard the zero parameters. If the point lies in $F^\circ$
there were no moves. Otherwise its open face determines $H_s$,
and $c_{H_s}^{-1}$ recovers $x_{s-1}$ and $t_{H_s}$. Continuing
back to $F^\circ$ recovers $x$ and every parameter. Thus
$\Phi_{F,W}$ is injective. By \eqref{eucl} its domain and $Y$
are manifolds without boundary of dimension $\dim W-1$, so
invariance of domain makes it an open embedding. Denote its
image by $N_F$ and the projection to the starting point by $r_F$.

The same procedure determines all the $N_F$ containing a given
$y\in Y$. Record the open face $H^\circ$ containing $y$. If
$y=c_H(z,s)$ with $s>0$, continue from $z$. Otherwise stop.
The faces decrease strictly, giving a unique finite chain.
By \eqref{chart}, $y\in N_F$ precisely when $F$ occurs in the
chain. Indeed, reversing the steps from $F$ reconstructs $y$,
and the point reached in $F^\circ$ is $r_F(y)$.

In particular, incomparable faces have disjoint neighborhoods.
Suppose $E<F<W$. In the coordinates of $N_E$ the intersection
$N_E\cap N_F$ is given by $t_F>0$. Coordinates above $F$ may
also be positive, so the point need not lie in $F$. We have
\begin{equation}\label{sector}
 \{t_F>0\}=T(E,F)\times(0,1)\times T(F,W).
\end{equation}
Every other index in the support is comparable with $F$, and
the chains below and above $F$ can be chosen independently.
The steps of \eqref{chart} through $F$ give a point of $F^\circ$.
The remaining steps supply its normal coordinates. Hence $r_F$
sets just the last factor in \eqref{sector} equal to zero.
It preserves both the inequality $t_F>0$ and the initial point
in $E^\circ$. This proves
\begin{equation}\label{nested}
 r_E\circ r_F=r_E .
\end{equation}
For example, take $E<F<H<W$ and let only $t_F$ and $t_H$ be
positive in the chart of $N_E$ (Figure~\ref{fig:collar}). The last
collar step places the point in $H^\circ$, but $t_F>0$ also puts
it in $N_F$. Setting $t_H=0$ projects it onto $F^\circ$.
Setting $t_F=0$ as well gives the original point of $E^\circ$.

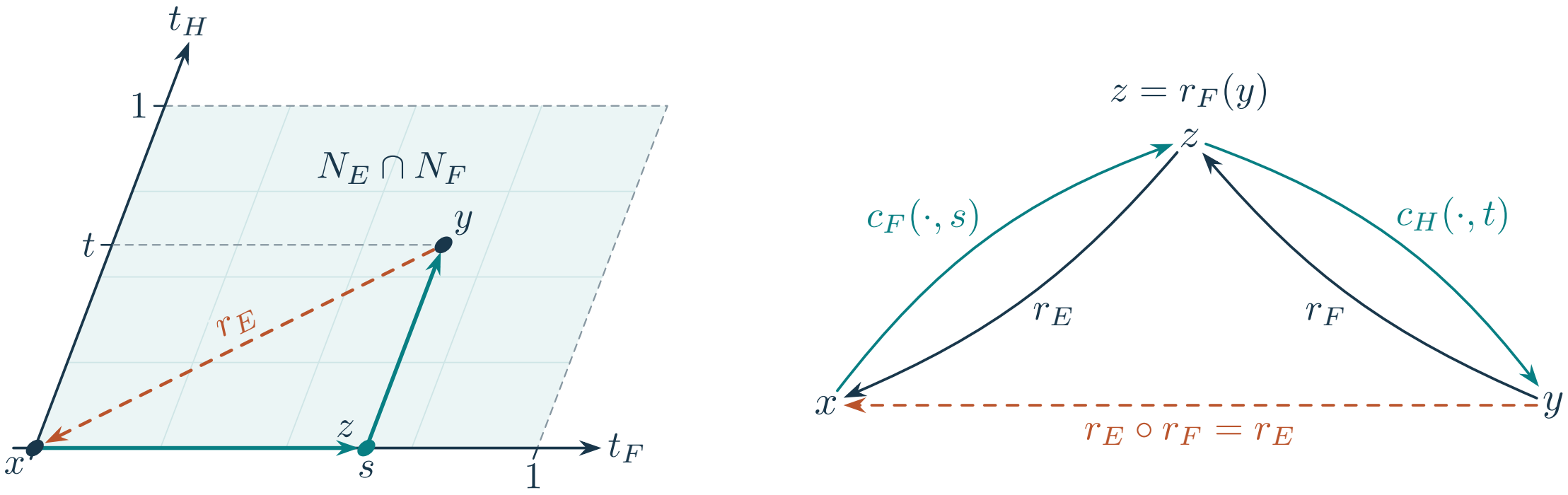
\begin{figure}[htbp]
\centering
\small
\begin{tikzpicture}[x=1mm,y=1mm,>=Stealth, line cap=round,line join=round,
 every node/.style={font=\small,inner sep=1.3pt,text=ink},
 map/.style={-{Stealth[length=2.1mm,width=1.45mm]},line width=.7pt},
 guide/.style={draw=ink!52,line width=.43pt,dash pattern=on 2pt off 1.6pt}]
\begin{scope}[x={(1mm,0mm)},y={(.38mm,1mm)}]
 \fill[sea!8] (0,0)--(47,0)--(47,32)--(0,32)--cycle;
 \foreach \x in {11.75,23.5,35.25}{\draw[sea!20,line width=.33pt] (\x,0)--(\x,32);}
 \foreach \y in {8,16,24}{\draw[sea!20,line width=.33pt] (0,\y)--(47,\y);}
 \draw[guide] (0,32)--(47,32)--(47,0);
 \draw[ink,map] (-2,0)--(53,0) node[right] {$t_F$};
 \draw[ink,map] (0,-1)--(0,38) node[above] {$t_H$};
 \draw[guide] (0,19)--(31,19);
 \draw[ink,line width=.5pt] (0,19)--(-1,19) node[left] {$t$}
     (0,32)--(-1,32) node[left] {$1$} (47,0)--(47,-1) node[below] {$1$};
 \draw[sea,map,line width=1.04pt,shorten >=2pt] (0,0)--(31,0);
 \draw[sea,map,line width=1.04pt,shorten >=2pt] (31,0)--(31,19);
 \draw[clay,map,line width=.88pt,dashed,shorten >=3pt,shorten <=3pt] (31,19)--(0,0)
        node[pos=.48,above=1pt,sloped,text=clay,fill=sea!8] {$r_E$};
 \node at (23.5,26.2) {$N_E\cap N_F$};
 \fill[ink] (0,0) circle (.78) node[below left=1pt] {$x$};
 \fill[sea] (31,0) circle (.78) node[below=2pt] {$s$} node[above left=1.5pt] {$z$};
 \fill[ink] (31,19) circle (.78) node[above right=1.2pt] {$y$};
\end{scope}
\begin{scope}[xshift=72mm]
 \coordinate (X) at (2,4); \coordinate (Z) at (36,29); \coordinate (Y) at (70,4);
 \node[font=\normalsize] (px) at (X) {$x$};
 \node[font=\normalsize] (pz) at (Z) {$z$};
 \node[font=\normalsize] (py) at (Y) {$y$};
 \draw[map,sea] (px) to[bend left=16] node[above left=-.6pt,text=sea] {$c_F(\cdot,s)$} (pz);
 \draw[map,sea] (pz) to[bend left=16] node[above right=-.6pt,text=sea] {$c_H(\cdot,t)$} (py);
 \draw[map,ink] (pz) to[bend left=13] node[below right=0pt] {$r_E$} (px);
 \draw[map,ink] (py) to[bend left=13] node[below left=0pt] {$r_F$} (pz);
 \draw[clay,map,dashed] (py) -- (px) node[midway,below=3pt,text=clay] {$r_E\circ r_F=r_E$};
 \node[above=1.9pt] at (pz.north) {$z=r_F(y)$};
\end{scope}
\end{tikzpicture}
\caption{The two collar parameters for $E<F<H<W$.
Starting at $x\in E^\circ$, set $z=c_F(x,s)$ and $y=c_H(z,t)$,
where $s=t_F>0$ and $t=t_H$. The projection $r_F$ takes $y$
to $z$, and $r_E$ takes both points to $x$.}\label{fig:collar}
\end{figure}
\end{proof}

\subsection{Intersections with the other faces}
Suppose $E<F<W$ and $y\in N_E$. If $H$ is the largest index
with positive parameter, then $y\in H^\circ$, so $y\in F$
precisely when $H\le F$. For empty support we have
$y\in E^\circ\subset\partial F$. Thus \eqref{chart} gives
\begin{equation}\label{incident}
\begin{aligned}
 N_E\cap F^\circ&\ \longleftrightarrow\
       E^\circ\times T(E,F)\times(0,1),\\
 N_E\cap F&\ \longleftrightarrow\
       E^\circ\times T(E,F)\times[0,1).
\end{aligned}
\end{equation}
In both lines all parameters outside $(E,F]$ vanish. In the second
line $t_F=0$ describes $N_E\cap\partial F$. Moreover, every open
face meeting $N_E$ has closure containing $E$.
For an open set $P\subset E^\circ$ and $0<\delta<1$, put
\begin{equation}\label{box234}
 Q=\Phi_{E,W}\bigl(P\times\{t\in T(E,W): t_H<\delta\ \text{for every }H\}\bigr).
\end{equation}
For $y\in Q\cap N_F$, setting the parameters above $F$ equal to
zero preserves every defining inequality of $Q$. Hence
$r_F(Q\cap N_F)\subset Q\cap F^\circ$. By \eqref{nested}, any
condition on $r_E(y)$ holds equally for $r_E(r_F(y))$.

\section{Transversality and cuts along hypersurfaces}\label{sec:trans}

Let $J$ be the boundary of a cut in $W$. If near $J\cap F^\circ$
the equation of $J$ depends only on the $F^\circ$ coordinate,
then every incident face sees the same two sides of the cut.
We obtain this local equation, \eqref{sat}, by making $J$
transverse to the normal microbundles of Lemma~\ref{collar}.

\subsection{Transversality to a prescribed microbundle}
Let $X$ and $S$ be locally flat submanifolds of a topological
manifold $B$, all without boundary. Assume that $X$ and $S$
are closed in $B$, which may be noncompact. Give $X$ a normal
microbundle $\xi$ of rank $q$, and let $C\subseteq D\subseteq B$
be closed in $B$. Suppose $S$ is transverse to $\xi$ near $C$
in the sense of embedded microbundle transversality. We use
Quinn's relative transversality theorem~\cite[p.~145]{Q} in the
ambient isotopy formulation of Kupers~\cite[Definition~3.26 and
Theorem~3.27]{Kup}. An ambient isotopy makes $S$ transverse to
the prescribed $\xi$ near $D$. Its support may be confined to
any neighborhood of $(D\setminus C)\cap S\cap X$. A neighborhood
of $D\setminus C$ will suffice for our purposes.

We need the theorem in all dimensions, since our induction
passes through dimension four.
We take embedded transversality in the sense of Kirby and
Siebenmann~\cite[Essay~III, Definition~1.4]{KS}. Their
Theorem~1.5 requires $\dim S\ne4$ and $\dim S-q\ne4$. For a
hypersurface $S$ it also requires $\dim B\ne4$ and $\dim X\ne4$.
See also~\cite[\S9.6C]{FQ} for microbundle transversality in all
dimensions.

To see why we prescribe the projection, take $X=\{y=0\}$,
$S=\{x=y\}$ and $r(x,y)=(x,0)$ in the plane. The two lines
satisfy the local coordinate condition of~\cite[Theorem~9.5A]{FQ}.
Yet $r^{-1}(S\cap X)$ is the line $x=0$, whose germ at the
origin differs from that of $S$.

Write $r$ for the prescribed projection and put $A=X\cap S$.
Embedded transversality requires $A$ to be locally flat in $X$
and to admit a normal microbundle in $S$ whose inclusion in
$\xi$ over $A\hookrightarrow X$ is an open embedding on each
fiber. Near the zero section the projection in $S$ is the
restriction of $r$, so the fiber over $a\in A$ lies in $r^{-1}(a)$.
By invariance of dimension these fibers have the same dimension.
Thus for nonempty $A$ the normal microbundle in $S$ has rank $q$.

In the product coordinates used below, this condition amounts
to local flatness of $A$ in $X$ together with the equality
\begin{equation}\label{germ}
 S\cap U=r^{-1}(A)\cap U
 \quad\text{for some open neighborhood }U\text{ of } X .
\end{equation}
To prove this, first suppose that $S$ is transverse to $\xi$.
If $A=\varnothing$, choose $U$ disjoint from $S$. Otherwise,
shrink the normal microbundle of $A$ in $S$ to obtain an open
neighborhood of $A$ in $S$ contained in $r^{-1}(A)$.
Both this neighborhood and $r^{-1}(A)$ are manifolds without
boundary of dimension $\dim A+q=\dim S$. By invariance of domain
the neighborhood is open in $r^{-1}(A)$ as well. Denote it by
$V$ and choose ambient open sets $U_1,U_2$ with
\[
 S\cap U_1=V=r^{-1}(A)\cap U_2 .
\]
Since $V\subset U_1\cap U_2$, both sides of \eqref{germ} equal
$V$ on $U_1\cap U_2$.

At $x\in X\setminus A$ we can make both
sides empty in a neighborhood of $x$, since $S$ is closed, $r$ is
continuous and $r(x)=x$. We may take the union of the neighborhoods
because the projection is fixed.

Conversely, given local flatness of $A$ in $X$ and \eqref{germ},
restricting $\xi|_A$ to $U$ gives the required normal microbundle
of $A$ in $S$.

On an open set $V\subset B$ the projection over $X\cap V$ is
$r$ restricted to $V\cap r^{-1}(X\cap V)$. On this domain
$r^{-1}(A\cap V)=r^{-1}(A)$. Thus \eqref{germ} in $V$ gives
the desired equality of germs for the original projection.

\subsection{Simultaneous transversality}
We work upwards in dimension. After deleting the faces of
dimension less than $j$, each open $j$-face is closed in the
remaining space. Near a deleted face $E<F$ the equation of $J$
already depends only on $r_E$. Since $r_Er_F=r_E$, it also
factors through $r_F$. This is the relative condition needed
to treat $F^\circ$.

\begin{lemma}\label{trans}
Assume \eqref{link}. Let $W$ be a face with nonempty boundary and
let $J$ be a compact locally flat embedded hypersurface without
boundary in $Y=\partial W$. After an ambient isotopy of $Y$, for
every $F<W$ the intersection $J\cap F^\circ$ is either empty or
a locally flat hypersurface in $F^\circ$. For the projections
chosen in Lemma~\ref{collar} we have, as germs along $F^\circ$,
\begin{equation}\label{sat}
 J=r_F^{-1}(J\cap F^\circ).
\end{equation}
In particular, $J$ misses every zero-dimensional face.
\end{lemma}

\begin{proof}
Put $m=\dim W$. For $m=1$ the hypersurface is empty. Assume
$m\ge2$. We keep the faces and the projections fixed, writing
$J$ for the successive images of the hypersurface.

First move $J$ off the vertices. Take disjoint coordinate balls
about the vertices on $J$, each containing just one vertex.
In each ball move a point outside $J$ to the vertex by a
compactly supported isotopy. To do this, move along a segment
in small steps, each time moving the center of a smaller ball
by radial extension and fixing its boundary. The new $J$ is
closed and misses the vertices, so \eqref{sat} holds near them.
At the other extreme, on an open $(m-1)$-face the microbundle
has rank zero and $r_F$ is the identity. Local flatness of $J$
suffices there.

\emph{Near the smaller faces.}
Suppose $1\le j\le m-2$ and the assertion holds in dimensions
less than $j$. Let $K$ be the union of these smaller open faces.
It is also the union of their closures, hence compact. We claim
that \eqref{sat} already holds for the $j$-faces in a neighborhood
of $K$.

Fix $z\in E^\circ\subset K$ and choose $Q$ as in \eqref{box234}.
If $z\notin J$, take $Q$ disjoint from $J$. If $z\in J$, take
$P$ to be a coordinate neighborhood straightening $J\cap E^\circ$.
By induction we can take $P$ and $\delta$ so small that
\[
                  J\cap Q=Q\cap r_E^{-1}(J\cap P).
\]
In the first case $P\subseteq Q$ on the zero section, so
$J\cap P=\varnothing$ and the same equality holds. If $\dim F=j$ and $N_F$
meets $Q$, Lemma~\ref{collar} and $\dim E<j$ give $E<F$.
By \eqref{incident} the intersection
$J\cap F^\circ\cap Q$ is the part of
\[
                (J\cap P)\times T(E,F)\times(0,1)
\]
with all parameters less than $\delta$, hence is locally flat in
$F^\circ$.

For $y\in Q\cap N_F$, both $y$ and $r_F(y)$ lie in $Q$
by \eqref{box234}. Applying the induction hypothesis to both
points and using \eqref{nested}, we obtain
\[
 y\in J\ \Longleftrightarrow\ r_E(y)\in J\cap P
   \ \Longleftrightarrow\ r_E(r_F(y))\in J\cap P
   \ \Longleftrightarrow\ r_F(y)\in J .
\]
Let $O$ be the union of the sets $Q$. For each $j$-face $F<W$
we have proved on the whole of $O\cap N_F$ that
\[
 r_F(O\cap N_F)=O\cap F^\circ,\qquad
 J\cap O\cap N_F=O\cap N_F\cap r_F^{-1}(J\cap O\cap F^\circ).
\]
The reverse inclusion in the first equality uses $r_F|_{F^\circ}=\id$.

\emph{Away from the smaller faces.}
By normality of $Y$, choose open neighborhoods $O_1,O_2$ of
$K$ such that
\[
 K\subset O_1\subset\overline{O_1}\subset O_2
       \subset\overline{O_2}\subset O .
\]
If $K$ is empty, take $O_1=O_2=\varnothing$. We apply the relative
theorem with
\begin{equation}\label{data}
\begin{aligned}
 B&=Y\setminus K, & S&=J\cap B,\\
 X&=\bigcup_{\substack{F<W\\ \dim F=j}}F^\circ,&
 C&=\overline{O_2}\setminus O_1,\quad D=Y\setminus O_1 .
\end{aligned}
\end{equation}
Transversality holds near $C$. To obtain it near $D$ while fixing
$O_1$ pointwise, observe that
\[
 D\setminus C=Y\setminus\overline{O_2}
 \ \subset\ Y\setminus\overline{O_1}
 \ \subset\ Y\setminus O_1=D .
\]
Thus we may support the isotopy in $Y\setminus\overline{O_1}$,
allowing its support to meet $C$.

We may assume $X\ne\varnothing$. Each $F^\circ$ in $X$ is closed
in $B$, since we have removed $\partial F$. Every open face
meeting $N_F$ has closure containing $F$, so $N_F\subset B$.
By Lemma~\ref{collar} these neighborhoods are disjoint. Their
charts make $X$ locally flat, with normal microbundle of rank
$q=m-1-j$ and projection $r=\bigsqcup_{F<W,\,\dim F=j}r_F$.
The finite union $X$ is closed in $B$, as is $S=J\cap B$.
Since $J$ is locally flat in $Y$, both $X$ and $S$ are properly
embedded locally flat submanifolds of $B$ without boundary.

Both $C$ and $D$ are compact subsets of $B$. We have just
proved that $r(O\cap\operatorname{dom}r)=O\cap X$ and that on
$B\cap O$ the intersection $S\cap X$ is locally flat in $X$ and
satisfies \eqref{germ}. This verifies the relative hypothesis
near $C$ for the prescribed projection. Here
$(\dim B,\dim S,\dim X,\dim S-q)=(m-1,m-2,j,j-1)$.
If $m\in\{5,6\}$ or $j\in\{4,5\}$, at least one of these
dimensions is four.

Apply the relative transversality theorem above to move $S$ by an
ambient isotopy $h_t$ supported in $Y\setminus\overline{O_1}$.
This set has compact closure in $B$, so $h_t$ and its inverse
extend by the identity on $K$ and fix $O_1$ pointwise.
Put $J'=h_1(J)$. The theorem makes $h_1(S)$ transverse near $D$
to the original microbundle on $X$. The isotopy need not fix $X$.
For each $F^\circ\subset X$, the intersection $J'\cap F^\circ$
is locally flat in $F^\circ$ near $D$. Near each point of
$J'\cap F^\circ\cap D$, the normal microbundle of $J'\cap F^\circ$
in $J'$ has projection $r_F|_{J'}$. Its total space near the zero
section is open in $J'$ and, by the invariance of domain argument
for \eqref{germ}, also in $r_F^{-1}(J'\cap F^\circ)$. Thus $J'$
and $r_F^{-1}(J'\cap F^\circ)$ have the same germ at the point.
At a point of $(F^\circ\cap D)\setminus J'$ both germs are empty.

For $x\in F^\circ\cap O_1$ with $\dim F=j$, the identity
$r_F(x)=x$ allows us to intersect the old neighborhood in
\eqref{germ} with the open set
\[
                O_1\cap r_F^{-1}(F^\circ\cap O_1).
\]
The isotopy fixes both $y$ and $r_F(y)$ for every $y$ in this
smaller neighborhood. This preserves \eqref{germ} and local
flatness there, settling the case of $X\cap O_1$. The remaining
points of $X$ lie in $D$.

For each earlier face $E^\circ\subset K$, restrict the neighborhood
in \eqref{sat} to $O_1$. The equality persists since the isotopy
fixes $O_1$ pointwise and $r_E$ takes values in $K\subset O_1$.

Each nonempty intersection with an open $j$-face now has dimension
\[
 (m-2)-(m-1-j)=j-1.
\]
Since all the local equalities use the original projections, taking
unions of the corresponding open neighborhoods gives \eqref{sat}
along each $F^\circ$. Concatenate the finitely many isotopies.
\end{proof}

\subsection{Cutting a face}\label{cuts:restriction}

In this subsection and Section~\ref{sec:cuts} we use $A$ for
the cutting hypersurface. We return to the exceptional set of
Theorem~\ref{main} after the cuts have been made. Assume
\eqref{link}. Let $W$ be an $m$-face and let $W_+,W_-$ be
compact subsets satisfying
\begin{equation}\label{cut}
 W=W_+\cup W_-,\qquad W_+\cap W_-=A,\qquad
 A\cap\partial W=\partial A=J .
\end{equation}
We require $A$ to be a properly embedded locally flat hypersurface
with the two specified sides given by the local half-spaces. At
each point of $A\cap W^\circ$ the triple $(W,A,W_\pm)$ has the local model
\[
 W=\RR^{m-1}\times\RR_t,\qquad A=\{t=0\},\qquad W_\pm=\{\pm t\ge0\}.
\]
At each point of $J$ the model is
\begin{equation}\label{cutmodel}
 \{s\ge0\}\subset\RR^{m-2}\times\RR_t\times\RR_s,\qquad
 A=\{t=0,\ s\ge0\},\qquad W_\pm=\{\pm t\ge0,\ s\ge0\}.
\end{equation}
Neither the sides nor the cut need be connected, and $J$ may be
empty. If $J\ne\varnothing$, \eqref{cutmodel} gives the local
flatness required in Lemma~\ref{trans}. Let $h_t$ be the ambient
isotopy given by that lemma, with $h_0=\id$. For $J=\varnothing$
take the identity isotopy. If $\partial W\ne\varnothing$, extend the isotopy
in a collar of $\partial W$ by
\[
 c_W(x,s)\longmapsto c_W(h_{t\rho(s)}(x),s),
\]
where $\rho:[0,1)\to[0,1]$ is continuous, equals one near zero
and vanishes on $[1/2,1)$. Take the identity outside the collar.
The inverse is given by the same formula with $h_{t\rho(s)}^{-1}$
in place of $h_{t\rho(s)}$.

Replace $A,J,W_+,W_-$ by their images under the final
homeomorphism of $W$. The local models are unchanged. We keep the
original decomposition of $\partial W$ and intersect its faces
with the new cut. This convention matters, since the isotopy
need not preserve the individual faces.

For each $F\le W$ take all the nonempty connected components of
\begin{equation}\label{parts}
 F\cap A,\qquad F\cap W_+,\qquad F\cap W_- .
\end{equation}
The superscript in $F^0,F^+,F^-$ records only the type of a
component, according to its position in \eqref{parts}. If several
components have the same type, we specify one by containment.
Even when $F$ misses $A$, we label $F$ by the side in which it
lies. We retain each face $F\not\le W$ with its original
label. This includes every face strictly containing $W$.

\begin{lemma}\label{local}
The cut gives a finite face decomposition. The pieces $F^0$ have
dimension $\dim F-1$ and the pieces $F^\pm$ have dimension $\dim F$.
Each new open face lies in a unique old open face. The closure of
this old open face is called the \emph{original face} of the piece.

Fix $F\le H\le W$. The following incidence rules hold.

\textup{(i)} Each cut component $F^0$ lies in exactly one
component of each of the three types $H^0,H^+,H^-$.

\textup{(ii)} Each side component $F^\sigma$, $\sigma\in\{+,-\}$,
lies in exactly one $H^\sigma$ and in no component of either
other type. This includes the case $F\cap A=\varnothing$, when
$F^\sigma=F$ for the side containing $F$.
\end{lemma}

\begin{proof}
Put $Y=\partial W$. At $x\in F^\circ\cap J$, $F<W$, take
coordinates $(u,t)$ on $F^\circ$ in which $J\cap F^\circ$ is
given by $t=0$. By \eqref{sat} the same equation defines $J$
in a neighborhood of the form \eqref{box234}, with $P$ a
coordinate rectangle. The remaining parameters contract to
zero by scaling. Thus the complement of $J$ in this neighborhood
has two components. Each lies on one side of the cut, and both
sides accumulate at $x$ in $Y$ by \eqref{cutmodel}. Reversing
$t$ if necessary, we may take the positive side to be $t\ge0$.

For $F<H<W$ the signed coordinate $t$ and the collar parameter
$t_H$ play different roles. By \eqref{incident} the local model
for $H$ is
\begin{equation}\label{localmod}
 \RR^{\dim F-1}\times\RR_t\times\RR^{\dim H-\dim F-1}\times[0,\infty),
 \qquad H\cap A=\{t=0\}.
\end{equation}
The sign of $t$ distinguishes the sides and $t_H=0$ describes
$\partial H$.
For $H=W$ we use \eqref{cutmodel} directly. At $x\in W^\circ\cap A$
we use the interior model. Each point of $W$ outside the cut has
a neighborhood on one side.

For every $F\le W$ meeting $A$, these models show that $F\cap A$
is a properly embedded locally flat hypersurface of $F$. We make
no such assertion for $F\not\le W$. In the model for a side the
product of two half-lines is homeomorphic to a half-plane by
doubling the polar angle, with the two rays forming the new
boundary. Thus, if $C$ is a component of one of the sets in
\eqref{parts}, then
\begin{equation}\label{intpieces}
\begin{array}{c|c|c}
 C & C^\circ & \partial C\\ \hline
 F^0 & C\cap F^\circ & C\cap\partial F\\
 F^\sigma & C\cap(F^\circ\setminus A)& C\cap(\partial F\cup A).
\end{array}
\end{equation}
In particular, the dimensions are as asserted, the new open
faces partition $M$, and each determines its original face.
Each set in
\eqref{parts} is a compact manifold and has only finitely many
components, since its components are open. Each component has
dense connected interior. Indeed, a path between interior points
can be pushed off the boundary in a collar.

To prove (i) and (ii), fix $F\le H\le W$. The connected set
$F^0$ lies in all three sets
$H\cap A,H\cap W_+,H\cap W_-$ and hence in a unique component of
each. Similarly, $F^\sigma$ lies in a unique component of
$H\cap W_\sigma$. By \eqref{intpieces} it contains an interior
point outside $A$ and therefore cannot be contained in the cut
or in the opposite side. For each of the allowed pairs of labels,
a piece of $H$ meeting the specified piece of $F$ thus contains
the whole piece.

We verify that each new boundary is a union of faces of lower
dimension. If $x\in\partial F^0$,
choose $E<F$ with $x\in E^\circ$. The entire piece $E^0$ through
$x$ lies in $\partial F^0$. If $x\in\partial F^\sigma\cap A$, the
whole piece $F^0$ through $x$ lies in $\partial F^\sigma$.
This includes $x\in A\cap\partial F$. In that case $F^0$ denotes
the closed component through $x$, even though the new open face
containing $x$ comes from a proper subface of $F$.
If $x\in\partial F^\sigma\setminus A$, take $E<F$ with $x\in E^\circ$.
The piece $E^\sigma$ through $x$ lies in $\partial F^\sigma$.
In each case containment follows from the preceding paragraph,
membership in the boundary from \eqref{intpieces}, and the
dimension drops strictly. For $G\not\le W$ we simply replace the
old faces in $\partial G$ by the unions of their pieces, leaving
$G$ and its interior unchanged.

The original face of each piece lies in an old $n$-face.
If this $n$-face was cut, it was $W$ and one of its sides
contains the piece by \textup{(i)} and \textup{(ii)}. Otherwise
it still contains the piece. This proves the last requirement
of Definition~\ref{faces}.
\end{proof}

\section{The decomposition into faces}\label{sec:cuts}

Starting with $M$ as a single face, we cut the faces into
balls in decreasing order of dimension, down to dimension five.
We treat new faces of smaller dimension at the corresponding
stage. Each cut changes the face poset, even in intervals
ending at $\hat 1$. We must preserve \eqref{link} both for the
next cut and for the ambient links in Lemma~\ref{pl:links}.

\Needspace{8\baselineskip}\subsection{The effect of a cut on the order complexes}
By Lemma~\ref{local}, each intermediate face can contribute
a piece on the cut and a piece on either side. The link gains
one dimension precisely when the lower endpoint loses one and
the upper endpoint keeps its dimension. The two new directions
then appear as the poles of a suspension.

\begin{lemma}\label{preserve}
If a face decomposition satisfies \eqref{link}, then so does the
decomposition obtained by cutting $W$ as in Section~\ref{sec:trans}.
\end{lemma}

\begin{proof}
Let $a<b$ in the new poset, with original faces $F,G$.
Regard $\hat 1$ as its own original element. Then $F\le G$,
since for $b\ne\hat 1$ every point of $a^\circ$ lies in
$F^\circ\cap G$. Equality occurs only for $F^0<F^\sigma$.
In that case the interval is empty and the dimensions differ
by one, as required. For $F<G$ put
\[
 P=(F,G),\qquad I=\{H\in P:H\le W\},\qquad K=\ord(P).
\]
Thus $I$ is a lower ideal in $P$. To recover $(a,b)$, we must
decide which pieces of each $H\in P$ contain $a$ and lie in $b$.
Pieces of $F$ and $G$ themselves may also belong to $(a,b)$.

Suppose first that $a=F^0$. For each $F\le H\le W$,
Lemma~\ref{local} gives three uniquely determined components
containing $a$, with $H^0<H^\sigma$. In the following relations
all labels refer to the components containing $a$.
For $F\le H<U\le W$ we have
\begin{equation}\label{order}
 H^0<U^0,\qquad H^0<U^\sigma,\qquad
 H^\sigma<U^\sigma .
\end{equation}
For example, $H^\sigma$ is a connected subset of $U\cap W_\sigma$
containing $a$. Hence it lies in the unique component $U^\sigma$
containing $a$. The same argument gives the other relations.
By \eqref{intpieces} a side cannot be contained in the opposite
side or in a piece of the cut. Each unchanged upper face contains
all the pieces arising from its former subfaces, and $\hat 1$
is above every piece. Conversely, inclusion of pieces implies weak
inclusion of their original faces by considering an interior point
of the smaller piece. Incomparable original faces therefore give
incomparable pieces. This accounts for all the relations even when an original
face gives several components of the same type.

In a chain of affected faces, \eqref{order} allows a passage
from the cut to a side only once. This determines the subdivision
in the last two cases below. An unchanged upper endpoint may
be $\hat 1$.
\[
\begin{array}{@{}llll@{}}
 &\text{Lower endpoint}&\text{Upper endpoint}&\text{Order complex}\\ \hline
 \text{(i)}  & a=F,\ F\not\le W & G & K\\
 \text{(ii)} & F^\sigma & G^\sigma\ \text{or unchanged} & K\\
 \text{(iii)}& F^0 & G^0 & K\\
 \text{(iv)} & F^0 & \text{unchanged} & \text{suspension of }K\text{ subdivided on both sides}\\
 \text{(v)}  & F^0 & G^\sigma & \text{suspension of }K\text{ subdivided on one side}
\end{array}
\]

In (i) all faces above $F$ are unchanged. In (ii) each affected
intermediate face contributes just its piece on the side of
$a=F^\sigma$, and $b$ is either unchanged or on that same side.
In (iii) each intermediate face contributes just the cut piece
containing $a$. Thus in all three cases the map taking a piece
to its original face is an order isomorphism onto $P$. Indeed,
a lower piece with compatible label is connected, contains $a$
and lies in the set defining the upper piece. This proves that
the inverse preserves order as well. The difference in dimension
between the endpoints is unchanged.

\emph{The two poles.}
For $P=\varnothing$ the new open interval consists of two
incomparable elements. In (iv) both $F^+$ and $F^-$ lie below
$G$. In (v) the two elements below $G^\sigma$ are the unique
side piece $F^\sigma$ of matching sign and the cut piece $G^0$.
For arbitrary $P$ these elements serve as the two poles.

Consider first (iv), where $b=G$ and $G\not\le W$. This
includes the formal maximum $G=\hat 1$.
By \eqref{order} and Lemma~\ref{local} the vertices of the new
interval are precisely
\[
  F^+,F^-,\qquad H^0,H^+,H^-\ (H\in I),\qquad H\ (H\in P\setminus I).
\]
Take the suspension of $K$ with poles $F^+,F^-$. Label the equatorial
vertices in $I$ by $H^0$ and retain the others as $H$. For
$H\in I$, in decreasing order of $\dim H$, stellarly subdivide
the two edges
\begin{equation}\label{stellar}
 [F^\sigma,H^0]\qquad(\sigma=+,-)
\end{equation}
and label the new vertices $H^\sigma$. A stellar subdivision of
an edge inserts an interior vertex and replaces every simplex
containing the edge by two simplices, obtained by replacing one
or the other endpoint by the new vertex. All the original edges
yet to be subdivided remain edges. The construction also applies
when $G$ and $W$ are incomparable or when $F=W$.

In row (v) we have $a=F^0$ and $b=G^\sigma$. Then $G\le W$ and
$I=P$. The vertices are $F^\sigma,G^0$ and the pairs $H^0,H^\sigma$
for $H\in P$. The elements strictly below $G^0$ in this interval
are precisely the $H^0$. Indeed, $G^0$ is incomparable with
$F^\sigma$ and all the $H^\sigma$, and no piece on the opposite
side lies in $G^\sigma$. Thus the simplices containing $G^0$,
together with their faces, form the cone $G^0*K$. Take the
suspension with poles $F^\sigma,G^0$ and equatorial vertices $H^0$.
Leave this cone unchanged and subdivide the edges in
\eqref{stellar} on the side of $F^\sigma$ alone.

Why subdivide in decreasing dimension? For $H<U$ in $I$,
\eqref{order} requires the edge $[H^0,U^\sigma]$ and excludes
$[H^\sigma,U^0]$. Let $p=F^\sigma$ be a pole on the chosen side.
In the triangle $[p,H^0,U^0]$, subdividing $[p,H^0]$ before
$[p,U^0]$ would give the opposite diagonal in the quadrilateral
$[H^0,U^0,U^\sigma,H^\sigma]$. Subdividing $[p,U^0]$ first and
$[p,H^0]$ second gives the required diagonal $[H^0,U^\sigma]$,
as shown on the right in Figure~\ref{fig:stellar}.
Write $H=H_1$ and $U=H_2$. Subdividing $[p,H_2^0]$ and then
$[p,H_1^0]$ gives the three triangles
\[
 \{p,H_1^\sigma,H_2^\sigma\},\qquad
 \{H_1^0,H_1^\sigma,H_2^\sigma\},\qquad
 \{H_1^0,H_2^0,H_2^\sigma\}.
\]
In the second triangle the chain passes from the cut to the side
over $H_1$, and in the third it does so over $H_2$.

\begin{figure}[htbp]
\centering
\small
\begin{tikzpicture}[x=1mm,y=1mm, line cap=round,line join=round,
 every node/.style={font=\small,inner sep=1.4pt,text=ink},
 edge/.style={draw=ink,line width=.74pt},
 new/.style={circle,draw=sea,fill=white,minimum size=4.6pt,line width=.9pt,inner sep=0pt},
 moveit/.style={draw=ink,line width=.58pt,-{Stealth[length=2.1mm,width=1.5mm]}}]
\foreach \j in {0,1,2}{
 \begin{scope}[xshift=\j*52.5mm]
  \coordinate (P) at (0,30); \coordinate (H) at (-18.3,0); \coordinate (U) at (18.3,0);
  \coordinate (Hs) at ($(P)!.5!(H)$); \coordinate (Us) at ($(P)!.5!(U)$);
  \fill[ink!5] (H)--(U)--(P)--cycle;
  \ifnum\j>0
    \fill[sea!14] (H)--(U)--(Us)--cycle;
  \fi
  \ifnum\j>1
    \fill[clay!13] (H)--(Us)--(Hs)--cycle;
    \draw[edge] (Hs)--(Us);
  \fi
  \draw[edge] (H)--(U)--(P)--cycle;
  \ifnum\j=0
    \draw[sea,line width=1.3pt] (P)--(U);
  \else
    \draw[sea,line width=1.15pt] (H)--(Us);
    \node[new] at (Us) {};
    \node[right=2.8pt,text=sea] at (Us) {$U^\sigma$};
  \fi
  \ifnum\j=1
    \draw[clay,line width=1.3pt] (P)--(H);
  \fi
  \ifnum\j=2
    \node[new,draw=clay] at (Hs) {};
    \node[left=2.8pt,text=clay] at (Hs) {$H^\sigma$};
  \fi
  \fill[ink] (P) circle(.73) node[above=2pt] {$p$};
  \fill[ink] (H) circle(.73) node[below=2pt] {$H^0$};
  \fill[ink] (U) circle(.73) node[below=2pt] {$U^0$};
 \end{scope}
}
\draw[moveit] (20,15)--(34,15) node[midway,above=2.1pt,text=sea] {$[p,U^0]$};
\draw[moveit] (71,15)--(84,15) node[midway,above=2.1pt,text=clay] {$[p,H^0]$};
\end{tikzpicture}
\caption{A triangle in the suspension, with $H<U$ and $p=F^\sigma$.
Subdividing $[p,U^0]$ before $[p,H^0]$ retains the diagonal
$[H^0,U^\sigma]$. Open circles mark the new vertices.}\label{fig:stellar}
\end{figure}
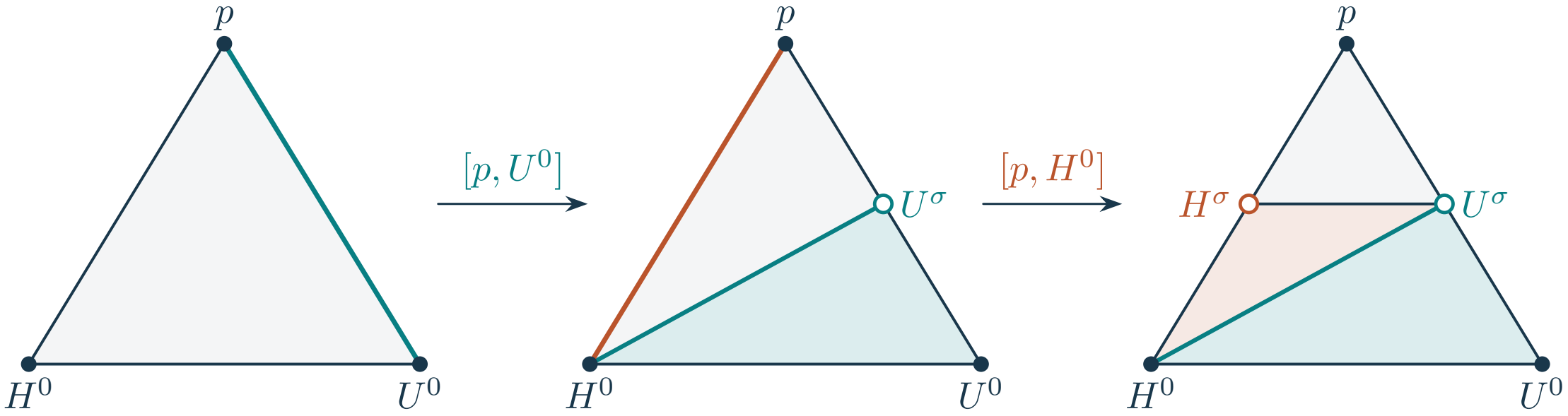

\emph{From the subdivision to chains.}
In either case let $H_1<\cdots<H_r$ be a chain in $P$.
Its terms in $I$ form an initial segment $H_1,\ldots,H_h$.
Put $D=\{H_{h+1},\ldots,H_r\}$. The corresponding cone simplex is
\[
 \{p,H_1^0,\ldots,H_h^0\}\cup D .
\]
Stellar subdivision of an edge induces the original triangulation
on each simplex not containing that edge. Since we subdivide only
original edges, the restriction to a common face is obtained by
keeping just the edges in that face in the same order. Distinct
indices of the same dimension cannot occur in one equatorial simplex,
and the two poles do not span an edge.

Process the indices $h,h-1,\ldots,1$ in the cone simplex above.
At each step we need only track the unique top-dimensional
subsimplex still containing $p$. Just before step $i$ it is
\[
 \{p,H_1^0,\ldots,H_i^0,H_{i+1}^\sigma,\ldots,H_h^\sigma\}\cup D .
\]
The subsimplex obtained by replacing $p$ is unchanged thereafter.
The one obtained by replacing $H_i^0$ is subdivided at the next
step if $i>1$. Thus the full list of top-dimensional subsimplices is
\begin{align}
 &\{p,H_1^\sigma,\ldots,H_h^\sigma\}\cup D,\label{sone}\\
 &\{H_1^0,\ldots,H_i^0,H_i^\sigma,\ldots,H_h^\sigma\}\cup D
                     \qquad(1\le i\le h).\label{stwo}
\end{align}
Only \eqref{sone} occurs if $h=0$. The relations in \eqref{order}
show that the vertices of each listed simplex form a chain in
the new interval.
The repeated index $i$ in \eqref{stwo} records the step
$H_i^0<H_i^\sigma$ over a single original face, just as in the
triangle. For $h=2$ we recover the three triangles above with
the common tail $D$ adjoined.

\emph{From chains to the subdivision.}
Conversely, take a chain in $(a,b)$. Its original faces form a
weakly increasing sequence. Delete $F$ and $G$ and suppress
repetitions to obtain an equatorial chain, possibly empty.

If the chain contains $G^0$ as a pole, all its other vertices
are pieces of the cut. If it contains $F^\sigma$, only pieces
on the same side can occur over $I$, so the chain is a face
of \eqref{sone}.

Suppose neither pole occurs. At most one side label occurs, and
the chain can pass from cut pieces to side pieces at most once.
If both types occur, let $H_i$ be the image of the last cut
piece in the chain obtained after suppressing repetitions.
The first side piece may project to the same $H_i$, since
$H_i^0<H_i^\sigma$. In that case the chain is a face of the
$i$th simplex in \eqref{stwo}. If the first side piece projects
to $H_j$ with $j>i$, delete the vertex $H_i^\sigma$ from that
simplex. The remaining face still contains the chain.
If only cut pieces or only side pieces occur over $I$, the chain
lies in the equator or in \eqref{sone}, respectively. If there
are no terms over $I$ and neither pole occurs, only $D$ remains.
This proves equality of the two complexes.

Suspension raises the dimension of a PL sphere by one, and
stellar subdivision preserves its PL type. In (iv) and (v) the
dimension of the resulting sphere is therefore
\[
 \dim G-\dim F-2+1=\dim b-\dim a-2 .
\]
This proves \eqref{link} for every interval.
\end{proof}

\subsection{Cutting off the last handle}
Cutting inside the last handle, away from its attaching region,
removes a ball and leaves a copy of the preceding stage. We can
therefore reduce the number of handles without having to choose
a triangulation of the attaching region.

\begin{proposition}\label{decomp}
Every closed connected topological $n$-manifold $M$, $n\ge5$, admits
a finite face decomposition satisfying \eqref{link}, including the
intervals with upper endpoint $\hat 1$. Every face of dimension at
least five is a closed ball. Each four-dimensional face is a compact
connected orientable topological manifold with nonempty boundary.
The union of the faces of dimension at most three admits a finite
triangulation in which each of these faces is a subcomplex with
the structure of a PL manifold.
\end{proposition}

\begin{proof}[Proof of Proposition~\ref{decomp} up to the last assertion]
We induct downwards on the dimension $m\ge5$ and, for fixed
$m$, on the total number of handles in the $m$-faces still
to be cut.

Start with the single face $M$. The only open interval
$(M,\hat 1)$ is empty, as required by \eqref{link}. For
$m=n,n-1,\ldots,5$ consider each current $m$-face $W$. Leave
balls unchanged. For every other $W$ take a topological handle
decomposition relative to the empty set, with no decomposition
prescribed on $\partial W$.

For $m\ge6$ we use Kirby and Siebenmann~\cite[Essay~III,
Theorem~2.1 and the preceding definition]{KS},
taking the initial codimension zero submanifold to be empty.
Their proof treats the case $m=6$, $\partial W\ne\varnothing$
separately. For $m=5$ we apply Quinn~\cite[Theorem~2.3.1]{Q82} to $(W,\partial_0W)$ with $\partial_0W=\varnothing$,
so the initial collar $\partial_0W\times[0,1]$ is empty.
Neither application requires a triangulation of $\partial W$.
See also~\cite[\S9.1]{FQ}
and~\cite[Definition~3.3 and Theorem~3.6(1)]{FNOP}.

In the filtrations of~\cite[p.~104]{KS} and
\cite[pp.~134--135]{FQ} each stage is a manifold. Compactness
and local finiteness give finitely many handles. Keeping the
layers in order, we can attach the handles of a given layer
one at a time in any order. Indeed, after attaching any subfamily,
use charts of the completed layer near the attached handles,
including their attaching regions. These charts can be chosen
to miss the omitted handles since those of one layer are disjoint
closed sets. Elsewhere use charts of the preceding stage missing
the new handles. Each intermediate space is therefore a manifold
with possibly empty boundary.

Let $U$ be the union of the preceding handles, let $k$ be the index
of the last handle and put $q=m-k$. Write
\begin{equation}\label{handle}
 W=U\cup_e (D^k\times D^q),\qquad
 e:\partial D^k\times D^q\hookrightarrow\partial U .
\end{equation}
Here $U$ is a compact manifold, possibly disconnected. The last
handle meets $U$ precisely in its attaching set. This set lies
in $\partial U$ since $\Int U$ is open in $W$ by invariance of
domain and every attaching point is a limit of interior points of
the handle. The resulting continuous bijection from the adjunction
space to $W$ is a homeomorphism by compactness. If $k=0$,
the last handle is a separate ball component. Connectedness would
force $U=\varnothing$ and $W$ to be a ball, a case already excluded.

Cutting at radius $1/2$ avoids any local flatness assumption
at the edge of the attaching region in $\partial U$. We absorb
the remaining annulus into a collar of $U$. In handle coordinates
$(x,y)$ put
\begin{equation}\label{half}
\begin{aligned}
 W_+&=\{(x,y): |x|\le1/2,\ y\in D^q\},\\
 W_-&=U\ \cup_e\ \{(x,y):1/2\le |x|\le1,\ y\in D^q\},\\
 A&=\{|x|=1/2\}\times D^q,\qquad
 J=\{|x|=1/2\}\times\partial D^q .
\end{aligned}
\end{equation}
Here $D^0$ is a point and $\partial D^0=\varnothing$. Since $U$ is compact, $W\setminus U$ is open in $W$. The quotient
description identifies this open set with $\Int D^k\times D^q$,
whose manifold boundary thus corresponds to
$(W\setminus U)\cap\partial W$. The whole cut lies in this open set. A transverse coordinate is $t=1/2-|x|$, and
at $|y|=1$ an inward coordinate is $1-|y|$. These give
\eqref{cutmodel}.
For $k=m$ the cut is an interior sphere. For $k=1$ it has two
components.

\emph{The homeomorphism $W_-\cong U$.}
Choose a collar $c:\partial U\times[0,2)\to U$. The part of
this collar over the attaching region, up to height one, and
the annular part of the handle in $W_-$ together form a closed
block
\[
 \partial D^k\times D^q\times[-1,1] .
\]
For $0\le s\le1$ the point $(u,y,s)$ represents $c(e(u,y),s)$.
For $-1\le s\le0$ it represents $((1+s/2)u,y)$ in the handle.
The formulas agree at $s=0$ under the attachment and give no
other identifications. Compactness makes this parametrization a
homeomorphism onto the closed block. Put
\[
 U_0=U\setminus
       c\big(e(\partial D^k\times\Int D^q)\times[0,1)\big).
\]
In the coordinates just described the two spaces are
\[
\begin{aligned}
 W_- &= U_0\cup\bigl(\partial D^k\times D^q\times[-1,1]\bigr),\\
 U   &= U_0\cup\bigl(\partial D^k\times D^q\times[0,1]\bigr).
\end{aligned}
\]
The compression must fix the overlap with $U_0$, namely the top
of the block and the part of its side wall in the collar.
For $q\ge1$ the affine rescaling
$s\mapsto(s+1)/2$ would move every point of the side wall at
$s=0$, where the map must agree with the identity on $U_0$.
We therefore construct a homeomorphism
\begin{equation}\label{compress}
 D^q\times[-1,1]\ \longrightarrow\ D^q\times[0,1]
\end{equation}
fixing $D^q\times\{1\}$ and $\partial D^q\times[0,1]$ pointwise.
For $q\ge1$ prescribe on the rest of the boundary
\begin{equation}\label{cap}
 (y,-1)\longmapsto(y/2,0),\qquad
 (w,s)\longmapsto((1+s/2)w,0)\quad(|w|=1,\ -1\le s\le0).
\end{equation}
At $|y|=1$ and $s=-1$ both formulas give $(y/2,0)$. At $s=0$
the second gives $(w,0)$, as required on the fixed side wall.
The two pieces map homeomorphically onto the closed ball of
radius $1/2$ and the complementary closed annulus in the bottom
face, respectively. Their images meet precisely along the image
of their common edge. Together with the identity on the rest of
the boundary they give a boundary homeomorphism by compactness.
Extend over the two convex bodies by mapping center to center
and preserving the fractional distance along each radius.
This gives \eqref{compress}. For $q=0$ there is no side wall,
and the increasing affine map of intervals suffices.

Take the product of \eqref{compress} with the identity on
$\partial D^k$ and use the identity on $U_0$. By invariance of
domain $e(\partial D^k\times\Int D^q)$ is open in $\partial U$,
so $U_0$ is closed in $U$ and hence in $W_-$.

We check where the two maps must agree. For $s<0$ the block
lies outside $U$. Its part with $0\le s\le1$ is the block in
$U$. For $0\le s<1$ a point of this block belongs to $U_0$
precisely when $y\in\partial D^q$, while at $s=1$ every point
belongs to $U_0$. In both decompositions the intersection is
\[
 \partial D^k\times\bigl((D^q\times\{1\})\cup
                      (\partial D^q\times[0,1])\bigr).
\]
The product map and the identity agree on this set, which they
fix pointwise. They therefore glue to a homeomorphism $W_-\to U$.
When $q=0$, the attaching image is open and closed
in $\partial U$. There is no side wall and the intersection is
just the top face.

If $J\ne\varnothing$, apply Lemma~\ref{trans} and extend the
isotopy over $W$ as in Section~\ref{sec:trans}. Move the sets in
\eqref{half} by the resulting homeomorphism.
The piece $W_+$ remains a ball. Since $W_-$ is still
homeomorphic to $U$, it inherits the decomposition obtained
by omitting the last handle of $W$.
Lemmas~\ref{local} and~\ref{preserve} give a face decomposition
satisfying \eqref{link}, also for the intervals ending at $\hat 1$.
Before the next cut we choose the collars of Lemma~\ref{collar}
for the new decomposition. Only the faces and their inclusions
from the preceding cuts are needed at this stage.

\emph{Completion of the induction.}
For fixed $m$ count the handles in the chosen decompositions
of all $m$-faces still to be cut. Transfer to $W_-$ the
decomposition of $U$ obtained by omitting the last handle.
If $U$ is disconnected, the handles in each component, taken
in their original order, decompose that component. Indeed, the
closed image of a handle is connected and no attachment in $U$
joins distinct components of $U$.

Omit from the count those components that are balls. Each cut
decreases the count by at least one, since it affects other $m$-faces only
on their boundaries. New faces of smaller dimension enter at
later stages. Cutting them leaves the higher-dimensional balls
unchanged as subsets. Both inductions are finite.

\emph{The four-dimensional faces.}
Let $V$ be a four-face. By Definition~\ref{faces} it lies in an
$n$-face. By \eqref{link} the dimensions in a saturated chain
between them increase by one at each step. Hence $V$ lies in
the boundary of a five-ball $B$. Invariance of domain makes
$V^\circ$ open in $\partial B\cong\Sp^4$, so it is orientable.
A boundary collar extends the orientation over $V$.

If $V$ is closed, it is both open and closed in $\partial B$,
so $V=\partial B$. Cut it into closed hemispheres along an
equator, using a homeomorphism with $\Sp^4$. Here $J=\varnothing$,
and Lemma~\ref{preserve} gives the interval condition.
Distinct closed four-faces are disjoint, so we may make these
cuts successively.
\end{proof}

Two triangulations of a common boundary need not agree.
A collar lets us keep both of them unchanged. We use this
first on the faces of dimension at most three and again in
Lemma~\ref{four} to match the boundary maps on a four-face.

\Needspace{7\baselineskip}
\pdfbookmark[3]{Collars with prescribed end triangulations}{map.collarends}%
\begin{lemma}[Collars with prescribed ends]\label{prescribedends}
Let $N$ be a closed manifold of dimension at most three with finite
triangulations $\alpha_i:|K_i|\to N$, $i=0,1$. Then $N\times[0,1]$
admits a finite PL manifold triangulation inducing exactly
$\alpha_0$ and $\alpha_1$ at the two ends. Each end is a full
subcomplex.
\end{lemma}

\begin{proof}
The change of markings $h_0=\alpha_1^{-1}\alpha_0$ need not be PL.
We isotope it to a PL homeomorphism $h_1$ and glue two half
collars by $h_1$. Only the middle level needs subdivision.

Both triangulations give PL structures
by~\cite[Proposition~3.11(b)]{FNOP}, with the zero-dimensional
case immediate. We use Moise's theorem~\cite{Moise} in the isotopy
form of~\cite[Theorem~8.3A and the following paragraph]{FQ}.
In dimension three the cited theorem gives the isotopy directly. In dimension
two apply it to $h_0\times\id_{[0,1]}$ and restrict to the bottom
boundary. During the isotopy the image of each boundary component
stays in its original target component. For each circle use PL
circle coordinates and choose a linear circle map of the same
degree as $h_0$. Linear interpolation of lifts to the real line
preserves strict monotonicity and the common increment under
translation by one, so it descends to an isotopy. In dimension zero
there is nothing to change.

Take subdivisions $L_i$ of $K_i$ such that $h_1:L_0\to L_1$ is a
simplicial isomorphism. Triangulate $|K_0|\times[0,1/2]$ and
$|K_1|\times[1/2,1]$ with end triangulations $(K_0,L_0)$ and
$(L_1,K_1)$, respectively. Treat the prisms over original simplices
$\tau$ in order of increasing $\dim\tau$. The bases have prescribed
triangulations and the sides have already been triangulated, so we
can cone the boundary simplices to an interior point of the prism.
Glue by $h_1$ at the middle level. Using the above isotopy $h_t$,
mark the result in $N\times[0,1]$ by
\begin{equation}\label{mark234}
 (x,t)\longmapsto
 \begin{cases}
   (\alpha_0(x),t), & 0\le t\le 1/2,\\
   (\alpha_0 h_{2-2t}^{-1}(x),t), & 1/2\le t\le 1 .
 \end{cases}
\end{equation}
At the seam the second formula sends $(h_1(x),1/2)$ to
$(\alpha_0(x),1/2)$. The inverse family of an isotopy is continuous,
so the two formulas give a continuous bijection, hence a homeomorphism
by compactness. Its end markings are $\alpha_0$ and
$\alpha_0h_0^{-1}=\alpha_1$.

In each half of the collar both boundary levels are full
subcomplexes. Indeed, height is affine on every simplex, so a
simplex with all its vertices on one level lies in that level.
Gluing by the simplicial isomorphism at the middle therefore gives
a simplicial complex. It is a PL manifold there, as is seen by
using $h_1$ on the base and the identity in the normal direction.
\end{proof}

\begin{proof}[Completion of the proof of Proposition~\ref{decomp}]
Triangulate the faces in increasing dimension, starting with the
vertices. For a face $F$ with boundary choose a collar
$c:\partial F\times[0,2)\to F$ and remove only
$c(\partial F\times[0,1))$. The compact remainder is homeomorphic
to $F$. Indeed, reparametrize the collar by an increasing
homeomorphism $[0,2)\to[1,2)$ equal to the identity on $[3/2,2)$,
and use the identity elsewhere. The boundary of the remainder is
$c(\partial F\times\{1\})$. Give the remainder a finite PL
triangulation~\cite[Theorem~3.6(2a)]{FNOP}. The previously
triangulated proper faces give a triangulation of $\partial F$.
Since $\dim\partial F\le2$, this is a PL manifold triangulation
by the low-dimensional result above. Apply Lemma~\ref{prescribedends}
with this triangulation at the outer end and the boundary
triangulation of the remainder at the inner end. The
inner end is full in the collar, so the gluing is simplicial even
if the boundary is not full in the remainder. The two PL half-space
charts fit together along the common boundary triangulation.
Triangulate a face without boundary directly.

To distinguish simplices in different faces after gluing,
subdivide each new face barycentrically relative to its
original boundary. Keep the boundary subcomplex and, in order
of increasing dimension, cone the subdivided boundary of each
remaining simplex to its barycenter. Each simplex outside the
boundary now has a vertex interior to the face. Since distinct
faces of the same dimension meet in unions of common proper
faces, their triangulations agree there and no two distinct
simplices acquire the same vertices. The resulting finite
complex maps continuously and bijectively onto the union of the
faces of dimension at most three, hence homeomorphically by
compactness.
\end{proof}

\section{Construction of the branched covering}\label{sec:construction}

For $n=4$ the fourfold covering of Lemma~\ref{core} with empty
boundary suffices. For $n\ge5$ the boundary map of each four-face
is already prescribed by the coloring of the lower faces.
A collar reconciles this coloring with the fourfold covering
(Lemma~\ref{four}). All higher faces are balls, so the only
remaining extensions are cones.

Coning preserves the absolute value of the local degree along
an open cone ray over an interior value. Its effect on the sign
depends only on the two incident faces (Lemma~\ref{cone}). We can
therefore use the signs to lift the map to the double, just as in
Alexander's construction (Lemma~\ref{degree}).

\subsection{Local degree}
We use orientation-preserving coordinates. At a boundary point
$x$ of a $j$-manifold $W$ we have
$H_j(W,W\setminus\{x\};\ZZ)=0$. On a boundary component we
therefore take the local degree of the restriction in dimension
$j-1$. After gluing two pieces along that component we take
the local degree of the glued map in dimension $j$.
Let $g$ be a continuous map between the interiors of two oriented
$j$-manifolds. If $x$ is isolated in its fiber, choose coordinate
neighborhoods $U,V$ of $x,g(x)$ with $g(U)\subset V$ and
$U\cap g^{-1}(g(x))=\{x\}$. The local degree $i(x,g)$ is the integer
by which the induced map
\[
 H_j(U,U\setminus\{x\};\ZZ)\longrightarrow
 H_j(V,V\setminus\{g(x)\};\ZZ)
\]
acts on the orientation generators. Choose a coordinate ball
$\Omega$ whose closure is a closed coordinate ball. Require
$g(\overline\Omega)$ to lie in a single target chart.
If $y$ lies in this chart, misses $g(\partial\Omega)$ and has only
finitely many preimages in $\Omega$, then
\begin{equation}\label{degreefacts}
 \deg(g,\Omega,y)=
       \sum_{z\in\Omega\cap g^{-1}(y)}i(z,g).
\end{equation}
In the target chart regard $g$ as a map to $\RR^j$. The left-hand
side is the multiplier on the orientation generators under
\[
 H_j(\overline\Omega,\partial\Omega;\ZZ)
 \longrightarrow H_j(\RR^j,\RR^j\setminus\{y\};\ZZ).
\]
Factor this map through
$H_j(\overline\Omega,\overline\Omega\setminus g^{-1}(y);\ZZ)$.
By excision the middle group is the direct sum of the local
homology groups at the preimages. The relative fundamental class
of the ball maps to the orientation generator in each summand.
This proves \eqref{degreefacts}, as in the sphere case
of~\cite[proof of Proposition~2.30]{Hat}. For an empty
fiber the middle group is zero. As $y$ varies in a ball missing
$g(\partial\Omega)$, the translates $g-y$ give a homotopy of
maps into $(\RR^j,\RR^j\setminus\{0\})$. Hence the degree is
constant. We always choose $\Omega$ with $g(\overline\Omega)$
in a single chart.

It follows that for a branched covering $f$, $x\in S_f$ precisely
when $i(x,f)>1$. A local homeomorphism has degree one by our
orientation convention. Conversely, let $i(x,f)=1$, put $y=f(x)$
and choose $\Omega$ as above with
$\overline\Omega\cap f^{-1}(y)=\{x\}$. For a ball $V$ about $y$
in the target chart missing $f(\partial\Omega)$ and $w\in V$,
\eqref{degreefacts} gives
\[
 \sum_{z\in\Omega\cap f^{-1}(w)}i(z,f)
    =\deg(f,\Omega,w)=\deg(f,\Omega,y)=1 .
\]
All summands are positive integers, so each $w$ has exactly one
preimage in $\Omega$. The restriction
$f:\Omega\cap f^{-1}(V)\to V$ is a continuous open bijection and
hence a homeomorphism.

\subsection{Fourfold coverings in dimension four}
Piergallini and Zuddas~\cite[Theorem~2.3 and \S4, item~2]{PZ}
treat the closed case and discuss manifolds with boundary.
For the four-faces we need a separate target sphere for each
boundary component and a single point of local degree four
over one interior value (see \eqref{pl:model}).

\begin{lemma}\label{core}
Let $V$ be a compact connected oriented topological four-manifold
with $r\ge0$ boundary components and let $a\in V^\circ$. There is
a continuous open surjection
\begin{equation}\label{base}
 \bar q:V\longrightarrow Y=\Sp^4\setminus\bigcup_{\ell=1}^r\Int B_\ell^4,
 \qquad \bar q^{-1}(\partial Y)=\partial V ,
\end{equation}
where $B_1^4,\ldots,B_r^4$ are disjoint locally flat closed PL
four-balls. Each fiber has at most four points. With a suitable
orientation of $Y$, the local degrees in $V^\circ$ are positive and
\[
                 \bar q^{-1}(\bar q(a))=\{a\},\qquad i(a,\bar q)=4 .
\]
There is a PL structure on $V\setminus\{a\}$ for which $\bar q$
is PL on this set. With the induced structure on $\partial V$,
the boundary map is non-degenerate and PL. The components
$N_1,\ldots,N_r$ of $\partial V$ can be indexed so that each
restriction $\bar q|_{N_\ell}:N_\ell\to\partial B_\ell^4$ is a
fourfold PL branched covering.
\end{lemma}

We construct a proper fourfold branched covering of the
punctured target by $V\setminus\{a\}$. Filling in the punctures brings all
four sheets together at $a$.
We follow the one-ended construction of Piergallini and
Zuddas~\cite[Theorem~1.9 and proof of Theorem~1.6]{PZ}.
Lemma~\ref{core:frontiers} gives the connected frontier
required over each separating sphere by their extension theorem.
By Lemma~\ref{core:piece}, the full preimage of that sphere in
either adjacent piece is precisely the common frontier.

\Needspace{7\baselineskip}
\pdfbookmark[3]{Connected frontiers}{map.front}%
\begin{lemma}[Connected frontiers]\label{core:frontiers}
Let $V,a$ be as in Lemma~\ref{core}. The punctured manifold
$V^*=V\setminus\{a\}$ admits a PL structure and an exhaustion
by compact connected PL submanifolds $K_i$ containing $\partial V$
in their relative interiors. The frontiers $F_i$ are connected
closed PL three-manifolds. The successive pieces $W_0=K_0$ and
$W_i=K_i\setminus\Int_{V^*}K_{i-1}$, $i\ge1$, are connected
and form a locally finite family.
\end{lemma}

\begin{proof}
The smoothing theorem of Freedman and Quinn~\cite[\S8.2]{FQ}
applies since $\{a\}$ meets each compact component of $V$.
It gives a smooth structure on $V^*$, hence a PL
structure~\cite[Theorem~3.4(2)]{FNOP}. Small punctured balls
about $a$ are connected, so $V^*$ has one end.

We choose $K_i$ with connected complement and
$H_1(K_i)\to H_1(V^*)$ surjective. Mayer--Vietoris then forces
the frontier to be connected.

\emph{A compact neighborhood carrying the first homology.}
Let $B$ be an open coordinate ball about $a$ whose closure lies
in the same chart in $V^\circ$. The manifold $V^*$ is connected
since paths can be moved off $a$ in a small ball. Radial expansion
in $B\setminus\{a\}$ towards $\partial B$ gives a strong deformation
retraction of $V^*$ onto $V\setminus B$. Thus $V\setminus B$ is
compact and connected. In a locally finite PL triangulation of
$V^*$ assign value zero to the vertices of all closed simplices
meeting $V\setminus B$ and value one to all other vertices.
Extend affinely over each simplex to obtain $h$. Then
\[
           W=h^{-1}([0,1/2])
\]
contains a relative neighborhood of $V\setminus B$. The vertices
of value zero are finite in number, and the union of their compact
closed stars contains $W$. Thus $W$ is compact. Every point in
$W$ can be joined within its carrier by a segment in $W$ to a
vertex of value zero. All such vertices belong to the connected
union of the closed simplices meeting $V\setminus B$, which lies
in $W$. Hence $W$ is connected.

The level $h^{-1}(1/2)$ misses $\partial V$. To prove local
flatness we use $h$ as one of the four local coordinates.
Let $\tau$ be the carrier of a point on this level and choose
vertices $u,v$ of $\tau$ with $h(u)=0$ and $h(v)=1$.
Where all coordinates of $\tau$ are positive,
retain those other than the two at $u,v$, and use $h$ and the
unnormalized barycentric coordinates outside $\tau$. The latter
coordinates range over a cone on the link. The inverse is given by
\[
 \lambda_v=h-\sum_{w\ne u,v}h(w)\lambda_w,\qquad
 \lambda_u=1-\lambda_v-\sum_{w\ne u,v}\lambda_w .
\]
These formulas are affine on each coface and agree on intersections.
The positivity conditions are open. If $\dim\tau=\ell<4$,
the link is a PL $(3-\ell)$-sphere, and its cone is PL Euclidean
near the vertex. There are $\ell-1$ remaining coordinates in
$\tau$, the coordinate $h$ and $4-\ell$ cone coordinates, giving
$(\ell-1)+1+(4-\ell)=4$ in all. For $\ell=4$ there are no cone
variables. Thus $h=1/2$ is a coordinate hyperplane, with the two
sides distinguished by the sign of $h-1/2$. It follows that $W$
is a compact PL four-manifold with locally flat closed
three-manifold frontier in $V^*$.

\emph{A connected complement.}
There are only finitely many components of $V^*\setminus W$.
Indeed, the outer half-space at a frontier point belongs to a
unique component, locally constant along the frontier. Thus each
of the finitely many frontier components is adjacent to a single
complementary component. A component whose closure missed the
frontier would be both open and closed in $V^*$.

Let $L$ be the closure in $V^*$ of the component containing a
small punctured ball about $a$. Form $K$ by adjoining to $W$
the closures of all the other components. These closures miss
a neighborhood of $a$ and are compact. Adjoining them restores
the outer half-space along whole components of the frontier.
Thus $K$ is a compact connected PL manifold, and $F=K\cap L$
is a nonempty closed PL three-manifold disjoint from $\partial V$.
It is a union of boundary components on each side.
Take collars of $F$ in $K$
and in $L$ and identify their zero sections by the identity on $F$.
This gives a bicollar $F\times(-1,1)$ in $V^*$.

\emph{The frontier.}
To see that $F$ is connected, thicken $K$ and $L$ across $F$
in this bicollar. The two open sets so obtained retract by
deformation onto $K$ and $L$, and their intersection onto $F$.
The Mayer--Vietoris sequence with integer coefficients gives
\begin{equation}\label{core:mv}
 H_1(K)\oplus H_1(L)\longrightarrow H_1(V^*)
 \longrightarrow \widetilde H_0(F)\longrightarrow 0 .
\end{equation}
Here $\widetilde H_0(K)\oplus\widetilde H_0(L)=0$ by connectedness.
The inclusion $V\setminus B\hookrightarrow V^*$ factors through
$K$ and is a homotopy equivalence by the retraction above.
Hence $H_1(K)\to H_1(V^*)$ is onto. Exactness now gives
$\widetilde H_0(F)=0$, proving that $F$ is connected.

Repeat with balls of radii tending to zero, each with closure
disjoint from the preceding $K$. This gives an exhaustion
$K_0,K_1,\ldots$ with $K_i\subset\Int_{V^*}K_{i+1}$.
Denote the frontiers by $F_i$ and put
\[
 W_0=K_0,\qquad W_i=K_i\setminus\Int_{V^*}K_{i-1}\quad(i\ge1).
\]
Since interiors are relative to $V^*$, only $W_0$ meets
$\partial V$. For $i\ge1$ any component of $W_i$ missing
$F_{i-1}$ would be open in $K_i\setminus K_{i-1}$, hence
open in $K_i$, and closed there by compactness. This contradicts
the connectedness of $K_i$, since $K_{i-1}\ne\varnothing$.
Every component therefore meets the connected set $F_{i-1}$,
so $W_i$ is connected. The pieces inherit their orientations
from $V^*$ and have boundaries
\[
     \partial W_0=\partial V\sqcup F_0,\qquad
     \partial W_i=F_{i-1}\sqcup F_i\quad(i\ge1).
\]
Every compact subset of $V^*$ lies in the relative interior of
some $K_j$, hence meets only finitely many pieces.
\end{proof}

Along a common frontier, the two pieces must cover opposite
sides of the same sphere. The following observation lets us
check this on each piece separately.

\Needspace{8\baselineskip}
\pdfbookmark[3]{Openness and orientation on a compact piece}{map.piececriterion}%
\begin{lemma}[Local degrees on a compact piece]\label{core:piece}
Let $q_i:W_i\to T_i$ be a non-degenerate PL map of compact connected
oriented PL four-manifolds with nonempty boundary. Suppose that
$q_i$ restricts to an ordinary fourfold covering off a closed
subpolyhedron $E_i\subset T_i$ of dimension at most two and
that $q_i|_{\partial W_i}:\partial W_i\to\partial T_i$ is an
orientation-preserving PL branched covering.
Then $q_i$ is open, has at most four points in each fiber,
satisfies $q_i^{-1}(\partial T_i)=\partial W_i$ and has positive
local degree in the interior.
\end{lemma}

\begin{proof}
In suitable triangulations $q_i$ is injective on each simplex.
Thus its fibers are finite by compactness, and $q_i^{-1}(E_i)$
is a closed subpolyhedron of dimension at most two.

The complement of such a subpolyhedron in a connected PL
four-manifold is path connected. Indeed, in a small convex
coordinate ball or half-ball, join two points of the complement
to an interior point outside the affine spans of either
endpoint with each excluded simplex. These finitely many spans
have dimension at most three, and the two segments miss the
subpolyhedron. A finite chain of overlapping charts suffices
to join any two points.

Within any neighborhood of $x\in W_i$ take a relatively open
neighborhood $U$ of $x$ with compact closure and
$\overline U\cap q_i^{-1}(q_i(x))=\{x\}$. Take a small coordinate
ball or half-ball $D$ about $q_i(x)$ disjoint from
$q_i(\operatorname{Fr}_{W_i} U)$. Then
\[
             q_i(U)\cap D=q_i(\overline U)\cap D
\]
is relatively closed in $D$. It meets $D\setminus E_i$ since
$q_i^{-1}(E_i)$ has empty interior. By the covering property
the intersection is open in $D\setminus E_i$. Connectedness
and density of $D\setminus E_i$ now give $D\subset q_i(U)$,
proving openness. Five points in one fiber would have disjoint
open neighborhoods whose images share a regular value, contrary
to the degree of the ordinary covering.

\emph{Orientation and boundary.}
A local homeomorphism preserves the distinction between interior
and boundary points, by local homology in the top dimension.
The sign of $q_i$ is constant on the connected set
$W_i^\circ\setminus q_i^{-1}(E_i)$. Since $\partial T_i$ is a
nonempty three-manifold and
$\dim E_i\le2$, the set $\partial T_i\setminus E_i$ is nonempty.
Near points over $\partial T_i\setminus E_i$ this sign is positive
by the prescribed boundary map. Indeed, a local homeomorphism of
half-spaces has the same sign in the interior and on the induced
boundary orientations. This follows by taking the boundary of the
relative fundamental class of a small closed half-ball and
restricting to an interior point of its flat face.

Suppose an interior point $x$ maps to $\partial T_i$. Regard
the target half-space chart as a subset of $\RR^4$. Choose a
coordinate ball $\Omega$ about $x$ such that $\overline\Omega$
lies in $W_i^\circ$, meets the fiber only at $x$ and maps
into the chart. Take a Euclidean
ball about $q_i(x)$ missing $q_i(\partial\Omega)$. By openness
it contains a regular interior value in $q_i(\Omega)$. Each
preimage in $\Omega$ contributes $+1$, giving positive degree
by \eqref{degreefacts}. In the opposite open half-space the
degree is zero, contradicting constancy on the ball. Since the
prescribed map carries boundary to boundary, we have
$q_i^{-1}(\partial T_i)=\partial W_i$.

For $x$ over the interior, the same sum at a nearby regular
value gives $i(x,q_i)>0$.
\end{proof}

\Needspace{5\baselineskip}
\pdfbookmark[3]{Fourfold coverings of compact pieces}{map.pieces}%
\begin{proof}[Proof of Lemma~\ref{core}]
Take the pieces $W_i$ of Lemma~\ref{core:frontiers}. We prescribe
one fourfold covering on each $F_i$ before extending it over
either adjacent piece.

\emph{The target.}
In the double of a four-simplex choose disjoint small closed
four-simplices $B_1^4,\ldots,B_r^4,D_0$ in the interior of one
copy. Take $D_i\subset\Int D_{i-1}$ homothetic about a fixed
interior point $b_0$, with $\bigcap_i D_i=\{b_0\}$.
The closed complement of each of these simplices in $\Sp^4$
is a standard PL ball. Indeed, the region between its boundary
and that of the original four-simplex is a PL collar. A common
radial fan from an interior point of the smaller simplex cuts the
region into truncated cones. Triangulating them as prisms with a
common vertex ordering gives the collar. Attaching it to the other
copy of the four-simplex leaves a PL ball. Put
\[
 T_0=Y\setminus\Int D_0,\qquad
 T_i=D_{i-1}\setminus\Int D_i\quad(i\ge1).
\]
These pieces form a locally finite decomposition of
$Y_0=Y\setminus\{b_0\}$. The balls whose interiors we delete
from $\Sp^4$ to form $T_0$ are $B_1^4,\ldots,B_r^4,D_0$.
For $T_i$, $i\ge1$, they are $\Sp^4\setminus\Int D_{i-1}$
and $D_i$.

Pair the $r$ components of $\partial V$ in $\partial W_0$ with
the spheres $\partial B_\ell^4$ in $\partial T_0$. On the
successive pieces $W_i\to T_i$ the correspondence is
\[
 F_{i-1}\longrightarrow\partial D_{i-1},\qquad
 F_i\longrightarrow\partial D_i\qquad(i\ge1).
\]
As the $K_i$ exhaust $V^*$, the $D_i$ shrink to $b_0$.

\emph{The boundary coverings.}
For each pair choose a simple fourfold PL branched covering
that preserves orientation and is ribbon fillable.
Recall from~\cite[Definition~1.3]{PZ} that a simple
branched covering $N\to\Sp^3$ is \emph{ribbon fillable} if it
extends to a simple branched covering $H\to B^4$ of the same
degree, where $\partial H=N$ and the branch set is a ribbon
surface. The choice of $H$ is immaterial. The extension theorem
will give a covering on the specified manifold $W_i$.

As in~\cite[discussion after Definition~1.3 and proof of
Theorem~1.6]{PZ}, take an integral surgery presentation
of the closed connected oriented PL three-manifold $N$ and stabilize
the resulting ribbon fillable simple covering to degree four. Postcompose
with a reflection of the target three-sphere if necessary.
Ribbon fillability is invariant under PL equivalence.

For each $i\ge0$ choose $\varphi_i:F_i\to\partial D_i$ once for
both adjacent pieces, using the orientations induced by $W_i$
and $T_i$. Passing to $W_{i+1}$ and $T_{i+1}$ reverses both
induced boundary orientations, so the same $\varphi_i$ preserves
orientation on either side.
For $i\ge1$ the prescribed boundary map is
\[
 \varphi_{i-1}\sqcup\varphi_i:
 \underbrace{F_{i-1}\sqcup F_i}_{\partial W_i}
 \longrightarrow
 \underbrace{\partial D_{i-1}\sqcup\partial D_i}_{\partial T_i},
 \qquad \deg\varphi_{i-1}=\deg\varphi_i=4 .
\]
On $\partial W_0$ use the $r$ coverings of the spheres
$\partial B_\ell^4$ together with $\varphi_0$, or just
$\varphi_0$ if $r=0$. Each boundary sphere has exactly one
source component over it. Every regular fiber therefore has
four points, independently of $r$. The disjoint union is
ribbon fillable by applying the definition to each component.

Now $W_i$ is a compact connected oriented PL four-manifold,
and $T_i$ is obtained by removing the interiors of standard PL
balls, one for each boundary component of $W_i$. By
\cite[Theorems~1.2(a) and~1.4]{PZ},
the boundary covering extends to a simple fourfold PL branched
covering $q_i:W_i\to T_i$. The extension agrees pointwise with
the prescribed map. In particular,
\[
           q_i|_{F_i}=\varphi_i=q_{i+1}|_{F_i}\qquad(i\ge0).
\]
The branch set $E_i=B_{q_i}$ is a properly immersed locally flat
PL surface with transverse double points. By
\cite[Definition~1.1]{PZ}, $q_i$ is non-degenerate and restricts
over $T_i\setminus E_i$ to an ordinary fourfold covering.

Lemma~\ref{core:piece} now gives openness, positive interior
local degrees, at most four points per fiber and
$q_i^{-1}(\partial T_i)=\partial W_i$.

\Needspace{4\baselineskip}
\pdfbookmark[3]{Gluing across a common boundary}{map.glue}%
\emph{Gluing across a common boundary.}
The $q_i$ agree pointwise on common boundaries. Local finiteness
of the two decompositions gives a continuous PL map
\begin{equation}\label{puncture}
         q:V\setminus\{a\}\longrightarrow Y\setminus\{b_0\}.
\end{equation}
One may take a common subdivision on each shared boundary and
extend it into the adjacent pieces. A compact set in the target
meets only finitely many $T_i$. Its preimage is closed in a finite
union of compact pieces, so $q$ is proper.

At a point of $F_i$ the image of every open neighborhood
contains a relative neighborhood on each side of $\partial D_i$,
hence a neighborhood in $Y_0$. Only points of $F_i$ map to
$\partial D_i$, so the fibers there are those of $\varphi_i$.
Thus $q$ is an open surjection, each fiber has at most four
points and $q^{-1}(\partial Y)=\partial V$.

Fix $y\in\partial D_i\setminus(E_i\cup E_{i+1})$ and one point
$z$ over $y$. Choose the local inverse through $z$ on each
side. The common boundary map is injective on a neighborhood
of $z$ in $F_i$. Shrink the target neighborhoods so that both
inverses along $\partial D_i$ take values in this neighborhood.
They agree there. Choose a small coordinate ball $D$ about $y$
in $\Int Y_0$ with $D\cap\partial D_i$ an equatorial disk.
The two inverses on the relatively closed halves $D\cap T_i$
and $D\cap T_{i+1}$ fit together to give a continuous map
$s:D\to\Int V^*$ with $s(y)=z$ and $q\circ s=\id_D$.

Since $s$ is injective, invariance of domain makes $s(D)$ open.
Hence $q|_{s(D)}$ is a homeomorphism onto $D$. Its sign is
constant and equals $+1$ on $s(D\cap\Int T_i)$. It follows that
every value off $\bigcup_i E_i$ has four preimages at which $q$
is a local orientation-preserving homeomorphism, with induced
orientations at the boundary.

The union $\bigcup_i E_i$ is a closed, locally finite
subpolyhedron of $Y_0$ of dimension at most two. For $x\in F_i$
with $q(x)\in E_i\cup E_{i+1}$ choose an isolating ball
$\Omega$ as in \eqref{degreefacts}. A ball about $q(x)$
missing $q(\partial\Omega)$ meets $q(\Omega)$ in an open
neighborhood of $q(x)$. Choose a regular value $y$ there
in the interior of an adjacent piece. Then
\[
 i(x,q)=\deg(q,\Omega,y)=\#\bigl(q^{-1}(y)\cap\Omega\bigr)>0 .
\]

\emph{The added point.}
Set $\bar q(a)=b_0$. By construction $\bar q^{-1}(b_0)=\{a\}$.
The complement in $Y$ of any open neighborhood of $b_0$ is a compact
subset of $Y_0$. Its preimage is compact in $V^*$ by properness,
which proves continuity at $a$.

For each open neighborhood $U$ of $a$ we have
\[
 b_0\in Y\setminus\bar q(V\setminus U)\subset\bar q(U).
\]
The middle set is open by compactness of $V\setminus U$, so
$\bar q$ is open at $a$ as well.

Choose a small coordinate ball $\Omega$ about $a$ as in
\eqref{degreefacts}. A ball about $b_0$ missing the compact
set $\bar q(V\setminus\Omega)$ contains $D_{i-1}$ for all
large $i$. For such an $i$ take $y\in\Int T_i\setminus E_i$.
All four preimages lie in $\Omega$, each with local degree
one. Since the ball also misses $\bar q(\partial\Omega)$,
\[
 i(a,\bar q)=\deg(\bar q,\Omega,b_0)=\deg(\bar q,\Omega,y)
 =\sum_{x\in\bar q^{-1}(y)}i(x,\bar q)=4 .
\]
On each component of $\partial V$ the map is the prescribed
fourfold PL branched covering of the corresponding sphere.
\end{proof}

\begin{remark}
The number of balls deleted from $\Sp^4$ matters. For example,
let $V$ be the complement of the interiors of five disjoint
standard closed four-balls in $\Sp^4$. Suppose that
$g:V\to D^4$ is a continuous open surjection and that
$g^{-1}(\partial D^4)=\partial V$. For every relatively open
$U\subset V$ we have
\[
 g(U\cap\partial V)=g(U)\cap\partial D^4,
\]
so $g|_{\partial V}$ is open. Each component of $\partial V$
is open in $\partial V$ and compact. Its image is therefore
both open and closed in $\Sp^3$, hence all of $\Sp^3$. Each
boundary value has at least five preimages.
\end{remark}

\subsection{The boundary maps of the four-dimensional faces}

For $n\ge5$ fix the decomposition of Proposition~\ref{decomp}.
Write $M_j$ for the union of all faces of dimension at most $j$.
Let $\Delta^k=[v_0,\ldots,v_k]$, with $\Delta^j=[v_0,\ldots,v_j]$
for $j<k$.

On the boundary of each four-face the coloring must agree with
the coloring of the lower faces. In the interior we want the
coloring to fold along a facet through the distinguished value.
The lift to the double will separate the two sides of this facet
and recover the original local degree four (Lemma~\ref{pl:exception}).

For a finite triangulation $K$ of dimension at most $j$, define
on its first barycentric subdivision $\sd K$ the map
\begin{equation}\label{color}
 c_K: |K|\longrightarrow\Delta^j,\qquad
 c_K(b_\tau)=v_{\dim\tau}\quad(\varnothing\ne\tau\in K),
\end{equation}
where $b_\tau$ is the barycenter of $\tau$, and extend affinely
over each chain simplex. The dimensions in a strict chain are
distinct, so $c_K$ is injective on every simplex of $\sd K$.
It maps the interior of each $j$-simplex of $\sd K$ homeomorphically
onto $\Int\Delta^j$ and all lower-dimensional simplices of $\sd K$
into the boundary. If $g:K\to K'$ is a non-degenerate simplicial map, then
$g(b_\tau)=b_{g(\tau)}$ and hence
\begin{equation}\label{natural}
 c_{K'}\circ g=c_K .
\end{equation}
This also applies to the inclusion of a subcomplex, with the
smaller target simplex identified with the face spanned by the
first vertices. Take the triangulation $K_3$ of $M_3$ given by
Proposition~\ref{decomp} and put $p_3=c_{K_3}:M_3\to\Delta^3$,
using the empty map when $M_3=\varnothing$.

\begin{lemma}[The map on the four-faces]\label{four}
Fix $u\in\relint\Delta^3$. There is a continuous map
$p_4:M_4\to\Delta^4$ with finite fibers extending $p_3$.
On each four-face $V$ it has the following properties.

\textup{(i)} The set $R_V=V\cap p_4^{-1}(\Int\Delta^4)$ is open
and dense in $V$, lies in $V^\circ$ and has finitely many connected
components. On each component $p_4$ is an open surjection onto
$\Int\Delta^4$ with nonzero local degree of constant sign.

\textup{(ii)} On the core $V'$ left after removing an open boundary
collar, $p_4=c_{K_Y}\circ\bar q$, where $\bar q:V'\to Y$ is as in
Lemma~\ref{core} and $K_Y$ is a finite PL triangulation of $Y$. For a point
$a_V\in\Int V'$ and $b_V=\bar q(a_V)$ we have
\[
 \bar q^{-1}(b_V)=\{a_V\},\qquad i(a_V,\bar q)=4,\qquad
 p_4(a_V)=c_{K_Y}(b_V)=u.
\]
The point $b_V$ lies in the relative interior of a three-simplex
$\gamma_V$ of $\sd K_Y$ in $Y^\circ$. Its colors are $0,1,2,3$,
and its two incident four-simplices have opposite coloring signs.
\end{lemma}

\begin{proof}
Choose a closed collar $L\cong\partial V\times[0,1]$ in $V$ with
outer end $\partial V$ and inner end the boundary of the remaining
compact manifold $V'$. We may extend the collar further into $V$,
so reparametrization of the larger collar gives $V'\cong V$.

\emph{The boundary triangulations.}
Apply Lemma~\ref{core} to $V'$ to obtain $\bar q:V'\to Y$. Choose
a finite PL triangulation $K_Y$ of $Y$ with $\partial Y$ a
subcomplex, and a triangulation $K_1$ of $\partial V'$ such that
\[
 \bar q|_{\partial V'}:K_1\longrightarrow K_Y|_{\partial Y}
\]
is non-degenerate and simplicial. The boundary restriction is a
proper PL map of compact polyhedra, so~\cite[Theorem~3.6(C)]{Hudson}
applies. Explicitly, start with a finite source triangulation on
which each simplex maps affinely and injectively. Triangulate a
common polyhedral refinement of the images and the original target
boundary triangulation. Pull the subdivision of each image back
within its original source simplex. The restrictions agree on common
faces, and overlaps of images create no identifications in the source.
Extend the target subdivision over $Y$ in order of increasing dimension
by coning the subdivided boundary of each remaining simplex to an
interior point.

\emph{The choice of the distinguished value.}
Let $a_V$ be the point of $V'$ given by Lemma~\ref{core}.
For our fixed $u$ we arrange that
\begin{equation}\label{position}
 b_V=\bar q(a_V)\in\gamma_V^\circ,\qquad
 c_{K_Y}(b_V)=u ,
\end{equation}
where $\gamma_V$ is a three-simplex of $\sd K_Y$ contained in
$Y^\circ$ with vertex colors $0,1,2,3$.

Inside any four-simplex take
a smaller concentric homothetic closed four-simplex. Triangulate the
frusta between corresponding facets by a common vertex ordering,
leaving the original boundary fixed. We continue to write $K_Y$
for this refinement, which leaves $K_Y|_{\partial Y}$ and hence
the prescribed map on $K_1$ unchanged. A facet of the smaller
simplex lies in $Y^\circ$ and has exactly two incident four-simplices.
A full flag of faces of this three-simplex
determines a simplex $\gamma_V$ on which $c_{K_Y}$ is an affine
homeomorphism onto $\Delta^3$. The flag has dimensions
$0,1,2,3$. Its only extensions to maximal flags append one of
the two incident four-simplices. Hence $\gamma_V$ itself has
exactly two incident four-simplices in $\sd K_Y$. The color
$4$ is absent on $\gamma_V$. The two incident simplices induce
opposite orientations on this common face, and both map onto
$\Delta^4$. Thus the coloring has opposite signs on them.

Postcompose $\bar q$ with an
orientation-preserving PL homeomorphism compactly supported in
$Y^\circ$ carrying the original image of $a_V$ to the unique
preimage of $u$ in $\gamma_V^\circ$. Such a homeomorphism can
be constructed along a polygonal path joining the two points.
For each short segment take a convex polyhedral ball in a PL
chart containing both endpoints in its interior. Fix its boundary
and map the cone triangulation with vertex at the first endpoint
linearly, simplex by simplex, onto the one with vertex at the
second endpoint. The boundary map of $\bar q$ is unchanged.
Postcomposition preserves the PL structure on the punctured
source, the local degrees and the singleton fiber over the moved value.

\emph{Matching the two ends.}
At the outer end put $K_0=K_3|_{\partial V}$. By
Lemma~\ref{prescribedends} the collar $L$ has a finite
triangulation $K_L$ inducing exactly $K_0$ and $K_1$ on the
two ends. Color the first barycentric subdivisions and put
\begin{equation}\label{p4}
 p_4|_{V'}=c_{K_Y}\circ\bar q,\qquad
 p_4|_L=c_{K_L},\qquad p_4|_{M_3}=p_3 .
\end{equation}
Identify points using the end markings in \eqref{mark234}.
At the inner end we compare $c_{K_Y}\circ\bar q$ and $c_{K_L}$
on $\sd K_1$. Write $g=\bar q|_{\partial V'}$.
For each nonempty $\tau\in K_1$ we have
$c_{K_Y}(\bar q(b_\tau))=c_{K_Y}(b_{g(\tau)})=v_{\dim\tau}$
and $c_{K_L}(b_\tau)=v_{\dim\tau}$. Both maps are affine on every
chain simplex of $\sd K_1$, so they agree pointwise.

At the outer end both restrictions are $c_{K_0}$ by
\eqref{natural} applied to $K_0\subset K_3$. In subsequent common
subdivisions we keep these maps and the original colors fixed.
Since distinct four-dimensional faces meet only in $M_3$, the
maps agree on all intersections. Continuity follows by gluing
over finitely many closed sets, and finiteness of the fibers
follows from \eqref{color} and Lemma~\ref{core}. The map may
still fold along either end of the collar.

In the collar the components of $R_V$ are the open
four-simplices of $\sd K_L$. In the core $V'$ they are the
components of $\bar q^{-1}(\sigma^\circ)$ for four-simplices
$\sigma$ of $\sd K_Y$. These sets exhaust $R_V$ since both
ends of the collar map into $\Delta^3$ by \eqref{color}.
Their union is dense in $V$ by openness of $\bar q$ and
density of the open four-simplices in each triangulation.

Fix a component $C$ of $\bar q^{-1}(\sigma^\circ)$, using
this notation only in the present proof. It is open by local
connectedness and relatively closed in $\bar q^{-1}(\sigma^\circ)$.
For compact $K\subset\sigma^\circ$, the set
$C\cap\bar q^{-1}(K)$ is closed in the compact set $\bar q^{-1}(K)$.
Thus $C\to\sigma^\circ$ is proper. Its image is both open and
closed, hence all of $\sigma^\circ$. Each component meets any
one fiber over $\sigma^\circ$, so there are at most four.

On each open four-simplex of the collar the local degree is the
orientation sign of the affine homeomorphism. On $C$ give $V'$ the
orientation of $V$ and $Y$ the orientation in Lemma~\ref{core}.
Functoriality of local homology gives
\[
 i(x,p_4|_V)=\operatorname{sgn}(c_{K_Y}|_{\sigma^\circ})\,i(x,\bar q),
 \qquad x\in C .
\]
The second factor is positive throughout $C$ by Lemma~\ref{core},
and the first is constant and equal to $+1$ or $-1$. By
\eqref{position}, $p_4(a_V)\in\Delta^3$, so $a_V\notin R_V$.
\end{proof}

\phantomsection\label{fourdata}
Although $\bar q^{-1}(b_V)$ is a singleton, the coloring can
enlarge this fiber. Indeed, on the core of Lemma~\ref{four}\textup{(ii)}
we have
\[
 p_4^{-1}(u)\cap V'
   =\bigsqcup_{\substack{b\in Y\\ c_{K_Y}(b)=u}}\bar q^{-1}(b).
\]
On $V'$ only the summand $\{a_V\}$ over $b_V$ contributes
an initial vertex to $A$. All summands contribute to $C$ in
Section~\ref{pl:sec}.

\subsection{Extension by coning}

For $j>4$ each $j$-face is a ball with boundary map $p_{j-1}$.
Coning adds a coordinate on which the map is the identity.
Keep the orientations of the four-faces in Lemma~\ref{four},
orient intermediate faces arbitrarily and
give each top-dimensional face the orientation induced by $M$ on
its interior. This orientation extends uniquely over a boundary
collar. On a $j$-face $T$ put
$p_T=p_j|_T$. We take local degrees of $p_T$ only on
$R_T=T\cap p_j^{-1}(\Int\Delta^j)$.

\begin{lemma}\label{cone}
For $5\le k\le n$ we can successively extend $p_{k-1}$ to a
continuous map $p_k:M_k\to\Delta^k$ with finite fibers. For each
$k$-face $B$ put
\[
 R_B=B\cap p_k^{-1}(\Int\Delta^k).
\]
Then $R_B\subset B^\circ$ is open and dense in $B$ and has finitely
many connected components. On each component $p_B$ is an open
surjection onto $\Int\Delta^k$ with nonzero local degree of constant
sign.
\end{lemma}

\begin{proof}
For the initial step use $R_F=F^\circ\cap p_4^{-1}(\Int\Delta^4)$
on each four-dimensional face $F$. Let $B$ be a $k$-face. Since
$B$ is a closed topological ball, there is a homeomorphism
\[
 \psi_B:(\partial B\times[0,1])/(\partial B\times\{1\})\longrightarrow B
\]
which is the identity on the base. Indeed, given a homeomorphism
$h:B\to D^k$, take $\psi_B([x,t])=h^{-1}((1-t)h(x))$. Define
\begin{equation}\label{join}
 p_k(\psi_B([x,t]))=(1-t)p_{k-1}(x)+t v_k .
\end{equation}
At $t=1$ the right-hand side is independent of $x$, and at $t=0$
it agrees with the prescribed boundary map. Distinct $k$-faces
intersect only in $M_{k-1}$, so the maps agree on overlaps.
The barycentric coordinate of the target point at $v_k$ determines
$t$. For $t<1$ we need only take a finite fiber of $p_{k-1}$ on
the base of each cone. For $t=1$ each ball contributes just its
cone point.

By \eqref{join} the image belongs to $\Int\Delta^k$ if and only
if $0<t<1$ and $p_{k-1}(x)\in\Int\Delta^{k-1}$.
For $k=5$, the restriction to $M_3$ is $p_3$ and takes values
in $\Delta^3\subset\partial\Delta^4$. In general each face of
dimension less than $k-1$ maps into
$\Delta^{k-2}\subset\partial\Delta^{k-1}$. Thus
\begin{equation}\label{good}
 R_B=\bigsqcup_{\substack{F<B\\\dim F=k-1}}
                \psi_B\big(R_F\times(0,1)\big)
\end{equation}
is a disjoint decomposition of $R_B$.

To prove density, first observe that the union of the open
$(k-1)$-faces is dense in $\partial B$, since the remaining set is
a finite union of closed faces of strictly smaller dimension.
Indeed, if one of these faces contained an open subset of $\partial B$,
its coordinates would give a continuous injection from a nonempty
open subset of $\RR^{k-1}$ into a lower-dimensional Euclidean space.
Composing with the linear inclusion into $\RR^{k-1}$ would contradict
invariance of domain. In each $(k-1)$-face the preimage of the
target interior is dense by Lemma~\ref{four} or the induction
hypothesis. Hence $R_B$ is dense in $B$, including at the base
and the cone point by letting $t$ tend to zero and one, respectively.

Each $F^\circ$ in \eqref{good} is open in $\partial B$ by
invariance of domain. Since each $R_F$ is open in $F^\circ$,
the summands are open in $B$. Their union $R_B$ is therefore
open, and each summand is also closed in $R_B$ because its
complement is the union of the other open summands. On the product of any
component of $R_F$ with $(0,1)$, formula \eqref{join} in the source
and target cone coordinates becomes
\[
 (x,t)\longmapsto(p_{k-1}(x),t).
\]

To compute the local degree we must account for the orientations
in the two cone coordinates. Denote by $\alpha_{BF}$ the sign of
$\psi_B$ on $F^\circ\times(0,1)$ and by $\beta_k$ the sign of
the target coordinate homeomorphism
\[
 (u,t)\longmapsto (1-t)u+tv_k,\qquad
 (u,t)\in\Int\Delta^{k-1}\times(0,1).
\]
Orient both products with the interval factor last. Each sign
is constant since its coordinate domain is connected. The cross
product of a local orientation generator with the positive
generator of the interval generates the local homology of the
product. By naturality $p_F\times\id$ acts on it by
$i(x,p_F)\cdot1$, even where $p_F$ fails to be locally injective.
Consequently
\begin{equation}\label{signed}
 i(\psi_B([x,t]),p_B)=\alpha_{BF}\,\beta_k\, i(x,p_F).
\end{equation}
For a fixed incidence $F<B$, the factor $\alpha_{BF}\beta_k$
is independent of the component of $R_F$. The sign of $i(x,p_F)$
may vary from one component to another. On each component $U$
of $R_F$, however, this sign is constant by induction. Hence
$p_B$ has nonzero local degree of constant sign on
$\psi_B(U\times(0,1))$ and maps this set openly onto
$\Int\Delta^k$. The number of components is finite by
\eqref{good} and the induction hypothesis.
\end{proof}

\subsection{Lifting the map to the double}
The sign in \eqref{signed} selects a copy over $\Int\Delta^n$.
On the boundary the two choices coincide. The following argument
uses no information about the faces of the source.
In dimension $k$ the target is the double
\[
 D\Delta^k=(\Delta^k\times\{+,-\})/{\sim}\ \cong\ \Sp^k,\qquad
 (z,+)\sim(z,-)\quad (z\in\partial\Delta^k).
\]
Give the copies opposite orientations, with the positive copy oriented
by the order of the vertices. Coning a common triangulation of the
boundary to an interior point of each copy gives the standard PL
structure on the sphere.

\begin{lemma}\label{degree}
Let $n\ge1$ and let $P$ be a nonempty closed oriented $n$-manifold.
Suppose $p:P\to\Delta^n$ is continuous with finite fibers,
$R=p^{-1}(\Int\Delta^n)$ is dense, and the local degree of $p$ on
$R$ is nonzero with locally constant sign. Then $p$ lifts to an
orientation-preserving branched covering of $D\Delta^n$.
\end{lemma}

\begin{proof}
Use the sign of $i(x,p)$ to select the copy over the interior.
On the common boundary there is only one choice. Put
\begin{equation}\label{lift}
 f(x)=
 \begin{cases}
 [p(x),\sgn i(x,p)],&x\in R,\\
 [p(x),+]=[p(x),-],&x\notin R.
 \end{cases}
\end{equation}

Local constancy of the sign gives continuity on $R$. If a sequence
converges to a point of $P\setminus R$, its images in either copy
converge to the same boundary point. Thus $f$ is continuous.
Folding the two copies back onto $\Delta^n$ gives $p$, so every
fiber of $f$ lies in the corresponding fiber of $p$. By the choice
of orientations,
\begin{equation}\label{positive}
 i(x,f)=|i(x,p)|>0\qquad (x\in R).
\end{equation}

A single degree calculation proves positivity on the common
boundary and openness everywhere. Fix $x\in P$, an open neighborhood $U$
of $x$, and $y=f(x)$. Since the fiber is finite, choose a
coordinate ball $\Omega$ with
\[
 x\in\Omega\subset\overline\Omega\subset U,\qquad
 \overline\Omega\cap f^{-1}(y)=\{x\}.
\]
Take $\Omega$ small enough that $f(\overline\Omega)$ lies
in one chart about $y$. In this chart choose an open ball $V$
about $y$ missing $f(\partial\Omega)$. By continuity,
$\Omega\cap f^{-1}(V)$ is an open neighborhood of $x$. By
density it contains some $x'\in R$. Put $y'=f(x')$. All
preimages of $y'$ lie in $R$, since $y'$ is interior to one
copy. Constancy of degree on $V$, \eqref{degreefacts} and
\eqref{positive} give
\begin{equation}\label{deg}
 \begin{aligned}
 i(x,f)&=\deg(f,\Omega,y)=\deg(f,\Omega,y')\\
       &=\sum_{z\in\Omega\cap f^{-1}(y')} i(z,f)
         \ \ge\ i(x',f)\ \ge\ 1 .
 \end{aligned}
\end{equation}
For each $w\in V$ the degree $\deg(f,\Omega,w)$ has this same
positive value. Hence $V\subset f(\Omega)\subset f(U)$. This
proves openness, including at cone points and at intersections
of faces. The image is also closed by compactness. Since the
double is connected, $f$ is onto.
\end{proof}

\begin{proof}[Construction of the branched covering in Theorem~\ref{main}]
Let $M$ be connected. For $n=4$ take $r=0$ in Lemma~\ref{core},
postcomposing with a reflection if necessary to respect the given
orientations, cf.~\cite[Theorem~2.3]{PZ}. For
$n\ge5$ take the decomposition in Proposition~\ref{decomp}, construct
$p_4$ by Lemma~\ref{four} and extend it up to $p_n$ by
Lemma~\ref{cone}. The open top-dimensional faces are open in $M$
and their union is dense. Hence $R=p_n^{-1}(\Int\Delta^n)$ is dense
in $M$, and the local degree has constant sign on each of its
components. Lemma~\ref{degree} gives the required branched covering.
Denote the resulting covering by $f_0$ and its degree by $d_0$.
In general $M$ has finitely many components, since they are
open and $M$ is compact. The disjoint union of their coverings
is an open surjection with finite fibers and positive local
degrees. This proves the existence asserted in Question~31.
In Sections~\ref{pl:sec} and~\ref{pl:offA} we identify $A$ and
$C$ and prove the PL assertion, using the same target simplex
for every component.
\end{proof}

\subsection{The degree as a sum over chains of faces}\label{sec:count}

For $n\ge5$ each point over $\Int\Delta^n$ determines a
chain of faces down to dimension four. Summing the absolute
local degrees over a fiber of $p_n$ there gives $2\deg f_0$.

For each four-face $V$ use the triangulations $K_L(V),K_Y(V)$
of \eqref{p4}. Let $t(K)$ denote the number of four-simplices
before barycentric subdivision, including in $K_Y(V)$ the
interior refinement of \eqref{position}. For a $j$-face $B$,
$4\le j\le n$, and $y\in\Int\Delta^j$, put
\[
 m_B(y)=\sum_{x\in p_B^{-1}(y)} |i(x,p_B)|.
\]
The absolute values count both signs in \eqref{lift}, hence
both lifts of $y$ in dimension $n$.

We start in dimension four. For $z\in Y^\circ$ choose disjoint
isolating balls about the points of $\bar q^{-1}(z)$. By
compactness their union contains the full inverse image of a
neighborhood of $z$. Apply \eqref{degreefacts} in each ball
at the same nearby regular value. Summing shows that the local
degrees over $z$ add to four. Barycentric subdivision gives
$5!$ top-dimensional simplices per four-simplex. Each contributes
one on the collar and four through the covering on the core.
Thus
\begin{equation}\label{count4}
 m_V(y)=5!\bigl(t(K_L(V))+4t(K_Y(V))\bigr).
\end{equation}
For $j\ge5$ write $y=(1-t)v+tv_j$ uniquely with
$v\in\Int\Delta^{j-1}$ and $0<t<1$. By the disjoint union in
\eqref{good} and the degree formula \eqref{signed},
\[
 m_B(y)=\sum_{\substack{F<B\\\dim F=j-1}}m_F(v).
\]
Each $y\in\Int\Delta^n$ has two lifts to the double, one in each
copy. Over each lift the local degrees of $f_0$ sum to $d_0$.
Indeed, the pushforward of the fundamental class of $M$ under
$f_0$ is $d_0$ times the target fundamental class. Restricting this
identity to the local homology at either lift and applying excision
at its preimages gives the stated sum. No preimage of $y$ under
$p_n$ lies on the boundary of a top-dimensional face, since
$p_{n-1}$ takes values in $\partial\Delta^n$. Writing $y^+,y^-$
for the two lifts and using \eqref{positive}, we obtain
\[
 \sum_{\dim B=n}m_B(y)
 =\sum_{\varepsilon\in\{+,-\}}\ 
    \sum_{x\in f_0^{-1}(y^\varepsilon)}i(x,f_0)
 =2d_0 .
\]
Iterating the recursion counts a four-dimensional face once for
each chain from that face to an $n$-face. Dividing by two gives
\begin{equation}\label{count}
 d_0=\deg f_0=\frac{5!}{2}
       \sum_{\substack{V=F_4<F_5<\cdots<F_n\\\dim F_j=j}}
                \bigl(t(K_L(V))+4t(K_Y(V))\bigr).
\end{equation}
Indeed, the successive cone coordinates give disjoint sets of
preimages for distinct chains, even when the chains start at the
same four-dimensional face.

The factor $1/2$ in \eqref{count} cancels when we pair the
chains. Indeed, \eqref{link} gives
$L(F_{n-1},\hat 1)\cong_{\mathrm{PL}}\Sp^0$. Each chain ending
at $F_{n-1}$ therefore has exactly two extensions to an $n$-face,
both with the same weight. Hence
\[
 d_0=5!\sum_{\substack{V=F_4<\cdots<F_{n-1}\\ \dim F_j=j}}
       \bigl(t(K_L(V))+4t(K_Y(V))\bigr).
\]
For $n=5$ the truncated chain consists of $V$ alone. Thus the
degree of the covering constructed in this section for $n\ge5$
is divisible by $120$.

\Needspace{6\baselineskip}
\pdfbookmark[3]{A four-ball as target in dimension four}{map.balltarget}%
\begin{shortremark}[A four-ball as target]
In the notation of Lemma~\ref{core}, suppose $r\ge1$ and put
$b_0=\bar q(a)$. For $r=1$ the chosen $Y$ is a standard PL
four-ball. For $r\ge2$ one can still use a four-ball as target
at the cost of increasing the degree and enlarging the fiber
through $a$.
Apply~\cite[Theorem~1.5]{PZ} to the compact connected oriented PL
manifold $Y$ to obtain a $3r$-fold branched covering $s:Y\to D^4$. It is an ordinary
covering off a subpolyhedron $E\subset D^4$ of dimension at most
two. Since $\dim s^{-1}(E)\le2$, the points of $\partial Y$
outside $s^{-1}(E)$ are dense in $\partial Y$. At these points
$s$ is a local homeomorphism, so $s(\partial Y)\subset\partial D^4$
by continuity. The set $\Int Y\setminus s^{-1}(E)$ is connected.
Orient $D^4$ so that $s$ preserves orientation on this set.
The openness and half-space arguments in Lemma~\ref{core:piece} give
$s^{-1}(\partial D^4)=\partial Y$ and positivity of the interior
local degrees. Choose a regular interior value
of $s$ and move $b_0$ to one of its preimages by an orientation-preserving
PL homeomorphism $h$ compactly supported in $Y^\circ$, as in the proof
of Lemma~\ref{four}. Write $y=s(h(b_0))$. For each $z\in s^{-1}(y)$
the points of $\bar q^{-1}(h^{-1}(z))$ contribute a total local
degree of four, by constancy of the interior degree of $\bar q$
as in the proof of \eqref{count4}.
Since $s$ and $h$ have local degree one at the points in question,
we obtain
\[
 \deg(sh\bar q)
 =\sum_{z\in s^{-1}(y)}
     \ \sum_{x\in\bar q^{-1}(h^{-1}(z))}i(x,\bar q)
 =3r\cdot4=12r .
\]
For $z=h(b_0)$ the inner sum consists of the contribution from
$a$ alone, of local degree four. Each of the other $3r-1$ values
of $z$ contributes at least one further point to the fiber through $a$.
\end{shortremark}

\section{Exceptional sets and prescribed fibers}\label{sec:exception}

Two triangulations enter the proof of Theorem~\ref{main}.
The finite one on $C=f_0^{-1}(\Sigma)$ lets us count local
degrees. The locally finite one on $M\setminus A$ gives
ambient PL charts even at points of $C\setminus A$. When
$A=C$, as in Theorem~\ref{product}, every top-dimensional
simplex in the count has weight four.

\subsection{The exceptional simplex}\label{pl:sec}
Let $n\ge5$. By Lemma~\ref{four}\textup{(ii)} all the
distinguished points $a_V$ map to the same $u\in\relint\Delta^3$.
Coning adds the vertices $v_5,\ldots,v_n$ and never introduces
$v_4$. Thus the simplex they span with $u$ lies on the common
boundary of the two copies of $\Delta^n$. Put
\begin{equation}\label{pl:sigma}
 \Sigma=[u,v_5,\ldots,v_n]\subset
 [v_0,v_1,v_2,v_3,v_5,\ldots,v_n],\qquad C=f_0^{-1}(\Sigma).
\end{equation}
Stellarly subdivide the face $\Delta^3$ of the common boundary
at $u$ and cone the resulting subdivision to an interior point in
each copy. Thus $\Sigma$ is a simplex of a triangulation of the
standard PL sphere.

For $n=5$, $\Sigma=[u,v_5]$. In each five-face the segments
of $C$ join the boundary points over $u$ to the cone vertex.
Those of $A$ start at the distinguished points $a_V$.
In every dimension we start with the $a_V$ for $A$ and all
of $p_4^{-1}(u)$ for $C$.

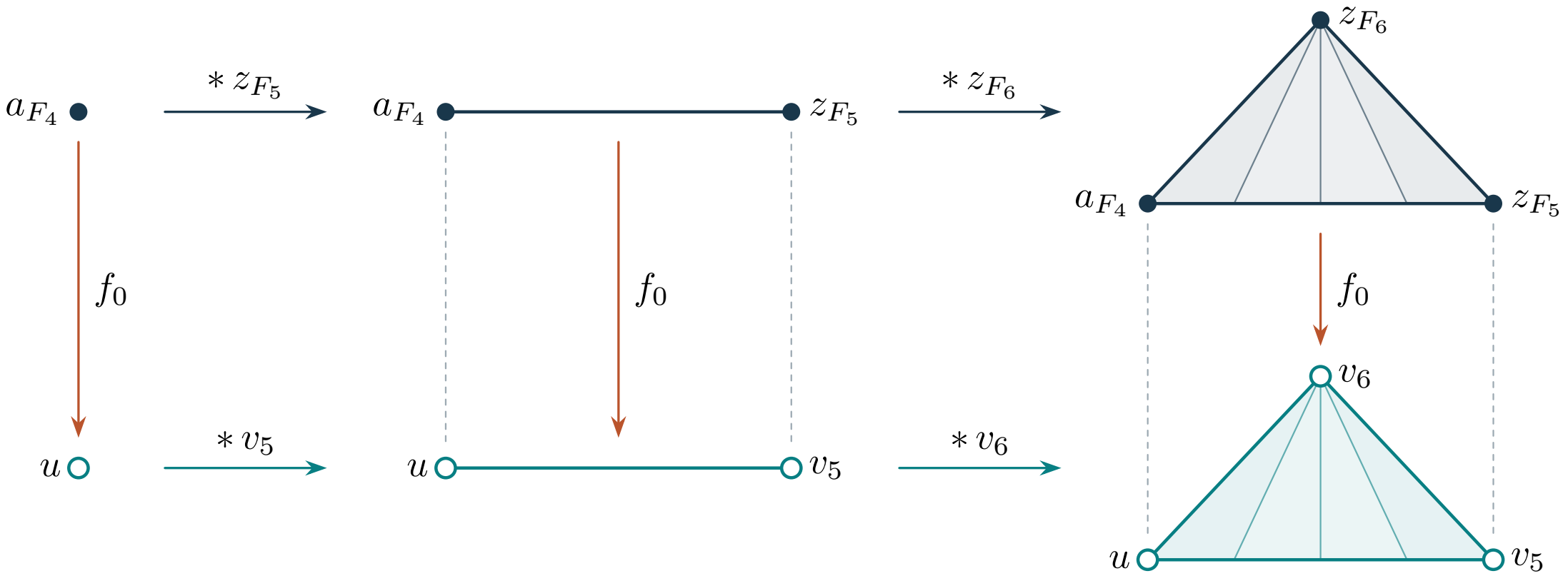
\begin{figure}[htbp]
\centering
\small
\begin{tikzpicture}[
  x=1mm,y=1mm,line join=round,line cap=round,
  every node/.style={font=\small,inner sep=1.25pt},
  conebase/.style={line width=.85pt},
  rulings/.style={line width=.42pt},
  correspondence/.style={draw=ink!43,line width=.42pt,
    dash pattern=on 1.45pt off 1.75pt},
  coneop/.style={line width=.62pt,-{Stealth[length=2mm,width=1.4mm]}},
  restriction/.style={coneop,draw=clay},
  abovept/.style={circle,inner sep=0pt,minimum size=1.65mm,fill=ink},
  belowpt/.style={circle,inner sep=0pt,minimum size=1.8mm,
    fill=white,draw=sea,line width=.85pt}]
\foreach \x in {34,66}
  \draw[correspondence] (\x,6.6) -- (\x,-22.6);
\foreach \x in {99,131}
  \draw[correspondence] (\x,-1.9) -- (\x,-31.1);
\foreach \y/\col in {0/ink,-33/sea}{
  \begin{scope}[yshift=\y mm]
    \draw[conebase,draw=\col] (34,8.5) -- (66,8.5);
    \fill[\col!10] (99,0) -- (131,0) -- (115,17) -- cycle;
    \fill[\col!8!white] (107,0) -- (115,17) -- (123,0) -- cycle;
    \foreach \x in {107,115,123}
      \draw[rulings,draw=\col!63] (115,17) -- (\x,0);
    \draw[conebase,draw=\col] (99,0) -- (131,0) -- (115,17) -- cycle;
  \end{scope}
}
\foreach \x/\y in {0/8.5,34/8.5,99/0}{
  \node[abovept] at (\x,\y) {} node[left=1.1mm] at (\x,\y) {$a_{F_4}$};
  \node[belowpt] at (\x,\y-33) {} node[left=1.1mm] at (\x,\y-33) {$u$};
}
\foreach \x/\y in {66/8.5,131/0}{
  \node[abovept] at (\x,\y) {} node[right=1.1mm] at (\x,\y) {$z_{F_5}$};
  \node[belowpt] at (\x,\y-33) {} node[right=1.1mm] at (\x,\y-33) {$v_5$};
}
\node[abovept] at (115,17) {} node[right=1.1mm] at (115,17) {$z_{F_6}$};
\node[belowpt] at (115,-16) {} node[right=1.1mm] at (115,-16) {$v_6$};
\foreach \a/\b/\j in {8/23/5,76/91/6}{
  \draw[coneop,draw=ink] (\a,8.5) -- node[above=.7mm] {$*\,z_{F_\j}$} (\b,8.5);
  \draw[coneop,draw=sea] (\a,-24.5) -- node[above=.7mm] {$*\,v_\j$} (\b,-24.5);
}
\foreach \x/\a/\b in {0/5.7/-21.7,50/5.7/-21.7,115/-2.8/-13.2}
  \draw[restriction] (\x,\a) -- node[right=.85mm] {$f_0$} (\x,\b);
\end{tikzpicture}
\caption{Successive cones along $F_4<F_5<F_6$ for $n\ge6$, with $\dim F_j=j$.
Horizontal arrows denote coning. The vertical maps are restrictions
of $f_0$. They send $a_{F_4}$ to $u$ and the successive cone
vertices to $v_5$ and $v_6$, taking each cone segment to the
segment joining the images of its endpoints.}\label{fig:cones}
\end{figure}

Let $\mathcal F_{\ge4}$ be the poset of actual faces of dimension
at least four. Write $z_V=a_V$ for a four-dimensional face and let
$z_H$ be the cone point of $\psi_H$ for a higher-dimensional face.
Each strict chain $H_0<\cdots<H_r$ determines an embedded simplex
$[z_{H_0},\ldots,z_{H_r}]$. Starting with $z_{H_0}$, take successive
cones to $z_{H_i}$ in $H_i$. Denote the union of these simplices by $A$.
We include all faces of these iterated cones, in particular the
simplices spanned entirely by cone vertices.
Along a chain $F_4<\cdots<F_n$ with $\dim F_j=j$, each coning
step starting at $a_{F_4}$ raises the dimension by one. The resulting
$(n-4)$-simplex of $A$ maps onto $\Sigma$.
Figure~\ref{fig:cones} shows the first two steps.

\begin{lemma}\label{pl:exception}
The set $C$ admits a finite pure $(n-4)$-dimensional triangulation
in which $A$ is a subcomplex of the same dimension. Moreover,
\begin{equation}\label{pl:a}
 A\cong |\ord(\mathcal F_{\ge4})|,\qquad
 f_0(A)=\Sigma,\qquad A\subset S_{f_0}.
\end{equation}
The map $f_0$ carries each top-dimensional simplex of $C$ affinely
and homeomorphically onto $\Sigma$. In the relative interior of
each top-dimensional simplex of $A$ we have $i(x,f_0)=4$.
\end{lemma}

\begin{proof}
The sets $A$ and $C$ obey the same coning rule. They differ
only in the initial vertices, namely the distinguished points
$a_V$ for $A$ and the entire fiber $p_4^{-1}(u)$ for $C$.

Set $\Sigma_4=\{u\}$ and $\Sigma_j=[u,v_5,\ldots,v_j]$ for $5\le j\le n$.
Folding the double onto $\Delta^n$ is one-to-one over the common
boundary, which contains $\Sigma$. Since $\Sigma\cap\Delta^j=\Sigma_j$, we have
$C\cap M_j=p_j^{-1}(\Sigma_j)$. In particular,
$C\cap M_4=p_4^{-1}(u)$ is a finite set containing all the points
$a_V$. For each $j$-dimensional face $H$, $j\ge5$, \eqref{join} gives
\begin{equation}\label{pl:cutcone}
 C\cap H=\{z_H\}\cup
 \bigl\{\psi_H([x,t]):x\in C\cap\partial H,\ 0\le t<1\bigr\}.
\end{equation}
Indeed, $t$ is the barycentric coordinate of the image at $v_j$.
For $t<1$, division of the remaining coordinates by $1-t$
gives a point of $\Sigma_{j-1}$.

Start with one vertex for each point of $p_4^{-1}(u)$. In
particular, a point in $M_3$ determines a single vertex, common
to all the four-dimensional faces containing it. Suppose we have
triangulated $C$ on the faces of dimension less than $\dim H$ so that
each $C\cap G$, $G<H$, is a subcomplex. Then
\[
                 C\cap\partial H=\bigcup_{G<H}(C\cap G).
\]
The right side is therefore a subcomplex. Cone it to $z_H$
as in \eqref{pl:cutcone}. This leaves every proper subface
unchanged, so the cones for distinct faces of the same dimension
agree on their intersections. Uniqueness of the cone coordinates
gives a continuous
bijection from the resulting finite complex to $C$, hence a
homeomorphism. Starting instead with just the vertices $a_V$ gives
$A$, since $a_V\in H$ precisely when $V\le H$.

\emph{Purity.}
Every face of dimension greater than four is a ball. Its boundary
has a face of codimension one, since finitely many closed faces
of smaller dimension cannot cover it. A chain of cone vertices
therefore extends down to some $a_V$. Extend it upwards to a
top-dimensional face. By \eqref{link} we can fill each gap of
two or more dimensions, obtaining a chain of dimensions
$4,\ldots,n$.

For $C$ we must also consider simplices with an initial vertex
$x\in p_4^{-1}(u)$ other than $a_V$. The smallest face containing
$x$ has dimension three or four, since $p_4(M_2)\subset\Delta^2$.
Complete the chain above this face by \eqref{link}, extending it
to a top-dimensional face if necessary. Even when $x\in M_3$
and the completed chain passes through a four-dimensional face,
$x$ is the sole initial vertex. We take one further cone vertex
in each of the dimensions $5,\ldots,n$. Every resulting maximal simplex
therefore has $n-3$ vertices. This proves purity of both complexes.

In barycentric coordinates on
the cone simplices, \eqref{join} sends the initial point to $u$ and
each $z_H$ of higher dimension to $v_{\dim H}$. The image lies in
the common boundary, so the lift in Lemma~\ref{degree} leaves this
map unchanged.

\emph{Local degree on the open simplices of $A$.}
Along a fixed chain of faces, coning multiplies both coloring
signs in Lemma~\ref{four}\textup{(ii)} by the same sign. The lift
therefore separates the two sides of $\gamma_V$, leaving only
$\bar q$ to contribute to the local degree.

Let $x$ belong to the relative interior of
$[a_V,z_{F_5},\ldots,z_{F_n}]$, where $V<F_5<\cdots<F_n$ and
$\dim F_j=j$. All the cone parameters lie in $(0,1)$. The
intrinsic interior of each codimension-one face is open in the
boundary of the next face. Successive applications of $\psi_{F_j}$
therefore give coordinates $(w,t)$ near $x$, where $w$ is near $a_V$
and $t=(t_5,\ldots,t_n)\in(0,1)^{n-4}$. For $y$ near $b_V$ put
\begin{equation}\label{pl:theta}
 P_4(y)=c_{K_Y}(y),\qquad
 P_j(y,t)=(1-t_j)P_{j-1}(y,t)+t_jv_j,\quad 5\le j\le n,
\end{equation}
where $P_4$ is independent of $t$. Then $p_n(w,t)=P_n(\bar q(w),t)$.
It therefore suffices to show that passing to the double turns
$P_n$ into a local homeomorphism near $(b_V,t)$.

By Lemma~\ref{four}\textup{(ii)}, $b_V$ lies in the relative
interior of the three-simplex $\gamma_V$ in $Y^\circ$. Choose
a neighborhood of $b_V$ in $Y$ meeting only the relative
interiors of $\gamma_V$ and its two incident four-simplices.
The coloring maps both four-simplices onto $\Delta^4$, agrees
pointwise on their common face and has opposite signs on the
two interiors.
Put $F_4=V$. By \eqref{signed} the sign that selects the copy of
$\Delta^n$ over either side of $\gamma_V$ is
\[
 \operatorname{sgn}(c_{K_Y}|_{\sigma^\circ})
       \prod_{j=5}^n\alpha_{F_j F_{j-1}}\beta_j ,
\]
where $\sigma$ is the incident four-simplex on the given side.
Indeed, $\bar q$ has positive local degrees in the interior,
and the product of the cone signs depends only on the chain.
It is therefore the same on the two sides. The choice of copy
depends on the side of $\gamma_V$ alone, independently of the
component of the inverse image under $\bar q$. Since
$\bar q^{-1}(b_V)=\{a_V\}$, compactness allows us to shrink the
neighborhood of $b_V$ so that its inverse image lies in the
chosen chart.

On the product of this neighborhood of $b_V$ with a small open box
of cone parameters define $H$ by \eqref{pl:theta}, using the copy
of $\Delta^n$ selected by the sign above. The two sides of
$\gamma_V$ map to different copies. On $\gamma_V$ the two formulas
agree, so $H$ is continuous. To invert it, read off the coordinate
$t_n$ at $v_n$ and divide the remaining coordinates by $1-t_n$.
Continue in decreasing order down to $v_5$, dividing by $1-t_j$
at step $j$.
This recovers $t$ and $P_4(y)$. The copy selects the inverse of
the coloring on the corresponding four-simplex, and the two inverses
agree on the common face. Thus $H$ is injective. By invariance of
domain it is a homeomorphism onto an open set. In these coordinates
\begin{equation}\label{pl:model}
 f_0(w,t)=H(\bar q(w),t),\qquad
 i(x,f_0)=|i(a_V,\bar q)|=4 .
\end{equation}
Indeed, $H$ and the coordinate homeomorphisms have local
degree of absolute value one. The product formula and
Lemma~\ref{core} give
\[
 |i(x,f_0)|=|i(a_V,\bar q)|\,|i(t,\id)|=4.
\]
By Lemma~\ref{degree} the sign is positive. The open
top-dimensional simplices of $A$ thus lie in $S_{f_0}$.
Purity of $A$ and closedness of $S_{f_0}$ give $A\subset S_{f_0}$.
\end{proof}

The same nearby-value argument as in \eqref{deg} computes
the local degree over a lower-dimensional face. Move the value
into one incident top-dimensional simplex. Only the source
simplices mapping onto that simplex enter the sum. This is
where the subdivision in Theorem~\ref{product:degrees} matters.

\Needspace{8\baselineskip}
\pdfbookmark[3]{Local degree over a subdivision}{map.incidentcount}%
\begin{lemma}[Local degree over a subdivision]\label{incidentcount}
Let $f:M\to\Sp^n$ be a branched covering of a closed oriented
$n$-manifold. Suppose that $C=f^{-1}(\Sigma)$ has a finite pure
$d$-dimensional triangulation and that $f|_C$ is simplicial and
non-degenerate over a finite subdivision $T$ of the $d$-simplex
$\Sigma$. Let $x\in\relint\eta$ for a simplex $\eta$ of $C$ and
let $\delta$ be any $d$-simplex of $T$ containing $f(\eta)$.
Then, for $y\in\relint\delta$ sufficiently close to $f(x)$,
\[
 i(x,f)=
 \sum_{\substack{\tau\supseteq\eta,\ \dim\tau=d\\ f(\tau)=\delta}}
     i(x_\tau(y),f),\qquad x_\tau(y)=(f|_\tau)^{-1}(y).
\]
In particular, the sum is independent of the choice of $\delta$.
\end{lemma}

\begin{proof}
Take a coordinate ball $\Omega$ as in \eqref{degreefacts}
with $\overline\Omega\cap f^{-1}(f(x))=\{x\}$. The closed
simplices of $C$ missing $x$ are precisely those not containing
$\eta$. Their union is compact, so we may take $\overline\Omega$
disjoint from it. Choose a ball $D$ about $f(x)$ in the target
chart missing $f(\partial\Omega)$.

For each $\tau$ in the sum the affine inverse on $\delta$ takes
$f(x)$ to $x$. There are only finitely many such inverses.
Shrinking $D$, we have $x_\tau(y)\in\Omega$ for all of them
and all $y\in D\cap\relint\delta$. These points belong to
distinct open $d$-simplices.

Conversely, every point of $\Omega$ over $y$ lies in $C$.
Its carrier contains $\eta$ by the choice of $\Omega$ and maps
onto the carrier $\delta$ of $y$ by non-degeneracy. It therefore
occurs in the sum. Now apply \eqref{degreefacts} and the equality
\[
        \deg(f,\Omega,y)=\deg(f,\Omega,f(x))=i(x,f).
\]
\end{proof}

For the covering of Lemma~\ref{pl:exception} the target simplex
is unsubdivided. Let $x\in\relint\eta$. Every top-dimensional
simplex of $C$ containing $\eta$ contributes. For
$y\in\relint\Sigma$ near $f_0(x)$ put $x_\tau(y)=(f_0|_\tau)^{-1}(y)$.
Lemma~\ref{incidentcount} gives
\begin{equation}\label{pl:weight}
 i(x,f_0)=\sum_{\substack{\tau\supseteq\eta\\ \dim\tau=n-4}}
                  i(x_\tau(y),f_0).
\end{equation}
If $x\in A$, the sum still runs over the simplices of $C$.
Purity of $A$ gives an incident simplex in $A$, of weight four
by \eqref{pl:model}. All other weights are positive. Thus
$i(x,f_0)\ge4$ on $A$. For a subdivision the same bound holds
under the hypotheses of Theorem~\ref{main} with $T$ in
\textup{(2)}. Indeed, choose a top-dimensional simplex $\tau$
of $A$ containing $\eta$ and take $\delta=f_0(\tau)$ in
Lemma~\ref{incidentcount}. If $A=C$, every summand has weight
four for every choice of $\delta$.

\subsection{The PL structure on the complement}\label{pl:offA}
A finite triangulation of $C$ gives no ambient charts at
points of $C\setminus A$. To obtain them, consider first a
five-face. Coning its punctured boundary can give an infinite
star at the cone vertex, but that vertex belongs to $A$.
Every point we retain has positive barycentric coordinate at
some vertex of the original triangulation of $M_4\setminus A$.
The star of such a vertex is finite. To identify the links
in these stars we use the interval condition \eqref{link}.

\Needspace{4\baselineskip}
\pdfbookmark[3]{The triangulation in dimensions at most four}{map.startK}%
\emph{The initial triangulation.}
On the punctured cores use the PL structures of Lemma~\ref{core}
and on the collars those of Lemma~\ref{four}. The identifications
at both ends of each collar, with the core and with $M_3$, are
PL. To obtain a locally finite triangulation $K$ of
$M_4\setminus A$, proceed as follows.
Take common subdivisions on the compact interfaces and extend
them to adjacent simplices by coning in order of increasing dimension.
A barycentric subdivision relative to the interfaces gives every
simplex outside them a vertex belonging only to its own piece.
Upon gluing, different simplices cannot have the same vertex set.
At the seam of the core and the collar the boundary change of
coordinates extends across the half-spaces by taking its product
with the identity in the normal direction. Hence every $F\setminus A$,
$\dim F\le4$, is a PL manifold triangulated by a subcomplex $K_F$,
with boundary triangulated by the proper subfaces.

Only after gluing the pieces do we subdivide $K$ to make $p_4$
affine on each simplex. This is possible by~\cite[Theorem~3.6(B)]{Hudson},
since $p_4$ is PL on each piece. In this subdivision of the source
alone, each common face is subdivided just once. We keep the notation
$K,K_F$ for the subdivided complexes. The intersection of any two
face subcomplexes is the union of the subcomplexes of their common
subfaces.

For each face $H$ of dimension at least five, cone the boundary
complex to a new vertex $z_H$. In increasing order of dimension put
\begin{equation}\label{pl:complex}
 K_H=z_H*\bigcup_{G<H}K_G,\qquad
 T=\bigcup_{H\in\mathcal F}K_H ,
\end{equation}
where $*$ denotes simplicial join. We give $|T|$ the weak
topology with respect to its closed simplices. A vertex of $T$
is either a vertex of $K$ or one of the new vertices $z_H$.
Let $s$ be affine on each simplex, equal to one on the vertices
of $K$ and zero at the $z_H$. Thus $s$ is the sum of the
barycentric coordinates at the vertices of $K$. Both $s$ and
each barycentric coordinate are continuous, since their
restrictions to every closed simplex are continuous.

In a five-face the base already omits the $a_V$, hence the cone
omits the open segments from those points to its vertex.
Requiring $s>0$ removes the vertex as well. In higher dimensions
it removes every simplex spanned entirely by cone vertices.

The unique simplex containing a point of $\{s>0\}$ in its
relative interior, called its \emph{carrier}, has the form
\begin{equation}\label{pl:carrier}
 \sigma*[z_{G_1},\ldots,z_{G_r}],\qquad
 \varnothing\ne\sigma\in K,\qquad
 \sigma\in K_{G_1},\quad G_1<\cdots<G_r ,
\end{equation}
where $\dim G_i\ge5$. If $r=0$, the carrier is just $\sigma$.

\Needspace{7\baselineskip}
\pdfbookmark[3]{Triangulating the open part of the cone complex}{map.openK}%
\begin{lemma}[The open part of the cone complex]\label{pl:open}
The cone coordinates give a homeomorphism from
$\{s>0\}\subset |T|$ to $M\setminus A$. The cuts $s=1/l$,
$l\ge1$, followed by barycentric subdivision of the resulting
polytopes give a locally finite triangulation in the subspace
topology.
\end{lemma}

\begin{proof}
Fix a vertex $v$ of $K$. Only finitely many simplices of $K$
contain $v$, and only finitely many chains of higher faces can
be appended to each. Hence the closed star of $v$ in $T$ is
finite.

Write $\lambda_v$ for the barycentric coordinate at $v$. If
$s(x)>0$, choose $v$ in the simplex $\sigma$ of its carrier
and $0<\varepsilon<\lambda_v(x)$. Then
\[
 x\in\{\lambda_v>\varepsilon\}
 \subseteq \overline{\operatorname{st}}_T(v)\cap\{s>\varepsilon\},
\]
where $\overline{\operatorname{st}}_T(v)$ denotes the closed star.

To triangulate the open part, cut every simplex at the levels
$s=1/l$, $l=1,2,\ldots$, and subdivide the resulting polytopes in
each slab $1/(l+1)\le s\le1/l$ barycentrically. The subdivisions
agree on common faces because $s$ has the same restriction
from either side. The first slab includes the base $s=1$.

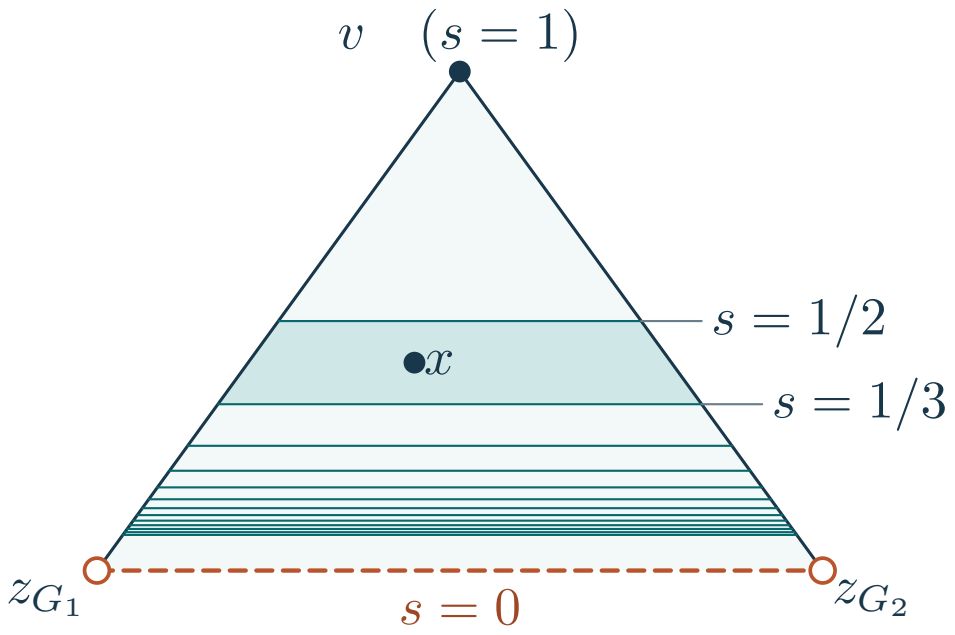
\begin{center}
\begin{minipage}{.96\linewidth}
\small
\begin{minipage}[c]{.52\linewidth}
\centering
\begin{tikzpicture}[x=1mm,y=1mm,>=Stealth,line cap=round,line join=round,
 every node/.style={font=\small,text=ink,inner sep=1.6pt}]
\coordinate (a) at (0,0);
\coordinate (b) at (48,0);
\coordinate (v) at (24,33);
\fill[sea!5] (a)--(b)--(v)--cycle;
\fill[sea!19] (8,11)--(40,11)--(36,16.5)--(12,16.5)--cycle;
\draw[ink,line width=.58pt] (a)--(v)--(b);
\foreach \t in {2,3,4,5,6,7,8,9,10,11,12,13,14}
 {\draw[sea!82!black,thin] (24/\t,33/\t)--(48-24/\t,33/\t);}
\draw[clay,line width=.82pt,densely dashed] (a)--(b);
\foreach \p in {a,b} \draw[clay,fill=white,line width=.7pt] (\p) circle(.82);
\fill[ink] (v) circle(.72);
\node[above] at (v) {$v\quad(s=1)$};
\node[below left] at (a) {$z_{G_1}$};
\node[below right] at (b) {$z_{G_2}$};
\node[below,text=clay!85!black] at (24,-.7) {$s=0$};
\draw[ink!65] (36,16.5)--(40,16.5) node[right] {$s=1/2$};
\draw[ink!65] (40,11)--(44,11) node[right] {$s=1/3$};
\fill[ink] (21,13.75) circle(.72) node[right] {$x$};
\end{tikzpicture}
\end{minipage}\hfill
\begin{minipage}[c]{.45\linewidth}
In the triangle $[v,z_{G_1},z_{G_2}]$ with
$G_1<G_2$ we have $s=\lambda_v$. The dashed edge is
deleted. The shaded slab lies between the first two
interior cuts. The cuts accumulate only at the deleted
edge, so a small neighborhood of $x$ meets just
finitely many slabs.
\end{minipage}
\end{minipage}
\end{center}

We must still compare the topology of this subdivision with
the subspace topology on $\{s>0\}\subset |T|$. The function
$\lambda_v$ is continuous in both, since it is affine on the
old simplices and on the new ones. Thus
$U=\{\lambda_v>\varepsilon\}$ is open in both. Choose $l_0$ with
$1/l_0<\varepsilon$. Then
\[
 U\subset \overline{\operatorname{st}}_T(v)\cap\{s\ge1/l_0\}.
\]
The right side is a finite polyhedron, cut out of a finite closed
star by a single affine inequality on each simplex. Only finitely
many slabs meet it. The identity on $U$ is the restriction of the
homeomorphism given by a finite subdivision of this polyhedron.
As $v$ and $\varepsilon$ vary, the sets $U$ cover $\{s>0\}$.
This proves both the agreement of the topologies and local
finiteness of the triangulation.

\Needspace{4\baselineskip}
\pdfbookmark[3]{Identifying the open complex with the complement of A}{map.identify}%
\emph{Identification with $M\setminus A$.}
On $K$ we already have the required identification. Suppose
it has been made on all proper subfaces of $H$. If $w$ lies in
the base of the cone and $t$ is the cone parameter, then
\[
             s([w,t])=(1-t)s(w).
\]
Thus $s([w,t])>0$ exactly when $t<1$ and $s(w)>0$.
By induction the part of the base with $s(w)>0$ is a copy
of $\partial H\setminus A$. If $w$ corresponds to $x$, send
$[w,t]$ to $\psi_H([x,t])$. On the finite star above, the
coordinate at $z_H$ gives $t$, and dividing all other
coordinates by $1-t$ recovers $w$ continuously. At $t=0$ this
is precisely the identification on the base.

Conversely, since $A\cap H$ is the cone on $A\cap\partial H$
with vertex $z_H$, the inverse of $\psi_H$ gives continuous
coordinates $(x,t)\in(\partial H\setminus A)\times[0,1)$ on
$H\setminus A$. Recover $w$ from $x$ by the inverse on the base.
The barycentric coordinates determine the unique inverse image
$[w,t]$ by the formulas
\[
 \lambda_v([w,t])=(1-t)\lambda_v(w)\quad(v\text{ a base vertex}),
 \qquad \lambda_{z_H}([w,t])=t .
\]

To deduce continuity of the inverse from these formulas, we first
confine its image locally to a finite closed star and finitely
many slabs. At the point in question choose a vertex $v$ of $K$
with $\lambda_v(w)>0$. On a neighborhood both $\lambda_v(w)$ and
$1-t$ exceed some $\delta>0$. The inverse image of this
neighborhood lies in the finite closed star of $v$ and meets
only finitely many slabs, since
$s([w,t])\ge(1-t)\lambda_v(w)>\delta^2$.
On this finite complex continuity follows from the coordinate
formulas. The finitely many faces are relatively closed in the
corresponding complements, so the homeomorphisms and their
inverses glue in each dimension.
\end{proof}

Recall the normal coordinates of Lemma~\ref{collar}. There
a chain of faces recorded a sequence of moves along collars.
Here the same chain records successive cone directions. Thus the
link of a simplex $\sigma$ has two factors, its link in the least
face $F$ containing it and the complex of directions out of $F$.
For example, when $n=5$ and $\dim F=4$, the two five-faces above
$F$ give two cones on the same link in $F$. Their union is its
suspension.

\pdfbookmark[3]{Links in the faces and in the ambient complex}{map.facelink}%
\begin{lemma}[Links in the cone complex]\label{pl:links}
Let $\sigma\in K$ be a nonempty $d$-simplex, $F$ its least face
in $\mathcal F$, and $L=\operatorname{lk}_{K_F}\sigma$.
For each $H\in\mathcal F$ containing $F$ there are compatible
PL homeomorphisms
\begin{equation}\label{pl:face}
 \operatorname{lk}_{K_H}\sigma
 \ \cong_{\mathrm{PL}}\ L*\ord((F,H]).
\end{equation}
In the ambient complex we have
\begin{equation}\label{pl:total}
 \operatorname{lk}_T\sigma
 \ \cong_{\mathrm{PL}}\ L*\ord((F,\hat 1))
 \ \cong_{\mathrm{PL}}\ \Sp^{n-d-1}.
\end{equation}
\end{lemma}

\begin{proof}
Choose $x\in\relint\sigma$ and let $F$ be the face with
$x\in F^\circ$. Then $\dim F\le4$
and $\sigma\in K_F$ because $K_F$ is a subcomplex containing $x$.
Its boundary subcomplex misses $x$, so $\relint\sigma\subset F^\circ$.
Every face containing $x$ contains $F$, proving minimality.
By~\cite[Corollary~1.16 and Lemma~1.18]{Hudson}, $L$ is a PL sphere
of dimension $\dim F-d-1$.
We prove \eqref{pl:face} by induction on $\dim H$, requiring
the map for $H$ to restrict to the map for $G$ whenever
$F\le G<H$. For $H=F$ take the identity, since joining with the
complex consisting only of the empty simplex leaves $L$ unchanged.

\emph{Compatibility on the boundary of $H$.}
Suppose the maps are given on the proper subfaces of $H$. We
have to glue both the maps and their inverses. On the side of
the links, for $F\le G_1,G_2<H$ we have
\[
 \lk_{K_{G_1}}\sigma\ \cap\ \lk_{K_{G_2}}\sigma
 =\bigcup_{\substack{F\le J\\ J\le G_1,\ J\le G_2}}\lk_{K_J}\sigma .
\]
Indeed, if $\eta$ belongs to the intersection, then $\sigma*\eta$
lies in both complexes. If it contains
cone vertices, \eqref{pl:complex} shows that it belongs to $K_G$
exactly when the largest face labeling such a vertex is at most $G$.
This largest face is a common subface containing $\sigma$.
If there are no cone vertices, expand \eqref{pl:complex} down to
dimensions at most four and use the intersection property in $K$.
The reverse inclusion follows from the subcomplex inclusions.

On the side of the order complexes, the corresponding
intersection is the union of $L*\ord((F,J])$ over the same
$J$. For a nonempty chain take
$J$ to be its largest element. The empty chain gives the common
factor $L$ with $J=F$. By induction the two maps on each overlap
restrict to the same map for every such $J$, and likewise for
their inverses. Consequently the union of the links is PL
homeomorphic to $L*\ord((F,H))$. The interval here is open
because we have used only proper subfaces of $H$.

\emph{Extension over $H$.}
There are two cases, according to how $K_H$ was constructed.
For $F<H$ with $\dim H\le4$, the simplex $\sigma$ lies in
$\partial H$. Its link in $K_H$ is a PL ball of dimension
$\dim H-d-1$. Its boundary equals the link of
$\sigma$ in $\partial H$.
Indeed, a nonempty face of this link ball lies on its boundary
if and only if its link is a ball. The link of the face agrees
with that of the corresponding coface in $K_H$. Thus the
boundary is precisely the union above.
Since $H$ is the largest element of $(F,H]$, the right side of
\eqref{pl:face} is the cone on the corresponding boundary.
When the ball has dimension zero, its boundary is empty and both
sides are singletons.
In positive dimension, identify the ball with a standard
simplex by a PL homeomorphism. Extend the prescribed boundary
map by coning to an interior point.

If $\dim H\ge5$, the definition \eqref{pl:complex} already
presents the link as a cone on the union of the boundary links.
Extend the boundary map by sending $z_H$ to the vertex indexed
by $H$ and coning. This completes the induction in \eqref{pl:face}.

Every nonempty chain in $(F,\hat 1)$ ends in an actual face.
Taking the union of the compatible maps in \eqref{pl:face}
therefore gives the first homeomorphism in \eqref{pl:total}.
For the second we use that the cuts in Proposition~\ref{decomp}
preserve \eqref{link} even for intervals ending at $\hat 1$
(Lemma~\ref{preserve}). Thus $\ord((F,\hat 1))$ is a PL sphere,
and the dimension of the join is
\[
       (\dim F-d-1)+(n-\dim F-1)+1=n-d-1 .
\]
\end{proof}

\Needspace{7\baselineskip}
\pdfbookmark[3]{The PL charts and the lifted map}{map.ambient}%
\begin{lemma}\label{pl:regular}
There is a PL manifold structure on $M\setminus A$ for which
$f_0|_{M\setminus A}:M\setminus A\to D\Delta^n$ is PL.
\end{lemma}

\begin{proof}
Use the triangulation of Lemma~\ref{pl:open}. For $s(x)>0$
choose a vertex $v$ of $K$ and $0<\varepsilon<\lambda_v(x)$.
Every coface of the carrier \eqref{pl:carrier} contains $v$.
Thus its link in the finite closed star of $v$ is its full link
in $T$. For $r=0$ this is the sphere of Lemma~\ref{pl:links}.
For $r>0$ it is the link of $[z_{G_1},\ldots,z_{G_r}]$ in
that sphere, hence a PL sphere of dimension
$(n-d-1)-(r-1)-1=n-d-r-1$, where $d=\dim\sigma$.
The PL link criterion~\cite{RS,Man} gives a PL $n$-manifold
neighborhood of $x$ in this star.

Restrict the neighborhood to $\{\lambda_v>\varepsilon\}$.
Only finitely many cuts occur there, so the subdivision preserves
the local PL type. At $s=1/l$, $l>1$, the adjacent slabs agree
on their common face. At $s=1$ the entire link in
\eqref{pl:total} is present, since no point has $s>1$.
This proves that $M\setminus A$ is a PL manifold.

\Needspace{4\baselineskip}
\pdfbookmark[3]{Piecewise linearity of the lift}{map.lift}%
To check piecewise linearity it suffices to compute $p_n$
on a carrier.
Let $w_i$ be the vertices of $\sigma$ in \eqref{pl:carrier},
$\lambda_i$ their barycentric coordinates and $\mu_j$ the
coordinates of the cone vertices. For $r=0$ we use the affine
restriction of $p_4$ to $\sigma$. For $r>0$ the outermost cone
parameter is $\mu_r$. Its base has coordinates
$\lambda_i/(1-\mu_r)$ and $\mu_j/(1-\mu_r)$ for $j<r$.
Applying \eqref{join} and the induction hypothesis gives
\[
 (1-\mu_r)\left(
   \sum_i\frac{\lambda_i}{1-\mu_r}p_4(w_i)
    +\sum_{j<r}\frac{\mu_j}{1-\mu_r}v_{\dim G_j}
 \right)+\mu_r v_{\dim G_r}.
\]
Cancelling the common factor yields
\begin{equation}\label{pl:affine}
 p_n=\sum_i\lambda_i p_4(w_i)+\sum_{j=1}^r\mu_j v_{\dim G_j}.
\end{equation}
Thus $p_n$ is affine on the truncated simplices. A nonzero
kernel vector on a top-dimensional simplex would give a line
segment in a fiber through any interior point. Finiteness of the
fibers therefore implies full rank, so the interior maps into
$\Int\Delta^n$. This interior is connected, and the lift in
Lemma~\ref{degree} selects a single copy there. Continuity
extends this representation to the closed simplex. Since the two
copies are glued by a PL identification on their common boundary,
$f_0$ is PL on $M\setminus A$.
\end{proof}

\Needspace{4\baselineskip}
\pdfbookmark[3]{Completion of the proof of Theorem 1.1}{map.3121}%
\begin{proof}[Completion of the proof of Theorem~\ref{main}]
For $M$ connected and $n\ge5$, take the covering of
Section~\ref{sec:construction}. Lemma~\ref{pl:regular} gives
\textup{(1)}, and Lemma~\ref{pl:exception} gives
\textup{(2)}, \textup{(3)} and $A\subset S_{f_0}$. Restricting
to $M\setminus C$ gives a PL branched covering of
$\Sp^n\setminus\Sigma$.

For $n=4$ take $r=0$ in Lemma~\ref{core}. The added point
and its image give $A=C$ and $\Sigma$, respectively. The local
degree at that point is four and the punctured covering is PL.

For disconnected $M$ use the same target simplex on all
components and take the disjoint union of the source polyhedra.
In dimension four orientation-preserving PL homeomorphisms of
the sphere carry the images of the added points to a common point.

Finally, if $M$ admits a PL structure, apply Alexander's
construction~\cite{Alex} to a finite PL triangulation. Color
its barycentric subdivision by dimension and select the copies
by Lemma~\ref{degree}. This gives a PL branched covering
$f_0:M\to\Sp^n$ with $A=\Sigma=C=\varnothing$.
\end{proof}

\subsection{The Kirby--Siebenmann class}\label{ks:section}

The construction gives an exceptional set of dimension $n-4$.
To bound its dimension from below, consider any closed $K$
with PL complement. A cohomology class vanishing on $K$
has a Poincar\'e dual supported in $M\setminus K$, where
$\kappa(M)$ vanishes. Cup product with $\kappa(M)$ therefore
detects classes that must survive on $K$ (Lemma~\ref{ks:cup}).

In this subsection and Section~\ref{sec:products} all homology
and cohomology groups have coefficients in $\FF_2$. Degrees
and local degrees are still integers, as in \eqref{degreefacts}.

Write $\rho_K:H^j(M)\to\check H^j(K)$ for restriction.
For compact $K\subset M$ we use the natural identification
\[
 \check H^j(K)=\varinjlim_{U\supset K} H^j(U),
\]
where the limit is over the open neighborhoods of $K$ and
$H^j(U)$ denotes singular cohomology. We recall the comparison,
including its compatibility with cup products.

By~\cite[Corollary~A.9]{Hat}, the compact manifold $M$ is a
retract of an open set $O$ in a Euclidean space. If $r:O\to M$
is the retraction, then $U$ is a retract of the open set
$r^{-1}(U)$. The latter admits a triangulation, so $U$ has the
homotopy type of a CW complex~\cite[Proposition~A.11]{Hat}.
Thus the comparison from \v{C}ech to singular cohomology is an
isomorphism on $U$~\cite[Section~3.3, pp.~256--257]{Hat}.
For each open cover of $U$ a locally finite subordinate partition
of unity gives a map to the nerve. Pullback by this map preserves
cup products. These homomorphisms are natural under refinement
and pullback of covers, since the corresponding maps to the nerve
are homotopic by straight lines in its simplices.

To pass to $K$, take a finite open cover $\{V_i\}$ of $K$.
By shrinking it in $K$, choose open sets $W_i$ in $M$ covering
$K$ with $\overline W_i\cap K\subset V_i$. From $\bigcup_i W_i$
delete the intersections $\bigcap_{i\in I}\overline W_i$ for
which $\bigcap_{i\in I}V_i=\varnothing$. There are only finitely
many, all closed and disjoint from $K$. On the remaining
neighborhood $U$ the assignment $W_i\cap U\mapsto V_i$ defines
a simplicial map of nerves. Its pullback extends every class
represented on the nerve of $\{V_i\}$ to $U$.

Conversely, let a class on the nerve of a neighborhood cover
restrict to zero on $K$. Choose a finite refinement $\{V_i\}$
on $K$ on whose nerve it vanishes. Take each $W_i$ above inside
the member of the original cover assigned to $V_i$. The map of
nerves then factors through the nerve of $\{V_i\}$, so the
class vanishes on $U$. This proves the identification and shows
that $\rho_K$ is induced by restriction from $M$. In particular,
$\rho_K\beta=0$ precisely when $\beta$ vanishes on some open
neighborhood of $K$.

The key observation is that a class vanishing on $K$ has a
Poincar\'e dual represented by a cycle in $M\setminus K$.
Indeed, Poincar\'e--Alexander--Lefschetz duality and its
naturality for the compact pairs $(M,\varnothing)$ and
$(K,\varnothing)$ give the commutative diagram
\cite[Ch.~VI, Theorem~8.3 and Corollary~8.4]{Bredon}
\begin{equation}\label{dual}
 \begin{array}{ccc}
 H^j(M) & \xrightarrow{\ \rho_K\ } & \check H^j(K)\\[2pt]
 {\scriptstyle\cong}\,\big\downarrow &&
 {\scriptstyle\cong}\,\big\downarrow\\[2pt]
 H_{n-j}(M) & \longrightarrow & H_{n-j}(M,M\setminus K).
 \end{array}
\end{equation}
The left vertical map is cap product with $[M]$ and the right
one uses the orientation class along $K$. Thus $\rho_K\beta=0$
precisely when $\beta\cap[M]$ maps to zero in
$H_{n-j}(M,M\setminus K)$. Exactness for the pair
$(M,M\setminus K)$ proves the observation.

If $\dim K<j$, then
$\check H^j(K)=0$. Indeed, every finite open cover of $K$ admits a
finite open refinement such that each point belongs to at most $j$
members. The nerve of the refinement has dimension at most $j-1$.
The assertion follows by taking the direct limit of the cohomology
groups of the nerves of open covers, see~\cite[Section~3.3]{Hat}.

The Kirby--Siebenmann class $\kappa(M)\in H^4(M)$ obstructs lifting
the classifying map of the stable topological tangent bundle through
$B\mathrm{PL}\to B\mathrm{TOP}$. The tangent microbundle of an open
subset is the restriction of that of $M$. Thus the class is natural
for open inclusions and vanishes on open subsets admitting a PL manifold
structure. For $n\ge5$ its vanishing also suffices for the existence
of a PL structure on $M$, see~\cite[Essay~V, \S5.6]{KS} and~\cite[Sections~2.2 and~2.3]{Man}.
In dimension four we use only necessity. For disconnected $M$ the
duality and obstruction statements apply componentwise, and $[M]$
is the sum of the fundamental classes of the components.

\Needspace{4\baselineskip}
\pdfbookmark[3]{The cup product obstruction}{map.3235}%
\begin{lemma}\label{ks:cup}
If $M\setminus K$ admits a PL manifold structure, then for
$0\le j\le n-4$ we have
\[
 \ker\rho_K\ \subseteq\
 \ker\bigl(\kappa(M)\smile-:H^j(M)\longrightarrow H^{j+4}(M)\bigr).
\]
In particular,
\begin{equation}\label{ks:rank}
 \dim_{\FF_2}\check H^j(K)\ \ge\
 \rk\bigl(\kappa(M)\smile-:H^j(M)\longrightarrow H^{j+4}(M)\bigr).
\end{equation}

If, in addition, $K$ is a finite polyhedron, then the dual class
$\kappa(M)\cap[M]$ can be represented by an $(n-4)$-cycle in $K$.
\end{lemma}

\begin{proof}
Suppose that $\rho_K\beta=0$ and write
$\iota:M\setminus K\hookrightarrow M$ for the inclusion. By
\eqref{dual}, $\beta\cap[M]$ maps to zero in relative homology.
The homology exact sequence of $(M,M\setminus K)$ gives
$z\in H_{n-j}(M\setminus K)$ such that $\iota_*z=\beta\cap[M]$.
Since $\iota^*\kappa(M)=0$, naturality of the cap product yields
\begin{equation}\label{ks:cap}
 \begin{aligned}
 (\kappa(M)\smile\beta)\cap[M]
 &=\kappa(M)\cap(\beta\cap[M])\\
 &=\kappa(M)\cap\iota_*z
 =\iota_*\bigl(\iota^*\kappa(M)\cap z\bigr)=0 .
 \end{aligned}
\end{equation}
Poincar\'e duality gives
$\ker\rho_K\subset\ker(\kappa(M)\smile-)$.
Thus cup product with $\kappa(M)$ factors through
$\operatorname{im}\rho_K$, proving \eqref{ks:rank}.

Suppose now that $K$ is a finite polyhedron and take $j=n-4$.
Then $\check H^{n-4}(K)=H^{n-4}(K)$ and the linear functional
\[
 \beta\longmapsto
 \langle\beta,\kappa(M)\cap[M]\rangle
 =\langle\kappa(M)\smile\beta,[M]\rangle
\]
vanishes on $\ker\rho_K$. Extend the induced functional on
$\operatorname{im}\rho_K$ linearly to $H^{n-4}(K)$. By the universal
coefficient theorem over a field and finite dimensionality, this
functional is evaluation on some $c\in H_{n-4}(K)$. If
$i:K\hookrightarrow M$ denotes inclusion, naturality of evaluation
and the choice of the functional give, for every $\beta$,
\[
 \langle\beta,i_*c\rangle
 =\langle\rho_K\beta,c\rangle
 =\langle\beta,\kappa(M)\cap[M]\rangle .
\]
Hence $i_*c=\kappa(M)\cap[M]$.
In particular, $A$ in Theorem~\ref{main} carries this dual class.
\end{proof}

\Needspace{4\baselineskip}
\pdfbookmark[3]{Proof of Theorem 1.2}{map.3304}%
\begin{proof}[Proof of Theorem~\ref{optimal}]
Assume that $M$ admits no PL structure and that $P$ is closed
with PL complement. For $n=4$ we need only observe that
$P\ne\varnothing$. For $n\ge5$ we have $\kappa(M)\ne0$.
Poincar\'e duality gives $\beta\in H^{n-4}(M)$ with
$\langle\kappa(M)\smile\beta,[M]\rangle=1$. Taking $K=P$ and
$j=n-4$ in \eqref{ks:rank} gives $\check H^{n-4}(P)\ne0$,
whence $\dim P\ge n-4$.

Suppose $f:M\to\Sp^n$ is a branched covering with
$f|_{M\setminus P}$ PL. At every ordinary point of $P$, $f$
itself supplies a PL chart. Thus we can replace $P$ by $S_f\cap P$
in the dimension estimate.
In fact, on $M\setminus S_f$ pull back the PL charts
of the sphere by restrictions of $f$ which are homeomorphisms
onto open sets. The transition maps of these charts are those
of the sphere. On the overlap with $M\setminus P$ the map $f$
is a PL local homeomorphism, and its local inverses
are PL. Indeed, take a small compact polyhedral neighborhood inside
a chart of injectivity and subdivide so that $f$ is affine on each
simplex. By injectivity the image simplices meet only in common
faces, and the inverse is affine on each image simplex.
The two atlases are therefore compatible and give a PL manifold
structure on
\[
 (M\setminus P)\cup(M\setminus S_f)=M\setminus(S_f\cap P).
\]
This does not require properness of $f|_{M\setminus P}$.
Since $S_f$ is closed, the first paragraph gives
$\dim(S_f\cap P)\ge n-4$. Taking $f_0$ and $P=A$ from
Theorem~\ref{main}, we have $S_{f_0}\cap A=A$, attaining both bounds.

For the estimate in the base let $(f,E)$ satisfy the PL
condition in \eqref{restricted} and take $P=f^{-1}(E)$. Since
$\Sp^n\setminus E$ is open in the standard PL sphere, the
preceding argument gives $\dim K\ge n-4$, where
\begin{equation}\label{ks:K}
 K=S_f\cap f^{-1}(E),\qquad f(K)=B_f\cap E .
\end{equation}
It remains to prove $\dim K\le\dim f(K)$. The restriction
$q=f|_K:K\to f(K)$ is a closed map with finite fibers. We show
that any finite open cover of $K$ has a refinement obtained by
pulling back a cover of $f(K)$ and separating its inverse images
into disjoint open sets. This separation does not increase the
multiplicity of the cover.

For each $y\in f(K)$ choose pairwise disjoint open
neighborhoods $U_{y,1},\ldots,U_{y,l_y}$ of the points of $q^{-1}(y)$,
each contained in a member of the cover. Then
\[
 W_y=f(K)\setminus q\Bigl(K\setminus
             \bigcup_{i=1}^{l_y}U_{y,i}\Bigr)
\]
is an open neighborhood of $y$. Put $d=\dim f(K)$ and take a
finite open refinement of a finite subcover of $\{W_y\}$ such that each point belongs
to at most $d+1$ members. For each member $W$ of the refinement
choose $y$ with $W\subset W_y$ and split $q^{-1}(W)$ into the
disjoint open sets $q^{-1}(W)\cap U_{y,i}$. These refine the
original cover. For a fixed $x\in K$, each $W$ containing $q(x)$
contributes just one set containing $x$, by disjointness for that
choice of $y$. Thus at most $d+1$ sets contain $x$, and
$\dim K\le d$. Since $f(K)$ is a closed
subset of $E$, we also have $\dim f(K)\le\dim E$. This proves
\eqref{lower}.

For the pair $(f_0,\Sigma)$ in Theorem~\ref{main} we have
$A\subset S_{f_0}\cap f_0^{-1}(\Sigma)\subset f_0^{-1}(\Sigma)$
and $f_0(A)=\Sigma$. Both polyhedra at the ends of these inclusions
and $\Sigma$ have dimension $n-4$, so equality holds throughout
\eqref{lower}. If $M$ admits a PL structure, we may take
$P=E=\varnothing$ by the last assertion of Theorem~\ref{main}. This proves \eqref{minimum}.
\end{proof}

\subsection{Products with a four-manifold}\label{sec:products}
On $X\times N$ the obstruction lies entirely in the $X$ factor.
Cup product with it detects every class pulled back from $N$.
The projection to $N$ thus induces an injection in cohomology
on every closed set with PL complement. On the exceptional set
we construct, the projection itself is a homeomorphism.

\begin{proof}[Proof of Theorem~\ref{product}]
Write $M=X\times N$, fix $a\in X$ and put $A_0=\{a\}\times N$.
Let $p_2$ be the second projection. The vanishing of $\kappa(M)$
off $A_0$ determines its K\"unneth summand.

By Lemma~\ref{core:frontiers}, $X\setminus\{a\}$ admits a PL structure.
Thus $\kappa(M)$ vanishes on $M\setminus A_0$. Excision gives
\[
 H^i(X,X\setminus\{a\})\cong H^i(\RR^4,\RR^4\setminus\{0\})=0
 \qquad(i<4).
\]
Hence $H^i(X)\to H^i(X\setminus\{a\})$ is injective for $i<4$.
Under the K\"unneth decomposition, restriction to $M\setminus A_0$
acts on each summand $H^i(X)\otimes H^{4-i}(N)$ by restriction
on the first factor and the identity on the second. For $i<4$
this map is injective, since we work over a field. The images lie
in distinct summands, so vanishing of the restriction of $\kappa(M)$
forces all these components to vanish separately. Only the component
in $H^4(X)\otimes H^0(N)$ can remain. On each
slice $X\times\{y\}$ the tangent microbundle of $M$ restricts to
the sum of the tangent microbundle of $X$ and a trivial bundle
of rank $d$. It follows that
\[
 \kappa(M)=\kappa(X)\otimes1,\qquad
 \kappa(M)\smile p_2^*\beta=\kappa(X)\otimes\beta
 \quad(\beta\in H^j(N)).
\]
Since $\kappa(X)\ne0$, the map $\beta\mapsto\kappa(X)\otimes\beta$
is injective. Cup product with $\kappa(M)$ kills the summands
of positive $X$-degree. Its rank in degree $j$ is therefore $b_j(N)$.

For a closed set $K$ with PL complement, naturality of the
comparison in Section~\ref{ks:section} gives
$(p_2|_K)^*\beta=\rho_K p_2^*\beta$. If this class vanishes,
Lemma~\ref{ks:cup} gives $\kappa(X)\otimes\beta=0$, whence
$\beta=0$. Both restriction and pullback preserve products,
so we obtain an injection of graded algebras
\[
                  (p_2|_K)^*:H^*(N)\hookrightarrow\check H^*(K).
\]

In particular, $p_2(K)=N$. Indeed, a slice $X\times\{y\}$ missing
$K$ would lie in the PL complement, forcing the nonzero restriction
of $\kappa(M)$ to that slice to vanish.

\emph{Realizing equality.}
To obtain $f_0^{-1}(\Sigma)=A_0$, we use the singleton fiber
of the fourfold covering in the first factor.
Apply Lemma~\ref{core} to $X$ with $r=0$ and distinguished point
$a$. By an orientation-preserving PL homeomorphism of the base
we can take the image of $a$ to be a vertex $b$ of $\Delta^4$.
Thus we have
\[
 q:X\longrightarrow D\Delta^4,\qquad q^{-1}(b)=\{a\},\qquad i(a,q)=4.
\]
Here $q$ is PL on $X\setminus\{a\}$. For $d=0$ the manifold $N$
is a point. Taking $f_0=q$ and $\Sigma=\{b\}$ gives
$A=C=\{a\}\times N$ and equality in degree zero.

Suppose $d\ge1$. The product of $q$ with a PL branched
covering $h:N\to D\Delta^d$ has target $D\Delta^4\times D\Delta^d$.
To obtain a sphere, replace the product of the doubles by the
double $DP$ of the product $P=\Delta^4\times\Delta^d$. Indeed,
$P$ is a convex polytope, so $DP$ is a standard PL
$(4+d)$-sphere. Over an interior point of $P$ we have four
choices of signs in the first space and two in the second.
Multiplying the signs defines the map $\pi$ below. We shall
use $f_0=\pi\circ(q\times h)$ for each orientation-preserving
$h$.

Order the vertices in each factor,
give $\partial P$ the induced product triangulation and cone to
an interior point in each copy. This leaves $\Sigma=\{b\}\times
\Delta^d$ as a single simplex. Give the positive copy the product
orientation and define
\[
 \begin{aligned}
 \pi:D\Delta^4\times D\Delta^d&\longrightarrow DP,\\
 ([u,\varepsilon],[v,\delta])&\longmapsto[(u,v),\varepsilon\delta],
 \qquad \varepsilon,\delta\in\{+1,-1\}.
 \end{aligned}
\]
If either factor is on the boundary, $(u,v)\in\partial P$, so the
formula is independent of representatives. On each product of
copies the map is the natural affine identification and hence is PL
after common subdivision. Its fibers are precisely the orbits of the
involution interchanging the copies in both factors simultaneously.
Compactness identifies the orbit space homeomorphically with $DP$.
The saturation of an open set is the union of that set and its
translate, so $\pi$ is open.
For fixed $(u,v)$ in the interior of $P$ the four choices of
sign give two points over each copy. If just one coordinate is
on the boundary, two points lie over a single point of $DP$.
If both are on the boundary there is just one point in the
fiber. We compute its local degree by considering a normal circle.

Over the interiors of both factors the orientation signs in the
source and target are both $\varepsilon\delta$. If just one factor
is on the boundary, fixing the sign of the other gives a local inverse,
and $\pi$ is again an orientation-preserving local homeomorphism.
If both factors are on the boundary, use signed PL collar parameters
$s,t$. In the following formula we set $\sgn(0)=+1$ to select a
representative on the axes. Apart from the identity on $\RR^{d+2}$,
the map is
\[
 (s,t)\longmapsto \bigl[(|s|,|t|),\sgn(st)\bigr]
 \ \in D\bigl([0,\infty)^2\bigr).
\]
On the axes either sign gives the same point. The four edges of
$|s|+|t|=\epsilon$ map alternately onto the two copies of the segment
$u+v=\epsilon$ with corresponding endpoints identified
(Figure~\ref{fig:product}). The map of links is an orientation-preserving
double covering of a circle. Indeed, for $u,v>0$ the point
$(u,v)$ in the positive copy has lifts $(u,v),(-u,-v)$, and in
the negative copy it has lifts $(u,-v),(-u,v)$. Each contributes
one. Thus $\pi$ has local degree two on
$\partial\Delta^4\times\partial\Delta^d$ and one elsewhere.

\begin{figure}[htbp]
\centering
\small
\begin{tikzpicture}[
  x=1mm,y=1mm,line cap=round,line join=round,
  every node/.style={font=\small,text=ink,inner sep=1.1pt},
  seam/.style={draw=ink,line width=.58pt},
  bisector/.style={draw=ink!50,dash pattern=on 1.5pt off 1.7pt,line width=.4pt},
  axispt/.style={circle,inner sep=0pt,minimum size=4pt,draw=ink,line width=.7pt},
  direction/.style={-{Stealth[length=1.75mm,width=1.4mm]},line width=.78pt}]
  \coordinate (O) at (0,0);
  \coordinate (E) at (18,0);
  \coordinate (N) at (0,18);
  \coordinate (W) at (-18,0);
  \coordinate (S) at (0,-18);
  \coordinate (C) at (82,0);
  \coordinate (R) at (103,0);
  \coordinate (U) at (82,17);
  \coordinate (L) at (61,0);
  \coordinate (D) at (82,-17);
  \fill[sea!12] (E)--(N)--(O)--cycle (W)--(S)--(O)--cycle
                (R)--(U)--(L)--cycle;
  \fill[clay!12] (N)--(W)--(O)--cycle (S)--(E)--(O)--cycle
                 (L)--(D)--(R)--cycle;
  \draw[bisector] (9,9)--(-9,-9) (-9,9)--(9,-9) (U)--(D);
  \draw[seam] (W)--(E) (N)--(S) (L)--(R);
  \foreach \A/\B/\col in {E/N/sea,N/W/clay,W/S/sea,S/E/clay}{
    \draw[draw=\col,line width=.78pt] (\A)--(\B);
    \foreach \t in {.30,.80}{
      \draw[draw=\col,direction] (\A)--($(\A)!\t!(\B)$);
    }
    \filldraw[draw=\col,fill=white,line width=.63pt] ($(\A)!.5!(\B)$) circle (.64);
  }
  \foreach \A/\B/\col in {R/U/sea,U/L/sea,L/D/clay,D/R/clay}{
    \draw[draw=\col,line width=.78pt] (\A)--(\B);
    \draw[draw=\col,direction] (\A)--($(\A)!.55!(\B)$);
  }
  \filldraw[draw=sea,fill=white,line width=.63pt] (U) circle (.64);
  \filldraw[draw=clay,fill=white,line width=.63pt] (D) circle (.64);
  \foreach \P in {E,W,R,N,S,L} \node[axispt,fill=ink] at (\P) {};
  \foreach \P in {O,C} \fill[ink] (\P) circle (.85);
  \node[right=3pt] at (E) {$e_s$};
  \node[left=3pt] at (W) {$-e_s$};
  \node[above=3pt] at (N) {$e_t$};
  \node[below=3pt] at (S) {$-e_t$};
  \node[right=3pt] at (R) {$\bar e_s$};
  \node[left=3pt] at (L) {$\bar e_t$};
  \foreach \x/\y/\qsign/\col in {5/5/+/sea,-5/5/-/clay,-5/-5/+/sea,5/-5/-/clay,
                                82/7/+/sea,82/-7/-/clay}{
    \node[fill=\col!12,text=\col!84!black,inner sep=.55pt] at (\x,\y) {$\boldsymbol{\qsign}$};
  }
  \draw[draw=ink,line width=.68pt,-{Stealth[length=2.3mm,width=1.7mm]}]
    (26,0)--(53,0) node[midway,above=2pt] {$\pi|_{\mathrm{lk}(0)}\;\;(2{:}1)$}
    node[midway,below=3pt] {$(s,t)\sim(-s,-t)$};
\end{tikzpicture}
\caption{A normal slice of $\pi$. Opposite quadrants map to the same copy,
with $\bar e_s=\pi(\pm e_s)$ and $\bar e_t=\pi(\pm e_t)$. One circuit
of the source link traces the target link twice, giving local degree
two along $\partial\Delta^4\times\partial\Delta^d$.}\label{fig:product}
\end{figure}
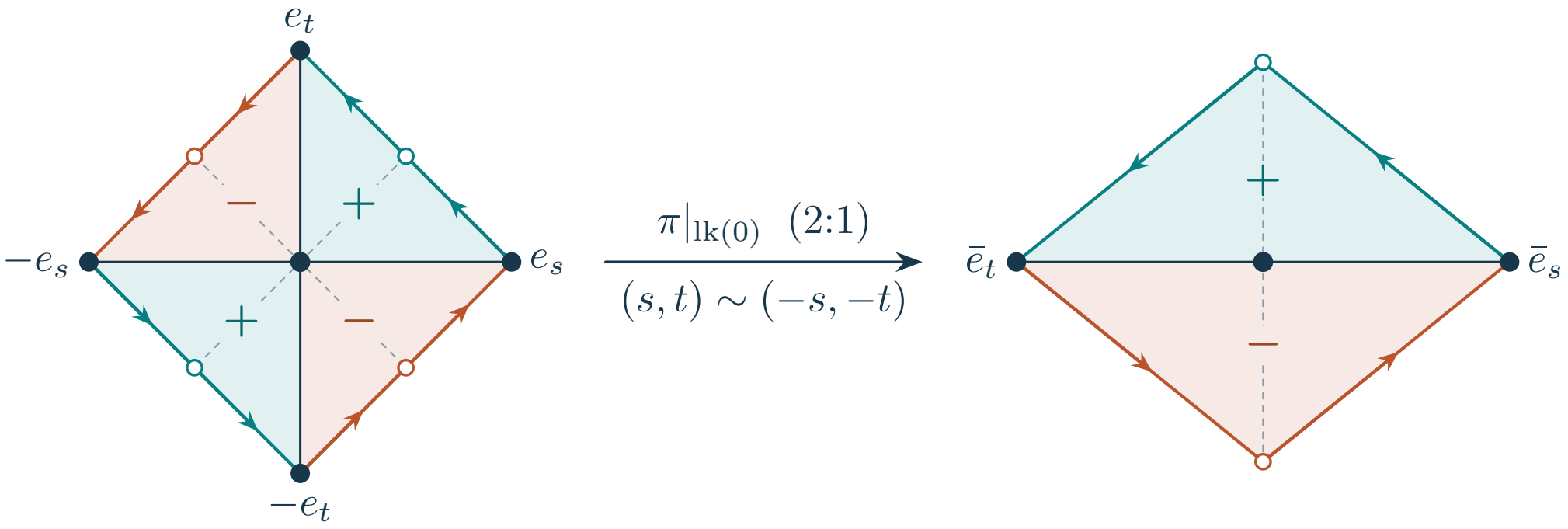

\emph{The inverse image of $\Sigma$.}
Put $f_0=\pi\circ(q\times h)$. A point in either copy of
$\Int\Delta^4\times\Int\Delta^d$ has two lifts under $\pi$,
each of total multiplicity $4\deg h$ under $q\times h$. Thus
$f_0$ is an orientation-preserving branched covering of degree
$2\cdot4\deg h=8\deg h$. The product and composition formulas give
\[
 i((u,z),f_0)=i(u,q)\,i(z,h)\,i((q(u),h(z)),\pi).
\]
For the present construction choose a finite PL triangulation $L$ of $N$.
Lemma~\ref{degree} applied to the barycentric coloring
$c_L:N\to\Delta^d$ gives an orientation-preserving PL branched
covering $h:N\to D\Delta^d$. Each open top-dimensional simplex of
$\sd L$ maps affinely and bijectively onto a copy of $\Int\Delta^d$.
Folding the two copies together recovers $c_L$.
Since $q^{-1}(b)=\{a\}$ and the fold on the first factor has only
one point over the vertex $b$, we have
\[
 f_0^{-1}(\Sigma)=A_0,\qquad f_0(a,y)=(b,c_L(y)).
\]
On $(X\setminus\{a\})\times N$ the product PL structure admits a
compatible locally finite product triangulation and makes $f_0$ PL.
With the triangulation $\sd L$ on $A_0$, the restriction is
non-degenerate and simplicial. Moreover,
\[
 i((a,y),f_0)=4\,i(y,h)\,i((b,h(y)),\pi).
\]
Thus $A_0\subset S_{f_0}$. If $y$ is in the relative interior of a
top-dimensional simplex of $\sd L$, then $i(y,h)=1$ by affine
invertibility. Also $h(y)$ lies in the interior of one copy, so
$i((b,h(y)),\pi)=1$. This proves all the assertions of
Theorem~\ref{main}. Since $p_2|_{A_0}$ is a
homeomorphism, equality holds in every degree.
\end{proof}

\emph{Example.}
Let $X$ be Freedman's closed simply connected oriented $E_8$
four-manifold. Its intersection form is even and unimodular of
signature eight. By~\cite[Theorem~1.5]{Fre} and
\cite[Theorem~12.2]{FNOP},
$\langle\kappa(X),[X]\rangle=\operatorname{sign}(X)/8=1$ modulo two.
Taking $N=\mathbb T^d$ we obtain, for every closed subset $K$ of
$X\times\mathbb T^d$ with PL complement,
\begin{equation}\label{ks:torus}
 \dim_{\FF_2}\check H^j(K)\ \ge\
 \dim_{\FF_2}\check H^j\bigl(f_0^{-1}(\Sigma)\bigr)
 =\binom{d}{j},\qquad 0\le j\le d .
\end{equation}
Here $A$, $C$ and $S_{f_0}\cap C$ all coincide with
$\{a\}\times\mathbb T^d$.

\subsection{The degree and the triangulation of the simplex}\label{sec:triangles}
The two parts of Theorem~\ref{product:degrees} use the same
count. Subdivision changes which simplices contribute to it.

Let $f_0\in\mathcal B(N,T)$ and put $D=\deg f_0$. Call the
$d$-simplices facets and the $(d-1)$-simplices ridges. For
a face $\eta$ of $C$ let $m(\eta)$ count the incident facets.
Given a facet $\delta$ of $T$ containing $f_0(\eta)$, let
$m_\delta(\eta)$ count those mapping onto $\delta$. Then
\begin{equation}\label{local:count}
                i(x,f_0)=4m_\delta(\eta)
                \qquad(x\in\relint\eta).
\end{equation}
Indeed, $f_0|_C$ is simplicial and non-degenerate over $T$.
Lemma~\ref{incidentcount} gives one summand for each of the
$m_\delta(\eta)$ facets. Each contributes four since $C=A$.
In particular, $m_\delta(\eta)$ is independent of $\delta$.

Over a boundary ridge there is only one choice of $\delta$,
so both incident facets contribute to $m_\delta(\eta)$.
This gives $4+4=8$ even after subdivision.

\Needspace{6\baselineskip}
\pdfbookmark[3]{The fiber over a boundary ridge}{map.ridge}%
\begin{lemma}[Boundary ridges]\label{product:ridge}
Each ridge of $C$ belongs to two facets. Over the relative
interior of a ridge of $T$ in $\partial\Sigma$, every point of
the fiber has local degree eight.
\end{lemma}

\begin{proof}
Let $\eta$ be a ridge contained in $l$ facets. Its link consists
of $l$ points, so for $x\in\relint\eta$ the link formula gives
\[
 H_d(C,C\setminus\{x\};\FF_2)
 \cong\widetilde H_0(\lk_C\eta;\FF_2)
 \cong\FF_2^{\,l-1}.
\]
The left side has rank one since $C$ is a closed manifold. Thus
$l=2$, also when $d=1$.

Choose a ridge $\rho$ of $T$ in $\partial\Sigma$ and take
$y\in\relint\rho$. For each $x\in f_0^{-1}(y)$, non-degeneracy
places $x$ in the relative interior of a ridge $\eta$ of $C$
mapping onto $\rho$. Both facets through $\eta$ map to the
unique facet $\delta$ of $T$ containing $\rho$. Thus
$m_\delta(\eta)=2$, and \eqref{local:count} gives
\[
 i(x,f_0)=4\cdot 2=8,\qquad
 D=\sum_{x\in f_0^{-1}(y)}i(x,f_0)=8\,\# f_0^{-1}(y).
\]
\end{proof}

Over the interior of a facet of $T$ the fiber therefore has
$D/4$ points, an even number. The signs on $C$ explain this
parity. Identify $C$ with $N$ and embed $\Sigma$ in $\RR^d$.
The composite $C\xrightarrow{f_0|_C}\Sigma\hookrightarrow\RR^d
\subset\Sp^d$ misses infinity and has degree zero. Each lift
contributes $+1$ or $-1$ to this degree by non-degeneracy.
If $n_+$ and $n_-$ count the two signs, then $n_+-n_-=0$,
while the ambient degree is $4(n_++n_-)=8n_+$.

For $N=\Sp^d$, $d\ge1$, keep $q$ fixed and vary the covering
of the second factor. Put $H=D\Delta^d$ and let $p:H\to\Delta^d$
be the fold along $L=\partial\Delta^d$. Since $\pi$ can branch
only when the second coordinate lies in $L$, we choose the
second covering with all branch values off $L$. Thus the two
maps never double the local degree at the same point.

\Needspace{8\baselineskip}
\pdfbookmark[3]{A common subdivision for all degrees}{map.fixedT}%
\begin{lemma}[A common subdivision]\label{product:common}
For each $m\ge1$ there is an orientation-preserving PL branched
covering $h_m:\Sp^d\to H$ of degree $m$ with
\[
               I(h_m)\le2,\qquad B_{h_m}\cap L=\varnothing ,
\]
and the maps $p\circ h_m$ can all be made simplicial and
non-degenerate over a single finite subdivision $T_d$ of
$\Delta^d$ depending only on $d$.
\end{lemma}

\begin{proof}
For $d=1$ take the ordinary $m$-fold covering of the circle.
Bisect the interval and lift the resulting four-edge triangulation
of $H$ to the covering circle.

For $d\ge2$ we join consecutive sheets alternately over two
disjoint balls in $H\setminus L$. A sheet used twice is modified
over different balls. Only two models are needed, regardless of $m$.

\emph{Complements of small simplices.}\phantomsection\label{simplexcomplement}
We need the small simplices and their lifts to have PL balls
as closed complements. The same observation applies in
Lemma~\ref{insert}.
In the boundary of a standard simplex the
closed complement of a facet is the cone on its boundary. A smaller
closed simplex contained in the interior of the facet also has a PL
ball as its closed complement. Indeed, the region between the two
boundaries is a PL collar. Take a common simplicial fan refining the
radial decompositions of both boundaries from a common interior
point and triangulate the resulting truncated cones compatibly as
prisms. Attaching this collar to the complementary ball gives a
PL ball.

\emph{The two fixed models.}
Fix two disjoint small closed $d$-simplices $U_1,U_2$ in
the interior of one copy of $\Delta^d$. For each $i$ the closed
complement $H\setminus\Int U_i$ is a PL ball. Indeed, it consists
of the other copy of $\Delta^d$ with the region
$\Delta^d\setminus\Int U_i$ attached along $\partial\Delta^d$.
The radial subdivision just described identifies this region
with a collar, which we absorb by reparametrizing a boundary
collar of the other copy.

For $i=1,2$ choose a twofold PL branched covering
$W_i:\Sp^d\to H$ with $B_{W_i}\subset\Int U_i$ and two disjoint
balls $E_i^+,E_i^-$ mapping homeomorphically onto
$H\setminus\Int U_i$. To do so, join the double covering
of $\Sp^1$ with the identity of $\Sp^{d-2}$. Along the second
factor the normal map is the cone on the circle covering, of local
degree two. Elsewhere the map is a local homeomorphism. In
standard sphere triangulations avoid the target $(d-1)$-skeleton,
the image of the source $(d-1)$-skeleton and the branch values.
These finite polyhedra have dimension less than $d$.
In the remaining open set choose a small closed simplex in an
evenly covered neighborhood. After subdividing for the PL map,
shrink the simplex so that both inverse branches are affine on
it. The simplex and its two lifts then lie in open facets of
the standard triangulations. By the preceding collar
construction all three closed complements are PL balls. Map the
target simplex onto $H\setminus\Int U_i$ by an orientation-preserving
PL homeomorphism and extend over the complementary ball by coning.
The two lifts give $E_i^\pm$.

\emph{Varying the number of sheets.}
The balls $U_1,U_2$ and the two models $W_1,W_2$ are independent of $m$.
Start with $m$ copies of $H$ mapping by the identity. For
$j=1,\ldots,m-1$ use $i=1$ for odd $j$ and $i=2$ for even $j$.
Remove $\Int U_i$ from copies $j$ and $j+1$ and join their boundary
spheres by a fresh copy of
\[
 P_i=W_i^{-1}(U_i)=\Sp^d\setminus
                 (\Int E_i^+\cup\Int E_i^-),
\]
identifying the two boundaries by their maps to $\partial U_i$.
Consecutive operations use disjoint balls on their common sheet.
For example, with four sheets we use $U_1$ on sheets $1,2$,
$U_2$ on sheets $2,3$, and $U_1$ again on sheets $3,4$.
The two operations over $U_1$ have no sheet in common.

To identify the source, observe that at each step the new sheet outside $\Int U_i$ fills the hole
corresponding to $E_i^-$. Thus the ball removed from the previous
sphere is replaced by the PL ball $\Sp^d\setminus\Int E_i^+$.
The boundary identification extends by coning, so the source
remains a PL sphere.

Along each gluing sphere the two sides map homeomorphically
onto neighborhoods on opposite sides of $\partial U_i$. Counting
sheets off $U_1\cup U_2$ gives an orientation-preserving branched
covering of degree $m$. The next operation on a common sheet takes
place over the other ball, away from the new singular points.
Nonconsecutive operations may have common branch values, but
their singular points lie in disjoint pieces of the covering
sphere. Thus each singular point still has local degree two.

\emph{A common subdivision.}
For every $m$ the pieces carry copies of just three maps.
\[
 p:H\to\Delta^d,\qquad
 p\circ W_1|_{P_1}:P_1\to\Delta^d,\qquad
 p\circ W_2|_{P_2}:P_2\to\Delta^d .
\]
Start with finite triangulations respecting the balls $U_i$ in $H$
and all gluing boundaries, with the maps affine on each simplex.
Finite fibers force affine injectivity. Subdivide $\Delta^d$
compatibly with all simplex images and pull back on each simplex.
On each of $\partial E_i^+$ and $\partial E_i^-$ separately,
$W_i$ is a homeomorphism onto $\partial U_i$. Since $p$ is
injective on $U_i$, the pullback gives two simplicial isomorphisms
onto $p(\partial U_i)$. We use one to attach $\partial E_i^+$
to the copy of $\partial U_i$ on sheet $j$ and the other to
attach $\partial E_i^-$ to its copy on sheet $j+1$.

Subdivide the target and all three sources barycentrically once.
The union of the gluing boundaries in each piece is now a full
subcomplex. Indeed, if all the barycenters in a chain belong to
this union, so does the largest simplex in the chain. Thus every
simplex outside the gluing subcomplex has a vertex belonging to
its own piece alone. The seams are disjoint and each joins two
different pieces, so no two vertices of one piece are identified.
It follows that distinct simplices in the quotient have distinct
vertex sets. Denote the resulting target subdivision by $T_d$.
For every $m$ we use copies of the same triangulated pieces, with
no further subdivision of $T_d$.
\end{proof}

When $\Sigma$ is unsubdivided, $m_\delta(\eta)=m(\eta)$ for
every $\eta$. Coloring each vertex of $C$ by its image gives a
\emph{balanced} triangulation, one in which each facet has all
$d+1$ colors. Counting its facets controls the degree. Counting
the facets of its vertex links controls the largest local degree
on $C$. Both counts have gaps.

\Needspace{8\baselineskip}
\pdfbookmark[3]{Gaps in the facet counts}{map.facetcount}%
\begin{lemma}[Facet counts]\label{product:facets}
Let $C$ be a finite pure balanced simplicial complex of dimension
$d\ge1$ with two facets at each ridge. Let $t$ count its facets
and $m(v)$ those containing a vertex $v$.
Then $m(v)\ge2^d$ for all $v$, and either $t=2^{d+1}$ or
$t\ge3\cdot2^d$. In the latter case, if $C$ is connected and
$d\ge2$, then some $m(v)$ is at least $3\cdot2^{d-1}$.
\end{lemma}

\begin{proof}
Each color class $V_i$ has at least two vertices, as one sees by
crossing a ridge missing that color. The link of a vertex $v$
is balanced in the remaining $d$ colors.
For $d\ge2$, adjoining $v$ to a ridge of the link gives a
ridge of $C$. Deleting $v$ from its two incident facets gives
exactly the two facets of the link containing the original ridge.
For $d=1$ each vertex link consists of
two points. Since $m(v)$ counts the facets of the link, induction
on $d$ gives
\[
          m(v)\ge2^d,\qquad
          t=\sum_{v\in V_i}m(v)\ge2^d\,\#V_i\ge2^{d+1}.
\]
Equality $t=2^{d+1}$ forces two vertices per color and all choices
of one vertex per color as facets. This is the boundary of a
cross-polytope. If $t>2^{d+1}$, some color occurs at least three
times, since the vertices determine a simplex uniquely. Hence
$t\ge3\cdot2^d$.

\emph{The vertex links.}
Suppose $C$ is connected, $d\ge2$ and $t>2^{d+1}$. We claim that
some vertex link has more than $2^d$ facets. Otherwise every vertex link
is the boundary of a cross-polytope. Fix a facet
$[v_0,\ldots,v_d]$ and let $w_i$ replace
$v_i$ across the opposite ridge. Fix distinct colors $i,j$ and
choose a third color $k$. Both replacements, of $v_i$ and of $v_j$,
leave $v_k$ in the facet. Thus $\lk v_k$ contains $v_i,w_i$ of
color $i$ and $v_j,w_j$ of color $j$. In a cross-polytope boundary
any two vertices of different colors are adjacent. In particular
$w_i$ and $w_j$ are adjacent.

For $d=2$ the initial triangle and its three neighbors already
supply all the edges $v_iv_j$ and $w_iv_j$ with $i\ne j$.
The link of the remaining vertex $v_k$ is a quadrilateral with
opposite pairs $v_i,w_i$ and $v_j,w_j$. It supplies the missing
edge $w_iw_j$. Thus each of the six vertices already has all
four of its neighbors among the six.

In general each of the $2(d+1)$ vertices already has $2d$
neighbors in this set. They exhaust its link, so no edge
leaves the set. Since $C$ is connected, so is its $1$-skeleton.
There would then be only two vertices of each color, a
contradiction. Applying the preceding count to a nonminimal
link gives $m(v)\ge3\cdot2^{d-1}$ for some $v$.
\end{proof}

\Needspace{7\baselineskip}
\pdfbookmark[3]{Proof of Theorem 1.4}{map.degreeproof}%
\begin{proof}[Proof of Theorem~\ref{product:degrees}]
\emph{(i) Arbitrary finite subdivisions.}
Lemma~\ref{product:ridge} gives $8\mid D$ and $I(f_0)\ge8$
by summing over the fiber of a point in an open boundary ridge.

For $N=\Sp^d$ take $h_m$ and $T_d$ from Lemma~\ref{product:common}.
Set $f_0=\pi\circ(q\times h_m)$ as in Section~\ref{sec:products}.
Its degree is $8m$ and \eqref{product:fiber} holds. Give
$\Sigma=\{b\}\times\Delta^d$ the subdivision $T_d$ and extend it
to the target sphere by coning the remaining faces from interior
points in order of increasing dimension. Suppressing the constant
coordinate $b$, the restriction to $C$ is $p\circ h_m$.
Each open facet of $C$ maps into $\Int\Delta^d$ by an affine
homeomorphism onto an open target facet. There $h_m$ is locally
a homeomorphism and $\pi$ has local degree one, giving ambient
local degree four on $C$ along these facets.

Branching of $\pi$ at $(q(u),h_m(z))$ requires $h_m(z)\in L$,
in which case $i(z,h_m)=1$. Thus at every $(u,z)$ we have
\[
 i((u,z),f_0)=i(u,q)\,i(z,h_m)\,i((q(u),h_m(z)),\pi)\le 4\cdot2.
\]
Equality holds for $u=a$ and $h_m(z)\in L$.

\Needspace{4\baselineskip}
\pdfbookmark[3]{The unsubdivided simplex}{map.3816}%
\emph{(ii) The trivial subdivision.}
Every facet of $C$ now covers $\Sigma$. If $t$ is the number
of facets, \eqref{local:count} becomes
\begin{equation}\label{incidence}
 \deg f_0=4t,\qquad
 \max_{x\in C}i(x,f_0)=4\max_v m(v)\le I(f_0).
\end{equation}
Indeed $m(\eta)\le m(v)$ for each vertex $v$ of $\eta$, so
the maximum on $C$ occurs at a vertex. Lemmas~\ref{product:ridge}
and~\ref{product:facets} give $I(f_0)\ge4\cdot2^d$ and either
$D=4\cdot2^{d+1}$ or $D\ge4\cdot3\cdot2^d$. In the latter case
$d\ge2$ gives $I(f_0)\ge4\cdot3\cdot2^{d-1}$.

\emph{Sharpness.}
For the product covering the maximum occurs on $C$.
Use the affine coloring of any balanced PL triangulation of
$N$ in the product construction. The open facets map homeomorphically
onto $\Int\Delta^d$ and exhaust its preimage, so Lemma~\ref{degree}
again gives $h$. For $u\in X$ and $z\in N$ we have
\[
 i((u,z),f_0)=i(u,q)i(z,h)i((q(u),h(z)),\pi)
             \le 4i(z,h)i((b,h(z)),\pi)=i((a,z),f_0).
\]
Indeed $i(u,q)\le4$ and $\pi$ has local degree two precisely when
both entries lie on the respective common boundaries, with $b$ on
the first. Thus $I(f_0)=4\max_v m(v)$.

For $k=2,3$ suspend an alternately colored $2k$-cycle $d-1$ times,
using a new color for each pair of suspension vertices. Each
suspension doubles the facet count and the number of facets at
each old vertex. Each new pole belongs to as many facets as the
previous sphere had. Thus the total is $t=2k\cdot2^{d-1}=k2^d$,
a cycle vertex belongs to $2\cdot2^{d-1}=2^d$ facets, and a pole
introduced at the $j$th suspension belongs ultimately to
\[
          (2k\cdot2^{j-1})\,2^{d-1-j}=k2^{d-1}
          \qquad (1\le j\le d-1)
\]
facets. Thus $\deg f_0=4k2^d$. For $d\ge2$ the corresponding
maxima are $4\cdot2^d$ for $k=2$ and $4\cdot3\cdot2^{d-1}$
for $k=3$. For $d=1$ there are no suspension vertices and both
maxima are eight. These are precisely the lower bounds above.

\emph{Large degrees.}
Start with a balanced PL triangulation of $N$ with $t_0$ facets,
for instance a barycentric subdivision. Fix a color. Each facet
has one ridge missing that color and each such ridge belongs to
two facets. Hence $t_0$ is twice the number of these ridges.
Form a balanced connected sum~\cite[\S2.2]{KN} with either of
the preceding spheres, replacing a facet of $N$ by the sphere
minus an open facet and matching boundary colors. For $k=2$
this is the elementary cross-flip of a facet~\cite{IKN}.

To see the replacement directly, realize the sphere as the boundary
of the iterated bipyramid over a convex $2k$-gon. Project from a
point just beyond the chosen facet and strictly inside the other
facet half-spaces. The resulting Schlegel diagram~\cite{Zie}
triangulates the chosen facet with its boundary unchanged. Indeed,
each ray through the relative interior exits the polytope once
on the remaining boundary. The projected faces form a simplicial
subdivision, and affine interpolation on each face gives the PL
identification. Thus the replacement preserves the PL structure
and adds $k2^d-2$ facets.

The two possible increases in $t/2$ are
\[
       \alpha=2^d-1,\qquad \beta=3\cdot2^{d-1}-1 .
\]
Since the degree after an increase of $m$ in $t/2$ is
$8(t_0/2+m)$, it suffices to express each sufficiently large
$m$ as a nonnegative integral combination of $\alpha$ and $\beta$.
These integers are relatively prime, since $\beta-\alpha=2^{d-1}$
and $\alpha$ is odd.
Given $m\ge(\alpha-1)(\beta-1)$, choose $0\le j<\alpha$ with
$j\beta\equiv m\pmod\alpha$. Then
\[
 m-j\beta\ge(\alpha-1)(\beta-1)-(\alpha-1)\beta
           =1-\alpha>-\alpha.
\]
Since $m-j\beta$ is divisible by $\alpha$, it is a nonnegative
multiple of $\alpha$. Repeating the two replacements
therefore realizes
\[
       \deg f_0=8s\qquad
       \text{for every integer }s\ge t_0/2+(\alpha-1)(\beta-1)
\]
with the full preimage in \eqref{product:fiber}.
This sufficient lower bound on $s$ depends on the initial
triangulation through $t_0$.
\end{proof}

\subsection{The ordinary covering off the branch set}\label{regularsec}
The restrictions in Theorem~\ref{product:degrees} came from
counting sheets over $\Sigma$. Away from $\Sigma$ we can
rearrange the sheets inside balls. Connectedness of the ordinary
covering gives transitive monodromy, and the branch simplices
of codimension two supply the meridians. Throughout the proof
of Theorem~\ref{profiles} we allow any fixed finite subdivision
of $\Sigma$ in Theorem~\ref{main}.

\begin{lemma}\label{regular}
Let $M$ be connected and let $f$ be as in Theorem~\ref{main},
allowing a finite subdivision of $\Sigma$. Then $B_f\setminus\Sigma$ is a locally
finite subpolyhedron of $\Sp^n\setminus\Sigma$ of dimension at
most $n-2$. If nonempty, it is pure of dimension $n-2$.
Moreover, the restriction
\[
       M\setminus f^{-1}(B_f)\longrightarrow\Sp^n\setminus B_f
\]
is a connected ordinary covering.
\end{lemma}
\begin{proof}
Write $C=f^{-1}(\Sigma)$. With $\FF_2$ coefficients, since $C$
is a finite polyhedron of dimension at most $n-4$, \eqref{dual} gives
\[
 H_i(M,M\setminus C)\cong\check H^{n-i}(C)=0\qquad(i=0,1).
\]
Thus $H_0(M\setminus C)\to H_0(M)$ is an isomorphism, so $M\setminus C$
is path connected.

\emph{Triangulation of the restriction.}
The two open sets $M\setminus A$ and $M\setminus C$ have
different uses here. On the first, $f$ is PL, so we can
triangulate $C\setminus A$ as a subcomplex. On the second,
$f$ is also proper as a map to $\Sp^n\setminus\Sigma$.
Indeed, the inverse image of a compact subset of this target
is compact in $M$ and misses $C$. We use properness only on
the second open set.

Take a finite PL triangulation of the sphere with
$\Sigma$ a subcomplex, arbitrary if $\Sigma=\varnothing$.
Apply~\cite[Theorem~3.6(B)]{Hudson} to subdivide the locally finite
triangulation of $M\setminus A$ so that $f$ takes each simplex
affinely into a target simplex. This step uses no properness on
$M\setminus A$. A target simplex meets $\Sigma$ in a union of faces.
In each source simplex the inverse image of a face is empty or a
face, being the common zero set of nonnegative affine coordinates.
Thus $C\setminus A$ is a subcomplex.

We next triangulate the restriction between the two complements.
After barycentric subdivision on each side the deleted subcomplex
is full, so it contains every simplex with
all vertices in it. Let $s$ be the sum of the coordinates at
vertices outside that subcomplex. The complement is $s>0$.
Cutting at $s=1/l$ for $l\ge1$ and subdividing the resulting
polytopes as in Lemma~\ref{pl:open} gives locally finite PL
triangulations of both complements. The restriction becomes
simplicial after further subdivision by
\cite[Theorem~3.6(C)]{Hudson}.
For clarity, first make the map affine from each simplex of
the covering manifold into a simplex of the base. Each affine
map is injective, since the fibers are finite. By properness the
inverse image of a compact set meets only finitely many simplices.
The family of simplex images is therefore locally finite.
Subdivide these images compatibly and pull the subdivisions back
by the affine injections. This gives a non-degenerate simplicial
map.

At $x\in\relint\sigma$, local injectivity is equivalent to distinct
cofaces of $\sigma$ having distinct images. To see necessity,
suppose two distinct cofaces have the same image $\tau$. For
$0<t<1$ the point
$(1-t)f(x)+t b_\tau$, where $b_\tau$ is the barycenter of $\tau$,
lies in $\relint\tau$. Its affine inverses in the two cofaces are
distinct and both tend to $x$ as $t\to0$.

Conversely, if no two cofaces have
the same image, the carrier of an image point determines its
source simplex in the open star of $\sigma$, and the barycentric
coordinates determine the point. Local injectivity is therefore
constant on $\relint\sigma$.

Since $f$ is open, it is a local homeomorphism wherever it is
locally injective. Hence $S_f\setminus C$ is a union of open
simplices. It is relatively closed in $M\setminus C$, so it
contains their faces and is a subcomplex. Openness forces the
two $n$-simplices incident to any $(n-1)$-simplex to map to
opposite sides. Thus both $S_f\setminus C$ and its image
$B_f\setminus\Sigma$ have dimension at most $n-2$.

\emph{Perturbing paths relative to their endpoints.}\phantomsection\label{avoidpaths}
Let a path in a connected PL manifold have endpoints off a
closed locally finite subpolyhedron of codimension at least two.
We can deform it, fixing its endpoints, to a polygonal path
missing the subpolyhedron. Subdivide the path into arcs in
convex coordinate balls or half-balls with compact closures in
larger charts. Move the subdivision points off the subpolyhedron
along short arcs in the overlaps. In each chart apply the
two-segment construction of Lemma~\ref{core:piece}. Only finitely
many simplices have to be avoided, and each spans with either
endpoint an affine space of dimension at most $(n-2)+1=n-1$.
Contractibility of the charts gives the required homotopy.
We may choose the charts in any prescribed open neighborhood
of the path.

\emph{Purity.}
We prove the assertion first for $S_f\setminus C$. Suppose this
subcomplex has a maximal simplex of dimension at most $n-3$ and
let $x$ lie in its relative interior. Choose a relatively compact
open neighborhood $U$ of $x$ in $M\setminus C$ such that
$\overline U\cap f^{-1}(f(x))=\{x\}$ and $S_f\cap U$ lies in
the given simplex. In a PL chart at $f(x)$ the image of the
simplex is locally a linear
subspace $P$ of codimension at least three. This follows from the
product chart at an interior point of a simplex, with normal factor
the open cone on its spherical link.
Shrink $U$ so that $f(\overline U)$ lies in the chart. Take a small
open ball $D$ about $f(x)$ missing $f(\partial U)$. The component $W$
of $f^{-1}(D)$ containing $x$ cannot cross $\partial U$ and so lies
in $U$. The component $W$ is open in $f^{-1}(D)$ by local
connectedness and is closed there. Openness gives an open
restriction $W\to D$, and closedness makes the restriction of
the proper map $f^{-1}(D)\to D$ proper. Its image is therefore
open and closed in $D$, hence all of $D$.
Since $W\subset U$, we have $f(S_f\cap W)\subset P$. We need
this inclusion only for $W$, irrespective of the branch values
of the other components. Over $D\setminus P$ the restriction
to $W$ is a proper local homeomorphism and hence an ordinary
covering
\[
                     W\setminus f^{-1}(P)\longrightarrow D\setminus P .
\]
Since $f$ is injective on its linear pieces, $f^{-1}(P)\cap W$ is
a relatively closed subpolyhedron of codimension at least three.
Thus the source is path connected. The target is homotopy equivalent
to a sphere of dimension at least two, hence simply connected.
The covering has one sheet. Two distinct points of $W$ with the same
image would have disjoint open neighborhoods whose images have a
nonempty open intersection, necessarily meeting $D\setminus P$.
It follows that $W\to D$ is a homeomorphism, contrary to
$x\in S_f$. This proves purity of $S_f\setminus C$ and, by
non-degeneracy, of $B_f\setminus\Sigma$.

Finally, $A\subset S_f$ and $f(A)=\Sigma$ imply $\Sigma\subseteq B_f$.
Since $C=f^{-1}(\Sigma)$,
\[
 M\setminus f^{-1}(B_f)
 =(M\setminus C)\setminus f^{-1}\bigl(B_f\setminus\Sigma\bigr).
\]
On the right we remove a closed locally finite subpolyhedron of
codimension at least two from the path connected manifold
$M\setminus C$. The result is path connected, and the restriction
is a proper local homeomorphism, giving the claimed covering.
\end{proof}

\subsection{Monodromy and stabilization}\label{stab:section}

To join sheets along a tree we need a transposition of two
specified sheets for each edge. A simple branch neighborhood supplies
one transposition, and conjugation by $\sym_D$ supplies all
the others. When we raise the degree, the last added sheet gives
both the simple branch neighborhood and the full symmetric group
(Lemma~\ref{insert}). At fixed degree we obtain them by splitting
meridians (Lemma~\ref{splitting}).

Label the fiber over a regular value $b$. Lifting a loop in
$\Sp^n\setminus B_f$ based at $b$ gives a permutation of this
fiber~\cite[Sections~2.1--2.2]{AP}. We multiply loops in order
of traversal and compose permutations as functions. Accordingly,
$\omega_f$ assigns to a loop the inverse of its endpoint
permutation, giving a left action as in~\cite[Section~1.3]{Hat}.
For connected $M$ this action is transitive, since a path in
the covering of Lemma~\ref{regular} joining two points of the
fiber projects to a loop.

For stabilization by a single sheet in dimension four,
see~\cite[Section~2]{IP} and~\cite[Section~4]{PZ}. We use the
following sphere coverings in every dimension $n\ge4$.

\begin{lemma}\label{spherecover}
For each $m\ge2$ there is an orientation-preserving $m$-fold PL
branched covering $w_m:\Sp^n\to\Sp^n$ with monodromy group
$\sym_m$. Its branch set consists of $m$ closed PL
$(n-2)$-balls with disjoint interiors and common boundary.
The partition is $(m)$ over one of the balls, including its
boundary. Over the interior of each of the other balls it is
$(2,1^{m-2})$, with one point of local degree two and $m-2$
ordinary points.
\end{lemma}
\begin{proof}
Take distinct points $b_1,\ldots,b_m$ of the oriented
two-sphere. For generators of the fundamental group of the
punctured sphere choose based meridians whose ordered product
is the identity. Assign to them the permutations
\begin{equation}\label{stab:perms}
 \tau_j=(j\ \ j+1)\quad(1\le j<m),\qquad
 \tau_m=(\tau_1\cdots\tau_{m-1})^{-1}.
\end{equation}
The last permutation is an $m$-cycle, and the first $m-1$
transpositions generate $\sym_m$. Delete pairwise disjoint small open
PL disks about the $b_j$. The remaining surface is path connected,
locally path connected and semilocally simply connected. The meridians
have the single defining relation that their product is the identity.
The permutation description of covering spaces~\cite[Section~1.3]{Hat}
gives the corresponding $m$-sheeted covering, connected by transitivity.
Lift the orientation and a finite PL triangulation. The components
over each boundary circle correspond to the cycles of $\tau_j$,
including its fixed points. Cone off each lifted circle and its target
circle and extend by the cone of the circle covering. A cycle of length
$e$ gives an open map of local degree $e$ at the cone point, and the
two sides at each seam map to opposite sides. This gives a PL branched
covering of the two-sphere by a closed connected oriented surface.
Its Euler characteristic is
\[
 m(2-m)+(m-1)(m-1)+1=2 ,
\]
since each of the first $m-1$ permutations has $m-1$ cycles and
the last has one. By the classification of closed surfaces the
covering surface is a PL two-sphere. Denote the covering by
$\pi_m$.

To pass to dimension $n$, take the simplicial join
\begin{equation}\label{stab:join}
 w_m=\pi_m*\id:\Sp^2*\Sp^{n-3}\longrightarrow
                  \Sp^2*\Sp^{n-3}.
\end{equation}
Both joins are standard PL $n$-spheres. Off the second factor,
the open cone on $\Sp^{n-3}$ gives an open $(n-2)$-ball. In
these coordinates the map is $\pi_m$ times the identity on that
ball. Use the corresponding product orientations.

At a point of the second factor the normal coordinates form
the open cone on $\Sp^2$. The map is the open cone on $\pi_m$
times the identity in the $n-3$ tangential coordinates. Such a point
has just one preimage. Openness at the cone point follows from
compactness of the base and surjectivity of $\pi_m$. In any small
cone neighborhood a sufficiently close regular value has $m$
preimages, all of local degree one, giving local degree $m$ at the
cone point. Hence $B_{w_m}$ is the union of the balls
$\{b_j\}*\Sp^{n-3}$. The assertion about the interiors follows
from \eqref{stab:perms}. In particular a meridian at an interior
point of a ball corresponding to a transposition interchanges
two sheets. The loops in the first factor avoiding the $b_j$
already generate $\sym_m$.
\end{proof}

Inserting $w_m$ on one sheet raises the degree by $m-1$.
For several insertions the increases add. The effect on
monodromy requires more care, since a loop acting by a
transposition on one block of sheets may also move letters
in another block.

\Needspace{9\baselineskip}
\begin{lemma}\label{insert}
Let $f$ be a branched covering of degree $d$ as in
Theorem~\ref{main}. Let $U$ be a small closed PL ball with an
evenly covered neighborhood disjoint from $\Sigma$, and suppose
its closed complement is a PL ball. Choose $s\le d$ distinct
sheets over $U$ and integers $m_1,\ldots,m_s\ge2$.

\textup{(i)} By changing $f$ on these sheets alone we obtain a
branched covering $h$ such that
\begin{equation}\label{stab:degree}
 \deg h=d+\sum_{j=1}^s(m_j-1),\qquad
 B_h=B_f\cup\bigcup_{j=1}^s C_j .
\end{equation}
Here $C_j\subset\Int U$ is a PL copy of $B_{w_{m_j}}$.
Over $\Int U$ the modified $j$th sheet has the same fibers
as $w_{m_j}$. Each $C_j$ may be moved independently by a PL
homeomorphism of $U$ fixed on $\partial U$. The covering $h$
satisfies Theorem~\ref{main} with the same $A,\Sigma$ and
agrees with $f$ near $A$.

\textup{(ii)} With base point on $\partial U$, the monodromy
group of $h$ contains that of $f$ acting trivially on the added
letters. Suppose that a ball in $C_j$ corresponding to a transposition
has an interior point outside every $C_i$ with $i\ne j$.
Then the monodromy group also contains the full symmetric
group $\sym_{m_j}$ on the original letter of sheet $j$ and
its $m_j-1$ new letters. This subgroup fixes every other letter.
\end{lemma}

\begin{proof}
First consider one sheet $B$ and put $m=m_j$. Choose a closed
$n$-simplex $K$ of regular values of $w_m$ whose inverse image
consists of $m$ disjoint simplices $E_1,\ldots,E_m$. We may
arrange that $K$ and the $E_i$ have PL balls as closed
complements. Indeed, represent both spheres by
$\partial\Delta^{n+1}$ and subdivide so that $w_m$ is simplicial
and non-degenerate. Shrink a top-dimensional image simplex into
its interior. The smaller simplex and its lifts now lie in the
interiors of facets of the original standard spheres.
By the \hyperref[simplexcomplement]{collar construction} in
Section~\ref{sec:triangles}, the region between each smaller simplex
and its standard facet is a PL collar. Attaching it to the cone on
the boundary of the facet gives a PL ball in each case. The same
argument gives the desired choice of $U$.

Identify the base of $w_m$ with $\Sp^n$ by an orientation-preserving
PL homeomorphism taking the closed complement of $K$ onto $U$.
To do so, identify these two balls and extend their boundary
identification by coning over the complementary balls. Continue
to denote the covering by $w_m$. Identify the boundary of the
ball $P=\Sp^n\setminus\Int E_1$ with that of $B$ by
\[
 \left(f|_{\partial B}\right)^{-1}\circ w_m|_{\partial P}.
\]
Since $B$ misses $A$ and comes from an evenly covered neighborhood,
$f|_B:B\to U$ is an orientation-preserving PL homeomorphism.
The restriction $w_m|_{E_1}$ preserves orientation onto the closed
complement of $U$. Reversing both boundary orientations shows that
$w_m|_{\partial P}:\partial P\to\partial U$ preserves orientation.
Coning the boundary identification gives an orientation-preserving
PL homeomorphism $\theta:P\to B$. Put $h|_B=w_m\circ\theta^{-1}$.
This agrees with $f$ on $\partial B$. The map $w_m$ is a local
homeomorphism near $\partial E_1$ carrying the $P$ side to the $U$
side. The exterior collar of $B$ still maps locally by $f$ to the other side.
The two local inverses agree on the common boundary, so $h$ is an
orientation-preserving local homeomorphism at every seam point.
Postcomposing this model by a PL homeomorphism of $U$ fixed on
$\partial U$ and extended by the identity moves its branch values.

The replacement takes place inside the source ball $B$, but it
adds $m-1$ ordinary preimages to every value outside $U$.
Indeed, each $\theta(E_k)$, $2\le k\le m$, maps homeomorphically
onto the closed complement of $U$. A value outside $U$ thus gains
one point in each $\theta(\Int E_k)$.

Over $\partial U$ the original point on the seam is joined by one
point on each $\theta(\partial E_k)$, $2\le k\le m$. Over $\Int U$
the replacement gives the complete model fiber, since
$w_m^{-1}(U)\subset P$.
For example, when $m=2$ we have removed only $\Int E_1$.
The ball $\theta(E_2)$ remains inside $B$ and supplies one new
ordinary preimage of every point of $\Sigma$, since $\Sigma$
misses $U$.
The selected balls in the covering manifold are disjoint, so
we can make all the replacements simultaneously. The resulting
map is continuous, open and orientation preserving, with finite
fibers. It retains every old singular point and has new singular
points only in the replaced balls. At a point of $\Int U$ off
all the $C_j$, the $d-s$ unchanged sheets contribute one each
and the $j$th replacement contributes $m_j$. This proves
\eqref{stab:degree}.
The map remains PL on $M\setminus A$ and is unchanged near $A$.
Since $\Sigma$ misses $U$,
\begin{equation}\label{stab:sigma}
 h^{-1}(\Sigma)\cong f^{-1}(\Sigma)\ \sqcup\
       \bigsqcup_{j=1}^s\bigsqcup_{k=2}^{m_j}\Sigma ,
\end{equation}
where $h$ restricts to a homeomorphism onto $\Sigma$ on each
new copy. Pull back the chosen triangulation of $\Sigma$ to each
new copy and keep the original triangulation on $f^{-1}(\Sigma)$. Thus for $\Sigma\ne\varnothing$
the full preimage still has a finite pure $(n-4)$-dimensional
triangulation with $A$ as a subcomplex and the same map on $A$.
For $\Sigma=\varnothing$ the full preimage remains empty.

\emph{The old monodromy.}
Fix $y_*\in\partial U$. As just described, $h^{-1}(y_*)$ consists
of the original $d$ points together with $m_j-1$ added points for each
model. Write $I_j$ for the set of these added points of the $j$th
model together with its seam point. Each loop of old regular values
based at $y_*$ is homotopic in that set, relative to the base point,
to one missing $\Int U$. Indeed, approximate the loop by a polygonal
loop in this open set and subdivide with $\partial U$ a subcomplex.
There are then only finitely many excursions into $\Int U$. In the
contractible ball $U$ replace each by a boundary path with the same
endpoints. The old lifts of the resulting loop are still lifts for $h$.
The loop fixes all added letters since every added sheet is trivial
over the closed complement of $U$. This embeds the old monodromy
group in the new one as claimed.

\emph{The action on a single block.}
Put $V=U\setminus\bigcup_i C_i$. Loops in $V$ preserve each $I_j$
and fix the letters of the unchanged sheets, since the different
models lie in disjoint balls. Consider the $j$th model alone.
Since the closed complement of $U$ is a ball free of branch
values, the preceding
argument pushes its regular loops into $U\setminus C_j$.
Apply the \hyperref[avoidpaths]{path perturbation} of
Lemma~\ref{regular} in this manifold with boundary, using half-ball
charts at $\partial U$. The set
$(\bigcup_{i\ne j}C_i)\setminus C_j$ is relatively closed there
and has codimension at least two. The homotopy fixes the base point
and stays in $U\setminus C_j$, preserving the permutation on $I_j$.
Thus the action of the loops in $V$ on $I_j$ is the full group
$\sym(I_j)$. We still have to realize these permutations while
fixing every letter outside $I_j$.

\emph{Independent transpositions.}
At the point in the hypothesis choose a small contractible neighborhood
in $\Int U$ disjoint from all other $C_i$. The product coordinates of
Lemma~\ref{spherecover} give a small transverse circle in this
neighborhood. It induces a transposition for the $j$th model and is
null-homotopic off the branch values of each other model. Since $V$ is
path connected by the same perturbation argument, join this circle to
the base point in $V$. The resulting transposition $\tau$ fixes every
letter outside $I_j$.

Write $\tau=(a\,b)$. For $\sigma\in \sym(I_j)$ take a loop in $V$
whose permutation $g$ restricts to $\sigma$ on $I_j$. Then
\[
                    g\tau g^{-1}=(\sigma(a)\,\sigma(b)).
\]
Although $g$ may move other letters, it preserves $I_j$ setwise,
so this conjugate fixes every letter outside $I_j$. Varying
$\sigma$ gives all transpositions in $I_j$.
\end{proof}

The extra hypothesis in \textup{(ii)} is essential. Take $f=w_2$
and insert identical double coverings on the two sheets, with
$C_1=C_2$. Label the old letters $1,2$ and the new ones $3,4$.
Exterior loops give $\langle(1\,2)\rangle$. Inside the ball
the two models have identical path lifting under their
identification. A meridian of an open branch disk thus acts by
$(1\,3)(2\,4)$, which generates the action from the ball.
Thickening the two regions along a collar free of branch values
gives a path connected overlap. By van Kampen's theorem the
full group is
\[
 \langle (1\,2),(1\,3)(2\,4)\rangle\ \subsetneq\ \sym_4 .
\]
The two generators are involutions and their product has order
four. Thus the group is dihedral of order eight. Although both
projections of the action from the ball are onto, the two
transpositions cannot be realized independently.

\subsection{Splitting the monodromy at fixed degree}\label{stab:split}

Any transitive subgroup of $\sym_D$ generated by transpositions
equals $\sym_D$. It therefore suffices to factor the permutations
of the generating meridians into transpositions while preserving
the product along each of the original loops.
In Figure~\ref{fig:split}, for example,
$(1\,2\,3)(4\,5)$ gives way to $(1\,2)$, $(2\,3)$ and $(4\,5)$
on separate meridians. Their product on the boundary circle is
unchanged.

Bobtcheva and Piergallini merge coherent monodromies by
contracting disk fibers whose full preimages are unions of
disks. In dimension three they also split edge labels of graphs
into transpositions~\cite[proof of Theorem~4]{BP},
\cite[Sections~1.4 and 6.2]{BP12}. Here we split the cycles
in transverse disks while fixing the entire boundary map of
each ambient ball. In particular, the old local degree of each
cycle survives on the tangential sphere.

Let $D$ be the degree of the covering and write $D^j$ for a
closed PL $j$-ball. By a \emph{simple branch neighborhood} we
mean a closed neighborhood of a branch value with PL coordinates
$D^2\times D^{n-2}$ whose full inverse image consists of $D-1$
pairwise disjoint PL balls. On one of them, the \emph{double
ball}, the map in PL coordinates is the product of the cone
on an orientation-preserving PL double covering of the circle
with $\id_{D^{n-2}}$. Each of the other $D-2$ balls,
called \emph{regular balls}, maps homeomorphically onto the
whole neighborhood. Its inverse is PL by affine inversion on
the simplices of a subdivision.

Both splitting and the subsequent prescription of fibers
change the map inside balls. A value just outside a ball
computes the local degree of either map on its boundary.

\Needspace{8\baselineskip}
\pdfbookmark[3]{Local degree on the boundary of a replacement ball}{map.exterior}%
\begin{lemma}[Local degree on the boundary]\label{boundarycomparison}
Let $F:M\to\Sp^n$ be a branched covering as in Theorem~\ref{main}
and $G:M\to\Sp^n$ a continuous map with finite fibers.
Let $U_a$ be finitely many pairwise disjoint closed PL $n$-balls
off $\Sigma$. Suppose that for each $a$ the sets
$G^{-1}(\Int U_a)$ and $F^{-1}(\Int U_a)$ coincide and that
$F=G$ outside their union. Then $i(x,G)=i(x,F)$ at every
$x\in F^{-1}(\partial U_a)$.
\end{lemma}

\begin{proof}
Fix such an $x$ and put $y=F(x)$. We have
$F^{-1}(y)=G^{-1}(y)$. Choose a coordinate ball $\Omega$
about $x$ whose closure contains no other point of this fiber
and whose images under both maps lie in one chart about $y$.
In this chart take a ball $D_y$ about $y$ missing
$F(\partial\Omega)\cup G(\partial\Omega)$ and all the other
target balls.

Since $y\in\partial U_a$, choose $y'\in D_y\setminus U_a$.
Its preimages are the same
for both maps, and the maps agree near each preimage. Thus the
sums in \eqref{degreefacts} at $y'$ agree. Constancy of degree
on $D_y$ gives
\[
 i(x,G)=\deg(G,\Omega,y')=\deg(F,\Omega,y')=i(x,F).
\]
\end{proof}

In the next two lemmas $M$ is connected, $f$ is as in
Theorem~\ref{main}, and $D=\deg f\ge2$. Use the triangulations
of Lemma~\ref{regular} off $C$ and $\Sigma$.

\Needspace{7\baselineskip}
\pdfbookmark[3]{Choosing finitely many meridians}{map.generate}%
\begin{lemma}[Meridian generators]\label{split:meridians}
The permutations of finitely many based meridians generate
the monodromy group of $f$. Their centers lie in the open
$(n-2)$-simplices of $B_f\setminus\Sigma$. At least one of
these permutations is nontrivial.
\end{lemma}

\begin{proof}
Choose based PL loops in $\Sp^n\setminus B_f$ whose permutations
generate the monodromy group. Put $Z=B_f\setminus\Sigma$.
We span the loops by disks missing $\Sigma$ and meeting $Z$
only in the interiors of its $(n-2)$-simplices.

Choose a regular value outside $\Sigma$ and all the chosen loops
as the point at infinity. This is possible since the regular values
form a nonempty open set and the finite union of the loops and
$\Sigma$ has empty interior. In the resulting PL chart $\RR^n$,
subdivide the loops and $\Sigma$ into finitely many linear simplices.
Cone each loop from a point outside the affine spans of all pairs
consisting of a loop edge and a simplex of $\Sigma$. These spans
have dimension at most $n-2$, so the resulting disks miss $\Sigma$.
Here a disk is a map of a closed two-ball and may have self-intersections.

Only finitely many simplices of $Z$ meet a compact neighborhood of
these disks disjoint from $\Sigma$. In this neighborhood take
a linear subdivision refining the given triangulation of $Z$,
so that its original $(n-3)$-skeleton remains a subcomplex.
Perturb the cone points slightly, keeping the boundary loops
fixed. For each boundary edge $e$ and each simplex of dimension
at most $n-3$, avoid their joint affine span. For a facet $\tau$
of dimension $n-2$, avoid the affine span of $\tau$ with either
endpoint of $e$, and also with $e$ whenever the latter span is
proper. These conditions exclude only finitely many proper affine
subspaces.

To see the effect on a triangle over $e$, suppose first that
the affine span of $e$ and $\tau$ is proper. The triangle meets
this span only along $e$, which misses $\tau$. The same argument
excludes intersections with lower-dimensional simplices. If
$e$ and $\tau$ span $\RR^n$ and the triangle meets $\tau$, their
affine hulls intersect and together span $\RR^n$. Their direction
spaces therefore sum to $\RR^n$. Since their dimensions are $2$
and $n-2$, the intersection is a single transverse point. Neither
edge from the cone point can meet $\tau$, by the exclusions at
the endpoints of $e$. Thus every intersection lies in the relative
interiors of a triangle and a facet, and there are finitely many.

In the parameter disk remove disjoint small disks about the
preimages of these intersections. Join their boundary circles to
the base point on the outer boundary by arcs disjoint except at
the base point. Cutting along the arcs and reading the boundary
expresses the original loop as a product of the small circles
transported along the arcs, with the appropriate orientations.
Their images are based meridians or their inverses. This argument
takes place in the parameter disk, so self-intersections of its
image cause no difficulty.

\emph{From a transverse intersection to a meridian.}
Each intersection lies in the relative interior of a facet of
the original triangulation of $Z$, since the disk misses its
$(n-3)$-skeleton. In linear coordinates about the intersection
the complement of the facet in a small product box retracts onto
a normal circle. By transversality the boundary of the small disk
projects to this circle with winding number $\pm1$.

To compare this meridian with one in PL link coordinates,
choose product boxes $U_1\subset V\subset U_2$ centered at
the intersection, with $U_1,U_2$ in linear coordinates and
$V$ in link coordinates. In each box the normal coordinates
vanish precisely on the local sheet of $Z$. Take the disk
small enough that its boundary maps into $U_1\setminus Z$.
With base point on this loop the inclusions give
\[
 \pi_1(U_1\setminus Z)\longrightarrow
 \pi_1(V\setminus Z)\longrightarrow
 \pi_1(U_2\setminus Z).
\]
All three groups are infinite cyclic. The composite is an isomorphism,
since the two linear boxes have concentric normal disks.
The integers representing the two homomorphisms thus have product
$\pm1$, so each is $\pm1$. Join the base point of the loop to a point
of a small link circle in $V\setminus Z$. Transport along this
path identifies the two generators up to sign. Orient the link
circle accordingly and append the joining path to the original
path from the outer base point. The two based loops then induce
the same permutation. By Lemma~\ref{regular} the monodromy
group is transitive on $D\ge2$ letters. Hence some meridian acts
nontrivially.
\end{proof}

\Needspace{8\baselineskip}
\pdfbookmark[3]{Cycles of a meridian and local degrees}{map.4936}%
\begin{lemma}[Cycles and local degrees]\label{split:cycles}
Let $y$ lie in an open $(n-2)$-simplex of $B_f\setminus\Sigma$.
The cycles of a meridian about $y$, including the fixed points,
correspond to the points of $f^{-1}(y)$. A cycle of length $k$
gives a point of local degree $k$. Over a common small product
neighborhood of $y$ the corresponding map is, in PL coordinates,
the product of the cone on a circle covering of degree $+k$
with the identity in the tangential directions.
\end{lemma}

\begin{proof}
Use as tangential coordinates $z$ the changes in the barycentric
weights of all but the first vertex of the simplex. Let $r$ be
the sum of the weights at link vertices. The first weight is
determined by the others.
Use the same coordinates on each lifted simplex, ordering its
vertices by their images. In a small neighborhood the face
weights are all positive, so the individual link weights are PL
cone coordinates. The links of the face and of each lift are
PL circles, since the simplices have codimension two in PL
manifolds. The non-degenerate simplicial map preserves $z$ and
the sum $r$ of the link weights. On each coface the map is
affine, so its action on the link weights is the cone on its
restriction to the link, independent of $z$.

Write $f^{-1}(y)=\{x_1,\ldots,x_s\}$.
Each $x_i$ lies in the relative interior of a unique lifted
$(n-2)$-simplex, since $f$ is simplicial and non-degenerate.
Choose pairwise disjoint open product neighborhoods $O_i$ of
the $x_i$ in these coordinates. The set
$f(M\setminus\bigcup_{i=1}^s O_i)$ is compact and misses $y$.
We may therefore choose a target box $P$ about $y$ disjoint
from this set. Shrink its bounds on $\|z\|_1$ and $r$ so that
in every source chart the same bounds describe a product
contained in $O_i$, with all normal directions included.
Since $f$ preserves $z$ and $r$, these products are precisely
the sets $O_i\cap f^{-1}(P)$ and together exhaust $f^{-1}(P)$.

For fixed $z$ and $r>0$ in $P$ the transverse circle misses
the branch values. Its full preimage consists of one circle in
each $O_i$. The restriction to each circle is a local
homeomorphism, since a local inverse also preserves $z$ and $r$.
By compactness it is a circle covering, say with $k_i$ sheets.
Counting the lifts of a single point of the target circle gives
\[
                         \sum_{i=1}^s k_i=D .
\]
Each lifted circle is connected, so a generator of the
fundamental group of the target circle acts on its $k_i$ sheets
by a single cycle. Transport to the base point conjugates the
product of these cycles, preserving their lengths.

\emph{The sign of the degree.}
For a cycle of length $k$ the corresponding circle covering
$c_k$ has $k$ sheets, so $|\deg c_k|=k$.
Orient the tangential coordinates in the target and pull this
orientation back to each lifted face. Orient the normal disks
so that the normal orientation followed by the tangential one
gives the ambient orientation on both sides. On the punctured
normal disk the map preserves the radial variable and acts by
the identity in the tangential coordinates. Since $f$ preserves
orientation there, $c_k$ preserves the induced boundary
orientation. Hence
\[
                  \deg c_k=+k .
\]
The cone on $c_k$ times the tangential identity has local degree
$k$ along the lifted face, as is seen by counting the $k$ ordinary
lifts of a nearby point off the face. Each cycle thus gives one
local ball. A fixed point gives $k=1$ and an ordinary sheet.
In particular a transposition gives one double ball and $D-2$
regular balls over a sufficiently small product neighborhood.
\end{proof}

A product extension of a modified disk map would change the map on
$D^2\times\partial D^{n-2}$. The join avoids this problem, since
\[
 \partial(D^2*\Sp^{n-3})=(\partial D^2)*\Sp^{n-3}.
\]
Agreement on the boundary circle now gives agreement on the
entire boundary of the $n$-ball.

\begin{lemma}\label{splitting}
Let $M$ be connected and let $f$ be a branched covering of degree
$D\ge2$ as in Theorem~\ref{main}. By changing $f$ over finitely
many disjoint PL balls in $\Sp^n\setminus\Sigma$ we obtain a
$D$-fold branched covering $F$ with monodromy group $\sym_D$,
a simple branch neighborhood off $\Sigma$ and $I(F)=I(f)$.
The covering over a neighborhood of $\Sigma$ is unchanged.
\end{lemma}

\begin{proof}
Choose the meridians of Lemma~\ref{split:meridians}. We keep
their access paths fixed and split each cycle in a transverse
disk. The join makes the replacement relative to the boundary.
The new transpositions then generate a transitive subgroup,
since their products generate the old group.

\emph{Keeping the access paths fixed.}
Use the coordinates of Lemma~\ref{split:cycles}. We can separate
repeated centers by a small translation in an open face, carrying
the transverse circle along in the product chart. Appending the
translation to the access path preserves the based permutation.
Choose disjoint product charts at the new centers. Shrink the
meridian circles and extend the access paths radially into these
charts. The circles and paths form a compact set missing all the
centers. Choose $\epsilon>0$ so small that the closed balls
\[
                        r+\|z\|_1\le\epsilon
\]
miss this set.

Extend each fixed path along the radius to $z=0$, $r=\epsilon$.
This segment meets its ball only at the endpoint and misses the
other balls. The annulus between the circles preserves the
based permutation. By properness we may take $\epsilon$ small
enough that the charts at the finitely many preimages contain
the full inverse image of each ball.

\Needspace{4\baselineskip}
\pdfbookmark[3]{Splitting a cycle while fixing the boundary}{map.extension}%
\emph{Splitting a cycle relative to the boundary.}
Write the target ball as $D^2*\Sp^{n-3}$, where $D^2$ is the
normal disk at $z=0$ and $\Sp^{n-3}$ is the tangential sphere at
$r=0$, $\|z\|_1=\epsilon$. To identify the join parameter, put
$\theta=\|z\|_1/\epsilon$. For $0<\theta<1$ the sphere coordinate
is $z/\theta$, while the point of the normal disk has the original
normal direction (when $r>0$) and radius $r/(1-\theta)$. Indeed,
\[
 \|z/\theta\|_1=\epsilon,\qquad
 0\le\frac{r}{1-\theta}\le\epsilon .
\]
At $\theta=0$ the sphere coordinate is immaterial. At $\theta=1$
we have $r=0$ and the disk coordinate is immaterial. Conversely,
weighting the disk and sphere coordinates by $1-\theta$ and
$\theta$ gives the original point. In the unnormalized link
coordinates this is the linear join on each pair of simplices of
the disk and sphere triangulations. Equality in
$r+\|z\|_1\le\epsilon$ gives the boundary $\Sp^1*\Sp^{n-3}$.
On the ball for a $k$-cycle, the old map is the join of the
cone on $c_k$ with the identity. Leave the map unchanged for
$k=1$. For each cycle of length $k\ge2$ choose a simple branched
covering $u_k$ of the disk. Choose their branch value sets
pairwise disjoint, even for cycles of the same length. Each
new meridian will then move just two sheets.
Replace the old map by
\begin{equation}\label{split:join}
       u_k*\id:D^2*\Sp^{n-3}\longrightarrow D^2*\Sp^{n-3},
       \qquad u_k|_{\partial D^2}=c_k .
\end{equation}
To obtain $u_k$, start with the covering $\pi_k$ of $\Sp^2$
in Lemma~\ref{spherecover}. Delete a small open disk about the
last branch value and its single lifted open disk. The remaining
disks give a simple $k$-fold PL branched covering with $k-1$
branch values.

Identify the oriented target circles and choose a lift of
the same starting vertex on each source circle. Lifting the
edges of a common subdivision matches the source circles
edge by edge. Both lifts close after $k$ turns and both
coverings have degree $+k$. The resulting PL identification
preserves orientation and intertwines the boundary maps.
Extend the identifications over the disks by coning. Finally
postcompose the disk maps with PL homeomorphisms fixed on
the boundary to separate all the branch values without
changing $c_k$ (Figure~\ref{fig:split}).

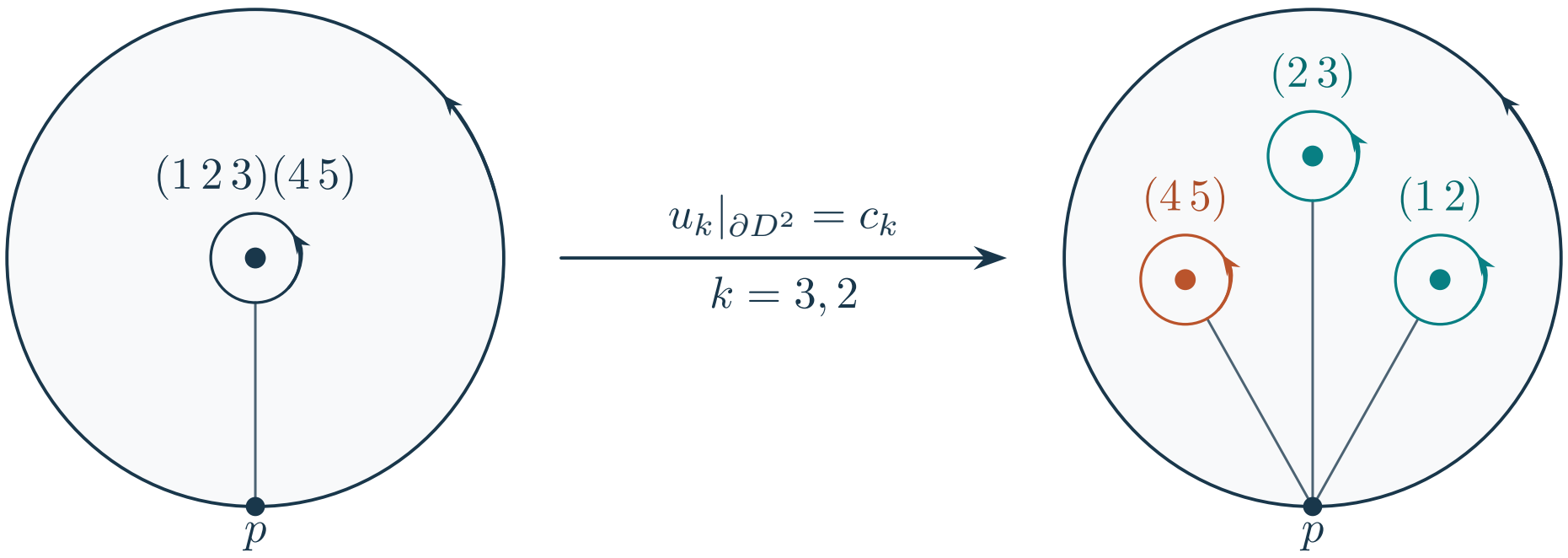
\begin{figure}[htbp]
\centering
\begin{tikzpicture}[x=1mm,y=1mm,line cap=round,line join=round,
 every node/.style={font=\small,inner sep=1.4pt,text=ink},
 circ/.style={draw=ink,line width=.72pt,fill=ink!3},
 tip/.style={-{Stealth[length=1.6mm,width=1.25mm]}},
 pathline/.style={draw=ink!78,line width=.56pt}]
 \foreach \x in {0,83}{
  \draw[circ] (\x,0) circle (19.5);
  \draw[draw=ink,line width=.76pt,tip] ($(\x,0)+(16:19.5)$) arc(16:41:19.5);
 }
 \coordinate (p) at (0,-19.5); \coordinate (q) at (83,-19.5);
 \coordinate (o) at (0,0); \coordinate (a) at (93,-1.7);
 \coordinate (b) at (83,8); \coordinate (c) at (73,-1.7);
 \draw[pathline] (p)--($(o)!3.5mm!(p)$);
 \foreach \pt in {a,b,c}{\draw[pathline] (q)--($(\pt)!3.5mm!(q)$);}
 \foreach \pt/\clr in {o/ink,a/sea,b/sea,c/clay}{
    \draw[\clr,line width=.62pt] (\pt) circle(3.5);
    \draw[draw=\clr,tip,line width=.67pt] ($(\pt)+(-42:3.5)$) arc(-42:34:3.5);
    \fill[\clr] (\pt) circle(.82);
 }
 \foreach \pt in {p,q}{\fill[ink] (\pt) circle(.75) node[below=2pt] {$p$};}
 \node[above=4mm] at (o) {$(1\,2\,3)(4\,5)$};
 \node[above=4mm,text=sea!85!black] at (a) {$(1\,2)$};
 \node[above=4mm,text=sea!85!black] at (b) {$(2\,3)$};
 \node[above=4mm,text=clay!93!black] at (c) {$(4\,5)$};
 \draw[draw=ink,line width=.72pt,-{Stealth[length=2.6mm,width=1.85mm]}]
     (24,0)--(59,0) node[midway,above=2.4pt] {$u_k|_{\partial D^2}=c_k$}
      node[midway,below=2.4pt] {$k=3,2$};
\end{tikzpicture}
\caption{The normal target disk before and after splitting.
In the right panel traverse the positive meridians based at $p$
in order from the rightmost branch value to the leftmost.
With the convention of Section~\ref{stab:section}, their product is
$(1\,2)(2\,3)(4\,5)=(1\,2\,3)(4\,5)$.
The boundary permutation is unchanged.}\label{fig:split}
\end{figure}

\Needspace{4\baselineskip}
\pdfbookmark[3]{The local degrees after replacement}{map.splitdegs}%
\emph{Local degrees in the interior.}
Off the tangential sphere, join coordinates identify the
new map topologically with $u_k$ times the identity on an open
$(n-2)$-ball. The old map has the same expression with the cone
on $c_k$ in place of $u_k$. The product of the coordinate signs
is constant on the connected interior. It is $+1$ at an ordinary
point of the old map, since both $f$ and its product model
preserve orientation there. Thus
\[
             i((w,z),F)=i(w,u_k)\,i(z,\id)=i(w,u_k).
\]
Thus the new interior local degrees are $+1$ at ordinary points
and $+2$ at the singular points of $u_k$ over simple branch values.

\emph{Local degrees on the boundary.}
The joins are PL and agree on the boundary. Each sends
interior to interior, since it preserves $\theta<1$ and takes
the open disk into itself. The source balls exhaust the
preimage of each target ball, so
Lemma~\ref{boundarycomparison} gives $i(x,F)=i(x,f)$ on
the boundary.

In particular, the old local degree $k$ is still attained on
the tangential sphere. For $k\ge2$ the new interior local
degrees are at most $2\le k$, and the balls with $k=1$ are
unchanged. It follows that $I(F)=I(f)$.

The fibers of $F$ are finite, and positivity of local degrees
gives openness. Compactness gives surjectivity. At the base
point, outside all the target balls, the fiber and the map
near it are unchanged. Hence $\deg F=\deg f$. The covering
near $\Sigma$ is unchanged as well.

\Needspace{4\baselineskip}
\pdfbookmark[3]{Why the new monodromy is the full symmetric group}{map.transpositions}%
\emph{Generation by transpositions.}
Label the common fiber at the base point by $1,\ldots,D$.
This puts $G_{\mathrm{old}}=\operatorname{im}\omega_f$ and
$G_{\mathrm{new}}=\operatorname{im}\omega_F$ in the same group
$\sym_D$ even though the two branch sets differ.

Let $\Gamma$ be the union of the final access paths, including
their radial extensions, and the equatorial boundary circles.
It misses the interiors of the modified balls and meets their
boundaries only at regular values of $f$. By the boundary degree
comparison and the description of the full preimages,
\[
 \Gamma\cap(B_f\cup B_F)=\varnothing,\qquad
 f^{-1}(\Gamma)=F^{-1}(\Gamma),\qquad
 f=F\ \text{on }f^{-1}(\Gamma).
\]
Thus the lifts of each chosen meridian $\gamma_j$ coincide.
In the normal disk punctured at the new branch values the
boundary circle is a product of based meridians. Transport
these along the same access path. Each acts by a transposition
$\tau_{j,\ell}$, since its branch value is simple for one
cycle and ordinary for every other cycle. In the order of
Section~\ref{stab:section} we obtain
\[
 \omega_f(\gamma_j)=\omega_F(\gamma_j)
                 =\tau_{j,1}\cdots\tau_{j,r_j}.
\]
By Lemma~\ref{split:meridians}, the $\omega_f(\gamma_j)$ generate
$G_{\mathrm{old}}$. Thus the subgroup $H$ generated by all the
$\tau_{j,\ell}$ satisfies
\[
 G_{\mathrm{old}}\ \subseteq\ H\ \subseteq\
 G_{\mathrm{new}}\ \subseteq\ \sym_D .
\]
In particular $H$ is transitive because $G_{\mathrm{old}}$ is.

Form the graph whose vertices are the letters and whose edges are
the new transpositions. Its components are precisely the orbits
of $H$, so the graph is connected. Along any simple
path $a_0,\ldots,a_l$, successive conjugations give
\[
  (a_{j-1}\,a_j)(a_0\,a_{j-1})(a_{j-1}\,a_j)
       =(a_0\,a_j)\qquad(2\le j\le l).
\]
Starting with the first edge we obtain the transposition of the
endpoints. Thus $H$ contains every transposition, and
$H=G_{\mathrm{new}}=\sym_D$.

\emph{A simple branch neighborhood.}
Some chosen meridian acts nontrivially, so at least one cycle
has length $k\ge2$. Choose one of its $k-1$ new branch values
inside the normal disk. No other cycle has this branch value.
The product description of \eqref{split:join} gives a single
branch disk locally. Each point of that disk has one preimage
of local degree two and $D-2$ ordinary preimages.

To obtain PL coordinates, apply Lemma~\ref{regular} to $F$.
The replacements are PL on $M\setminus A$, agree with the old
map on their boundaries and leave a neighborhood of $\Sigma$
unchanged. Choose a point of this disk in the relative interior
of an $(n-2)$-simplex of $B_F$, away from all other disks.
Lemma~\ref{split:cycles} gives a common closed product neighborhood
with one double ball and $D-2$ regular balls over it.
\end{proof}

\subsection{Prescribing the fibers at fixed degree}
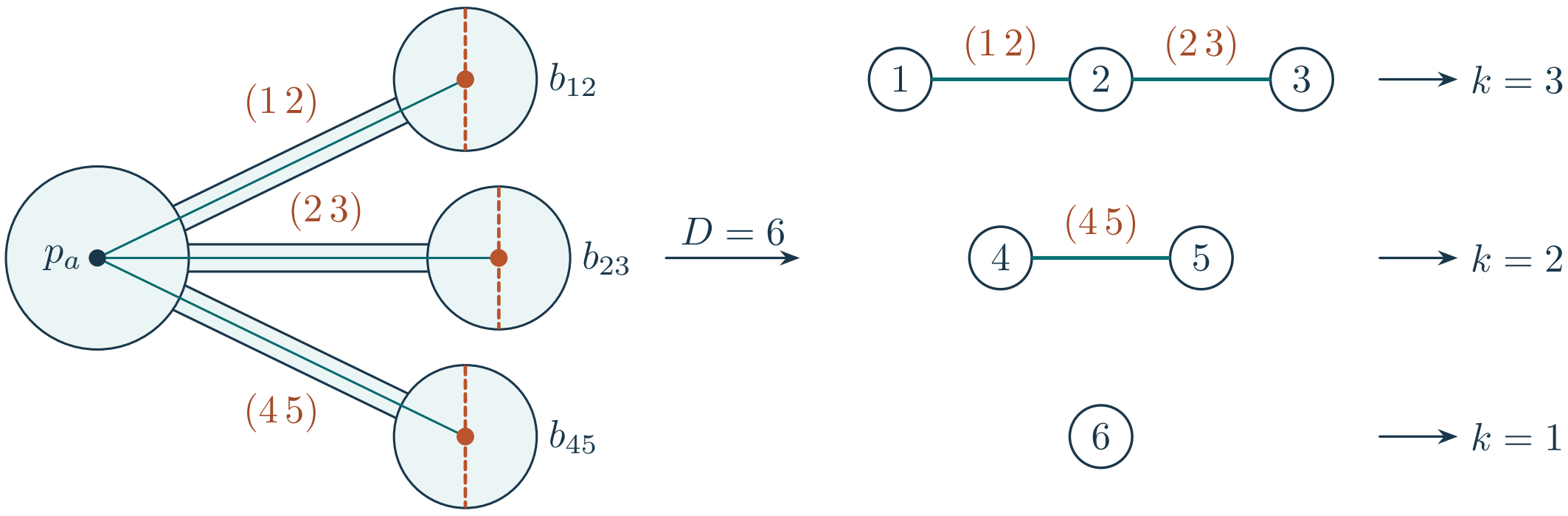
\begin{figure}[htbp]
\centering
\small
\begin{tikzpicture}[
  x=1mm,y=1mm,line cap=round,line join=round,
  every node/.style={font=\small,text=ink,inner sep=1.1pt},
  ball/.style={draw=ink,fill=sea!8,line width=.58pt},
  centerline/.style={draw=sea!84!black,line width=.57pt},
  ramification/.style={draw=clay,line width=.9pt,dash pattern=on 2pt off 1.45pt},
  sheet/.style={circle,draw=ink,fill=white,line width=.65pt,
                minimum size=5.6mm,inner sep=0pt},
  tree/.style={draw=sea!88!black,line width=.95pt},
  toward/.style={draw=ink,line width=.62pt,-{Stealth[length=1.8mm,width=1.35mm]}}]
  \coordinate (P) at (0,0);
  \coordinate (T12) at (33,16);
  \coordinate (T23) at (36,0);
  \coordinate (T45) at (33,-16);
  \foreach \pair in {12,23,45}{
    \draw[draw=ink,line width=2.65mm] (P)--(T\pair);
    \draw[draw=sea!8,line width=2.23mm] (P)--(T\pair);
  }
  \draw[ball] (P) circle (8.2);
  \foreach \pair in {12,23,45}{
    \draw[ball] (T\pair) circle (6.4);
    \draw[centerline] (P)--(T\pair);
    \draw[ramification] ($(T\pair)+(0,6.25)$)--($(T\pair)+(0,-6.25)$);
    \fill[clay] (T\pair) circle (.79);
    \node[right=7mm] at (T\pair) {$b_{\pair}$};
  }
  \fill[ink] (P) circle (.77);
  \node[left=2.5pt] at (P) {$p_a$};
  \node[above=3.65mm,text=clay!88!black] at (16.5,8) {$(1\,2)$};
  \node[above=1.95mm,text=clay!88!black] at (20.5,0) {$(2\,3)$};
  \node[below=3.65mm,text=clay!88!black] at (16.5,-8) {$(4\,5)$};
  \draw[toward] (51,0)--(63,0) node[midway,above=2pt] {$D=6$};
  \foreach \x/\y/\num in {72/16/1,90/16/2,108/16/3,81/0/4,99/0/5,90/-16/6}{
    \node[sheet] (N\num) at (\x,\y) {$\num$};
  }
  \foreach \i/\j in {1/2,2/3,4/5}{
    \draw[tree] (N\i)--(N\j) node[midway,above=2pt,text=clay!88!black] {$(\i\,\j)$};
  }
  \foreach \y/\val in {16/3,0/2,-16/1}{
    \draw[toward] (115,\y)--(122,\y) node[right=1.85pt] {$k=\val$};
  }
\end{tikzpicture}
\caption{Realizing $(3,2,1)$ in degree six. On the left the
dashed lines indicate the branch disks in the three terminal
balls. On the right the edges of the reduced forest record the
transpositions of the six sheets over $p_a$. Coning gives one
point of local degree $k$ for each tree on $k$ vertices.}\label{fig:forest}
\end{figure}

We realize each tree on $k$ sheets by a ball whose boundary map
has degree $k$. Coning that map gives a single point of local degree
$k$. For example, the partition $(3,2,1)$ comes from a path
on three vertices, one edge and an isolated vertex
(Figure~\ref{fig:forest}).

\begin{lemma}\label{forest}
Let $F$ be a $D$-fold branched covering as in Theorem~\ref{main}
with monodromy group $\sym_D$ and a simple branch neighborhood
disjoint from $\Sigma$.
Given distinct regular values $p_1,\ldots,p_r$ and partitions
$\lambda_1,\ldots,\lambda_r$ of $D$, we can modify $F$ over
disjoint PL balls off $\Sigma$. The resulting covering $G$ has
the same $A$, $\Sigma$ and monodromy group as $F$. It satisfies
$\lambda_G(p_a)=\lambda_a$ for each $a$ and
\[
 I(G)=\max\bigl(\{I(F)\}\cup\{\lambda_{a,j}:a,j\}\bigr).
\]
\end{lemma}

Fix $F,p_a,\lambda_a$ as in Lemma~\ref{forest}. Put
$R=\Sp^n\setminus B_F$. Each component of $M$ has open and
closed image, so it meets every regular fiber. Transitivity
forces $M$ to be connected, since a lifted loop stays in one
component. Thus $R$ is path connected by Lemma~\ref{regular},
and it misses $\Sigma=F(A)$ since $A\subset S_F$.

Choose a base point in $R$ distinct from the $p_a$ and finitely
many loops there whose permutations generate $\sym_D$. By PL
approximation and a small perturbation in $R$ we may take the
loops to be polygonal and disjoint from the $p_a$. We keep
these loops fixed and make all changes away from their images.

For each $a$ label $F^{-1}(p_a)$ by $1,\ldots,D$.
Partition the labels into sets of sizes $\lambda_{a,j}$ and
join the labels in each set by a tree, for instance a path.
The resulting forest $\mathcal T_a$ may have isolated vertices.
For $\lambda_a=(1^D)$ there are no edges and we leave $F$
unchanged near $p_a$.

\Needspace{7\baselineskip}
\pdfbookmark[3]{Realizing the edges by disjoint arcs}{map.arcs}%
\begin{lemma}[Arcs realizing transpositions]\label{forest:arcs}
Each edge $e=\{i,j\}$ of $\mathcal T_a$ can be represented by
a PL arc from $p_a$ to a distinct point $b_{a,e}$ of the open
branch disk in the simple branch neighborhood. Its interior
lies in $R$, and a meridian transported back along the arc acts
by $(i\,j)$. The arcs meet only at common initial points
and miss the fixed loops and all other marked points.

They may all be chosen polygonal in a single PL chart
$\Sp^n\setminus\{\infty\}\cong\RR^n$ containing the simple branch
neighborhood, the marked points and the fixed loops. At each
$p_a$ they start along distinct straight rays. Each arc ends along a radius
in a transverse disk. The change from the product coordinates
to the common chart is affine near each interior point of this
terminal segment.
\end{lemma}

\begin{proof}
Changing the access path conjugates the transposition.
General position lets us realize all the required path classes
simultaneously with the end segments fixed.

Use a PL chart $\Sp^n\setminus\{\infty\}\cong\RR^n$, choosing
$\infty$ outside the simple branch neighborhood, the marked points
and the fixed generating loops. Paths and loops in $R$ with ends
in this chart may be taken to miss $\infty$ by a small homotopy
in $R$ relative to their ends.

At each $p_a$ choose distinct short initial rays, one for each
edge of $\mathcal T_a$. End each arc at $b_{a,e}$ along a radius
of a transverse disk in the product chart. Choose the initial
and terminal segments to miss the fixed loops and to be disjoint
except at common initial points.

We can choose the centers $b_{a,e}$ and the transverse directions
so that the change of coordinates to $\RR^n$ is affine near
each point of the open terminal segment. In a compact product
box the transition map is affine on the simplices of a finite
subdivision. Choose the outer endpoints of the radii off the
finitely many hyperplanes spanned by the facets of these
simplices, with distinct projections onto the branch disk.
Each radius then meets the lower skeleton only finitely often.
Shorten the radii accordingly.

Join the two free ends by a path in $R$. A meridian about
$b_{a,e}$ transported back to $p_a$ acts by some transposition,
say $(u\,v)$. We can insert a loop at the free end of the
initial ray. Transporting this loop back along the ray gives a
permutation that conjugates $(u\,v)$. Since the monodromy
group is $\sym_D$ and all transpositions are conjugate, we
can arrange that the conjugate is
$(i\,j)$. We now keep the relative homotopy class of this
middle path fixed.

Choose polygonal representatives in $R\setminus\{\infty\}$
and a compact neighborhood of their union there. Subdivide so
that each middle edge has a free endpoint. Move the free
vertices in small balls, fixing the initial and terminal
segments. By compactness sufficiently small displacements keep
the straight homotopies in the chosen neighborhood. Since
$1+1<n$, general position separates the interiors of the middle
paths from one another, the fixed segments, the generating loops
and the marked points, including those with partition $(1^D)$.
The same inequality separates nonadjacent edges of each path.
Adjacent edges can be chosen to meet only at their common
endpoint. Thus the arcs are embedded, meet only at common
initial points and give the prescribed transpositions.
\end{proof}

Thickening the arcs gives a star in the target. In its preimage
each arm joins exactly the two central sheets exchanged by its
transposition. The other sheets over the arm give leaves. Removing
these leaves recovers the prescribed forest after suppressing
the intervening bivalent vertices.

\Needspace{9\baselineskip}
\pdfbookmark[3]{Balls over a thickened star}{map.baseball}%
\begin{lemma}[Balls over a star]\label{forest:balls}
For the $p_a$ with $\lambda_a\ne(1^D)$ there are pairwise
disjoint closed PL $n$-balls $U_a$ about $p_a$ missing $\Sigma$,
the fixed loops and the other marked points. The components
of $F^{-1}(U_a)$ are PL balls, one for each tree of $\mathcal T_a$.
For each such ball $V$ we have
$F^{-1}(\partial U_a)\cap V=\partial V$.
For each such $a$ there is a regular value on $\partial U_a$
that lifts to exactly $k$ points on $\partial V$ for every
component $V$ whose tree has $k$ vertices. All local degrees
over the $U_a$ are at most two. Some point over their complement
has local degree two.
\end{lemma}

\begin{proof}
In the chart of Lemma~\ref{forest:arcs} thicken the vertices
of each star to balls and the edges to tubes. We show that
each component of the preimage is a tree of balls.

For each nontrivial partition take a small closed polyhedral
ball about $p_a$ and one at each bend, each in an evenly
covered neighborhood in $R$. We may use cubes in general
position, so each incident segment crosses the relative
interior of a facet transversely.

At each $b_{a,e}$ take the product of a small convex polygon
in the transverse disk with a small tangential PL ball, both
centered at the corresponding coordinates of $b_{a,e}$. Choose
the polygon so that the terminal radius crosses an open edge.
Near the crossing the change to the common chart is affine by
the choice of the terminal segment. Thus the terminal facet
is flat in that chart near the crossing. Take all the balls
pairwise disjoint, each meeting only the incident segments.

Between consecutive balls thicken the remaining straight segment
to a narrow PL tube. More explicitly, translate a small transverse
$(n-1)$-simplex parallel to the segment and cut the resulting
cylinder by the two transverse facet planes. For a sufficiently
small simplex the cuts are disjoint, and the resulting polytope
is combinatorially a prism, hence PL homeomorphic to
$[0,1]\times D^{n-1}$ with its two end disks. Choose each disk
inside a slightly larger coordinate disk in its facet. At a
terminal facet take the larger disk inside the affine patch
just described. All the larger disks can be chosen pairwise
disjoint in $R$. The truncated segments are disjoint compact sets,
so we may take the tubes disjoint in $R$, meeting the balls
only in the prescribed disks. All the pieces miss $\Sigma$, the
fixed loops and the marked points with trivial partition.

Denote the resulting union by $U_a$. Only the terminal balls
meet the branch set, with local degrees one and two. Take
them small enough to leave a point of the branch disk outside
all the $U_a$. Suppressing the bivalent vertices at bends in
the incidence graph of $U_a$ leaves a star centered at the
ball about $p_a$.

\emph{Gluing along a tree.}
We recall why a finite tree of PL balls joined by tubes along
disjoint small boundary coordinate disks is a PL ball. Take each
attaching disk to be a simplex in a larger coordinate disk.
Identify the ball with a standard simplex by a PL homeomorphism.
Choose a point inside the attaching disk near which this map
is affine into the relative interior of a facet. Shrink the disk
homothetically about this point into that linear patch. Inside a
larger coordinate simplex the homothety extends to a PL
homeomorphism fixed on the outer boundary by triangulating the two
shells with the same radial subdivision, as in the proof of
Lemma~\ref{insert}. The closed complement of the smaller simplex
in the facet is a collar of the facet boundary. The closed
complement of the attaching disk in the boundary is therefore a PL
ball. Gluing two balls along such disks is equivalent to gluing two
half-balls along their flat bases, extending the boundary
identifications by coning.

Attach a leaf and its tube to the adjacent ball. Since the
larger coordinate disks are disjoint, the other disks miss the
seam and remain boundary coordinate disks. Contracting leaf
edges successively proves the assertion. In particular, $U_a$
is a PL ball.

\Needspace{4\baselineskip}
\pdfbookmark[3]{Recovering the forest in the source}{map.liftforest}%
\emph{The forest in the source.}
Only the terminal ball of an arm meets the branch set.
The central ball, each ball at a bend and each tube lift to
$D$ disjoint copies, since they are contractible and lie in $R$.
The inverse branches are PL, as is seen by inverting the affine
maps on a subdivision. Each attaching disk lifts together with
its larger coordinate disk. Each lift of a ball at a bend has
exactly two incident tubes. Suppress these bivalent vertices in
both graphs, counting each resulting chain as one tube.

Consider the terminal ball for $e=\{i,j\}$. On its double
ball the attaching disk has two disjoint lifts. The
transposition $(i\,j)$ tells us exactly where their tubes
lead, namely to the central balls labeled $i$ and $j$. Each
of the $D-2$ regular balls attaches by just one tube. Thus an
arm of the star gives a two-edge path from $i$ to $j$ and
$D-2$ leaves. Delete these leaves and suppress the middle
vertex of the path. Doing this for every arm recovers
$\mathcal T_a$ (Figure~\ref{fig:forest}).

For example, in Figure~\ref{fig:forest} we have $D=6$ and each
of the three terminal balls lifts to one double ball and four
regular balls. Suppressing only the vertices at bends, we have
\[
  6+3(1+4)=21\ \text{balls},\qquad 3\cdot6=18\ \text{tubes}.
\]
After deleting the twelve regular leaves we have nine vertices
and six edges. Suppressing the three bivalent vertices gives the six
central vertices and three edges shown on the right. The three
components contain $3$, $2$ and $1$ central vertices, respectively.

In general, deleting a leaf and suppressing a bivalent
vertex preserve the components and their numbers of cycles.
Each component contains a central ball, and the reduced graph
$\mathcal T_a$ has no cycles. The original incidence graph in
each component is therefore a tree. By the gluing argument
above, every component $V$ of $F^{-1}(U_a)$ is a PL ball.

\emph{The boundary fibers.}
Let $\mathcal V_a$ be the set of these components.
For each block the preimage of its boundary is the boundary
of the lifted blocks, by the product model at the terminal
balls and the trivial coverings elsewhere. We glue along every
lift of each attaching disk. In the larger coordinate disks
the gluing is the same on each sheet. The relative interior
of the attaching disk becomes interior in both source and target,
and its rim stays on the boundary. Thus
\[
 F^{-1}(\partial U_a)\cap V=\partial V,\qquad
 F^{-1}(\Int U_a)\cap V=\Int V
 \quad (V\in\mathcal V_a).
\]
A point on the boundary of the central ball away from the
attaching disks has one lift on each central ball in $V$.
If the corresponding tree of $\mathcal T_a$ has $k$ vertices,
this gives $k$ regular preimages in $\partial V$. For an isolated vertex we have $k=1$.
\end{proof}

\Needspace{4\baselineskip}
\pdfbookmark[3]{Replacing the interior by a cone}{map.conechange}%
\begin{proof}[Proof of Lemma~\ref{forest}]
For each nontrivial partition take $U_a$ and the family
$\mathcal V_a$ of balls above it from Lemma~\ref{forest:balls}.
We leave the map unchanged near the other marked points.
To merge the $k$ central lifts in a component $V\in\mathcal V_a$
into one point of local degree $k$, write $U_a$ as the PL cone on $\partial U_a$ with
vertex $p_a$. Likewise, write $V$ as the PL cone on $\partial V$.
Both identifications fix the boundary pointwise.
Indeed, map the ball to the
standard ball, move the chosen interior point to the center
and extend the boundary identification radially.

In the following formula $t$ is the radius, with $t=0$ at the
vertex and $t=1$ on the boundary. This reverses the convention
in \eqref{join}. Replace $F|_V$ by the map
\[
             [x,t]\longmapsto [F(x),t],
             \qquad x\in\partial V,\quad 0\le t\le1.
\]
Retain $F$ off the union of the modified source balls. The
resulting map $G$ is continuous with finite fibers and is PL on
$M\setminus A$. The formula preserves the radius and agrees
with $F$ at $t=1$. Since the target balls are pairwise disjoint
and all their preimages have been accounted for, we have
\[
 \begin{aligned}
 G^{-1}(\partial U_a)\cap V&=F^{-1}(\partial U_a)\cap V
      =\partial V,\qquad G|_{\partial V}=F|_{\partial V}
      &&(V\in\mathcal V_a),\\
 G^{-1}(\Int U_a)&=F^{-1}(\Int U_a)
      =\bigsqcup_{V\in\mathcal V_a}\Int V .
 \end{aligned}
\]

Lemma~\ref{boundarycomparison} gives $i(x,G)=i(x,F)$ on each
$\partial V$. We carry these local degrees down the radii
and add them at the cone point.

\emph{Open radii.}
Fix $x\in\partial V$ and put $y=F(x)$. Choose an isolating
coordinate ball $\Omega$ about $x$ whose closure misses the
other source balls and maps into a single chart about $y$.
Take a ball $D_y$ in that chart about $y$ missing
$G(\partial\Omega)$.
Put $Z_y=\partial V\cap F^{-1}(y)$. For $0<t<1$ we have
\[
              G^{-1}([y,t])\cap V=\{[z,t]:z\in Z_y\}.
\]
The set $Z_y$ is finite and $[z,t]\to z$ as $t\to1$. For $t$
sufficiently close to one, $[y,t]\in D_y$ and $[x,t]\in\Omega$,
while $[z,t]\notin\overline\Omega$ for all $z\ne x$ in $Z_y$.
Every other lift belongs to another component of $G^{-1}(U_a)$,
disjoint from $\overline\Omega$. Hence
\[
 i([x,t],G)=\deg(G,\Omega,[y,t])=\deg(G,\Omega,y)=i(x,G).
\]
The product formula extends this equality along the open radius.

\emph{Cone points.} Let $v$ be the vertex of $V$ and take a new
isolating ball $\Omega_v$ with closure in $\Int V$. Choose the
boundary value $y$ with $k$ regular lifts in $\partial V$ from Lemma~\ref{forest:balls}.
As $t\to0$ all $k$ lifts of $[y,t]$ in $V$ enter $\Omega_v$,
each with local degree one by the open-radius calculation. Thus
for sufficiently small $t>0$,
\[
 i(v,G)=\deg(G,\Omega_v,[y,t])=\sum_{z\in Z_y}i([z,t],G)=k .
\]

Positivity of the local degrees and \eqref{degreefacts} imply
that $G$ is open. Its image is closed by compactness, hence
$G$ is onto. The base point lies outside all the $U_a$, and
$G(V)\subset U_a$ for every $V\in\mathcal V_a$. Thus $F$ and
$G$ have the same $D$ regular preimages of the base point and
agree near them. In particular $\deg G=D$.

Each tree gives one point over $p_a$ of local degree equal to
its number of vertices. Thus $\lambda_G(p_a)=\lambda_a$.
By Lemma~\ref{forest:balls}, $F$ attains $I(F)$ outside the
modified balls, whether $I(F)=2$ or $I(F)>2$. Only the cone
points can have larger local degree. This gives the formula for
$I(G)$.

The fixed generating loops miss the balls, so their lifts are
unchanged and the monodromy group remains $\sym_D$. The balls
form a finite family disjoint from $\Sigma$, so the covering
is unchanged over a neighborhood of $\Sigma$.
\end{proof}

\subsection{Completion of the proof and examples}
Lemma~\ref{forest} needs full symmetric monodromy and one
simple branch neighborhood. The two cases below differ only
in how we obtain them.

\begin{proof}[Proof of Theorem~\ref{profiles}]
Suppose first that $D>d_0$. Insert $w_2$ on one sheet over a
ball of regular values off $\Sigma$ and repeat, making $D-d_0$
insertions in all (Lemma~\ref{insert}). Denote the resulting
covering by $F$. Each insertion preserves the map near the old
singular set, and every new singular point has local degree
two. Thus $I(F)=\max\{I(f_0),2\}$.

Consider the last insertion. Just before it, the covering has
degree $D-1$ and its monodromy group $G$ acts transitively on
the first $D-1$ letters by Lemma~\ref{regular}. Label the new
sheet $D$. Since we insert a single model, Lemma~\ref{insert}\textup{(ii)}
shows that the monodromy group of $F$ contains both $G$, acting
trivially on $D$, and a transposition $(a\,D)$. For each
$j<D$ choose $\sigma\in G$ with $\sigma(a)=j$. Then
\[
 \sigma\,(a\,D)\,\sigma^{-1}=(j\,D),\qquad
 \langle(j\,D):1\le j<D\rangle=\sym_D .
\]
Inside the last insertion ball choose a point of the new
branch disk in the relative interior of an $(n-2)$-simplex
of $B_F$ in the triangulation of Lemma~\ref{regular}.
By Lemmas~\ref{spherecover} and~\ref{insert} the fiber has one
point of local degree two and $D-2$ ordinary points. By
Lemma~\ref{split:cycles} this gives a simple branch neighborhood
off $\Sigma$, also for $D=2$.

Now suppose that $D=d_0\ge2$. We have $I(f_0)\ge2$. Otherwise
the criterion following \eqref{degreefacts} would make $f_0$ a
local homeomorphism and hence, by compactness, an ordinary
covering. Connectedness of $M$ and simple connectivity of
$\Sp^n$ would force $d_0=1$. Apply Lemma~\ref{splitting} to
$f_0$. It gives a covering $F$ with the same degree and
$I(F)=I(f_0)$, leaving the covering over a neighborhood of
$\Sigma$ unchanged.

In both cases $F$ has monodromy group $\sym_D$, a simple branch
neighborhood off $\Sigma$ and $I(F)=\max\{I(f_0),2\}$.

The prescribed points $y_a$ may be branch values of $F$.
Choose distinct regular values $p_a$ off $\Sigma$ and apply
Lemma~\ref{forest} there. This gives the desired partitions
at the $p_a$ and the maximum local degree in \eqref{maxindex}.

To move the $p_a$ to the $y_a$ in order, first move to an
auxiliary tuple disjoint from both tuples. The complement of
$\Sigma$ remains path connected after
deleting finitely many points, by polygonal perturbation.
Move one point at a time along a polygonal path missing the
others, using the construction of Lemma~\ref{four} on each short
segment. We obtain an orientation-preserving PL homeomorphism
compactly supported in $\Sp^n\setminus\Sigma$. Postcomposition
gives a covering $g$ with $\lambda_g(y_a)=\lambda_a$.
It preserves all local degrees and the monodromy group $\sym_D$.

When $D=d_0$, choose an open neighborhood $U$ of $\Sigma$
disjoint from the modified balls in the base and from the
support of the final homeomorphism. Then $g^{-1}(U)=f_0^{-1}(U)$
and $g=f_0$ on this set.

If $D>d_0$ and $\Sigma\ne\varnothing$, only the insertions
change the covering over $\Sigma$. By \eqref{stab:sigma} each
adds one ordinary sheet, giving $D-d_0$ additional sheets in
all. In every case we retain the given triangulation of
$\Sigma$ and the map on $A$.
\end{proof}

For example, starting with $\id_{\Sp^n}$ we obtain fibers of
types $(3),(2,1)$ in degree three and $(4),(3,1)$ in degree
four. The latter pair also has a direct construction. Assign
the permutations $(1\,2\,3)$, $(3\,4)$ and
$(1\,2\,3\,4)^{-1}$ to based meridians about three punctures
of $\Sp^2$. Their product in this order
is the identity, and conjugating $(3\,4)$ by powers of $(1\,2\,3)$
shows that they generate $\sym_4$. Total ramification $2+1+3=6$ gives
Euler characteristic $8-6=2$. The join in Lemma~\ref{spherecover}
gives the example.

\emph{A distinguished part of size four in dimension four.}
Let $M$ be a closed connected oriented topological four-manifold and
fix $q_*\in\Sp^4$. Take the fourfold covering of Lemma~\ref{core} with
the added point mapping to $q_*$. Fix $D\ge4$ and follow the proof of
Theorem~\ref{profiles}. Each of the $D-4$ insertions adds
one ordinary point over $q_*$ by \eqref{stab:sigma}. All later
modifications preserve this fiber. Thus for every
finite set of distinct $y_a\ne q_*$ and all partitions $\lambda_a$
of $D$ we obtain a covering with monodromy group $\sym_D$ satisfying
\begin{equation}\label{fourfiber}
 \lambda_g(q_*)=(4,1^{D-4}),\quad \lambda_g(y_a)=\lambda_a,\quad
 I(g)=\max\bigl(\{4\}\cup\{\lambda_{a,j}:a,j\}\bigr).
\end{equation}
Thus $D\ge4$, with $I(g)=4$ if all parts are at most four,
in particular for $D=4$.

In degree four no splitting is needed. Since $M$ is closed,
$T_0$ in Lemma~\ref{core} is a PL ball and $q_0:W_0\to T_0$ is
a simple fourfold PL branched covering~\cite[Theorems~1.2(a)
and 1.4]{PZ}. Removing $q_0^{-1}(B_{q_0})$ from $\Int W_0$
preserves connectedness by codimension two. The monodromy is
therefore transitive. Since $\Int T_0$ is simply connected, the
disk argument of Lemma~\ref{split:meridians} gives generators that
are transpositions. They generate $\sym_4$ also globally, as
no other piece maps over $\Int T_0$. A meridian with nontrivial
monodromy away from double points gives a simple branch
neighborhood in link coordinates.

\Needspace{4\baselineskip}
\pdfbookmark[3]{Simultaneous replacements over one ball}{map.single}%
\begin{shortremark}[Simultaneous replacements over one ball]
How much must the degree increase if we use only insertions?
Start with a covering of degree $d_0$ and a small closed PL ball
$U$ with PL ball complement $\Sp^n\setminus\Int U$ and an evenly
covered open neighborhood disjoint from $\Sigma$. Prescribe
partitions of $D$ at distinct $y_1,\ldots,y_r\in\Int U$.
Allow preliminary stabilizations off $U\cup\Sigma$, followed
by one application of Lemma~\ref{insert} on distinct sheets
over $U$. We minimize the increase over $U$ in this construction.

Let $r_{a,m}$ count the parts of size $m$ at $y_a$ and put
$c_m=\max_a r_{a,m}$ for $m\ge3$, with empty maxima zero.
When the construction is possible, the least number $s$ of
models and the number $c_2$ of twofold models for the least
increase in degree over $U$ are given by
\begin{equation}\label{budget}
 s=\max\left\{\sum_{m\ge3}c_m,\ \max_a\sum_{m\ge2}r_{a,m}\right\},
 \qquad c_2=s-\sum_{m\ge3}c_m .
\end{equation}
Thus $c_2$ counts the models still needed after the larger ones
have been assigned.
Only $w_m$ supplies a part $m\ge3$, and each model supplies at most
one nontrivial part per fiber. At $y_a$ assign the parts of size
$m\ge3$ to distinct copies of $w_m$. There remain
\[
       s-\sum_{m\ge3}r_{a,m}\ \ge\ r_{a,2}
\]
unused models at this value, so each part of size two can be
assigned to a different one. At $y_a$ require all remaining
models to be ordinary. For each model choose a further marked
value, distinct from all the others, simple for that model and
ordinary for the others. In each model separately
choose distinct sample points in $\Int U$, one for each mark, with
the required fiber type. A PL homeomorphism fixed near $\partial U$
moves this ordered tuple to the marked positions. If $s=0$ no
replacement over $U$ is needed.

The necessary and sufficient condition is
\[
           D-\sum_{m\ge2}(m-1)c_m\ge\max\{d_0,s\}.
\]
Indeed, by \eqref{budget} the increase in degree over $U$ is
\[
 L=\sum_{m\ge2}(m-1)c_m=s+\sum_{m\ge3}(m-2)c_m .
\]
Suppose first that $D-L\ge\max\{d_0,s\}$. Insert $w_2$ successively
$D-L-d_0$ times over small balls of regular values disjoint from
$U$ and $\Sigma$. Each insertion adds a trivial sheet over a
neighborhood of $U$ by Lemma~\ref{insert}. Thus $U$ still has
an evenly covered neighborhood, now with $D-L$ sheets. Choose
$s$ of them for the replacements just described. The resulting
degree is $D$, and at each $y_a$ the prescribed nontrivial parts
determine the number of remaining parts of size one.

Conversely, suppose we use $c'_m$ models of degree $m$ over $U$,
and put $s'=\sum_{m\ge2}c'_m$. The parts of size $m\ge3$ require
$c'_m\ge c_m$. Since a model supplies at most one nontrivial part
at each $y_a$, we also have $s'\ge\sum_{m\ge2}r_{a,m}$ for every
$a$. Together these bounds give $s'\ge s$ and
\[
 L'=\sum_{m\ge2}(m-1)c'_m
    =s'+\sum_{m\ge3}(m-2)c'_m\ge L .
\]
Immediately before these replacements the degree is $D-L'$.
It is at least $d_0$ and must provide $s'$ distinct sheets. Hence
\[
 D-L\ge D-L'\ge\max\{d_0,s'\}\ge\max\{d_0,s\}.
\]
Equality $L'=L$ forces $s'=s$ and $c'_m=c_m$ for all $m\ge3$,
and consequently $c'_2=c_2$.

For example, let $M$ be connected, take $d_0=D=3$ and prescribe
$(3)$ at a point of $\Int U$. The construction just described
requires $w_3$, so $L=2$ and $D-L=1<d_0$. At fixed degree we can
apply Lemma~\ref{splitting} and then use Lemma~\ref{forest} to
join the three existing sheets in a tree over a regular value
outside $\Sigma$. Moving this value to the prescribed point off
$\Sigma$, as in the proof of Theorem~\ref{profiles}, gives
$(3)$ without increasing the degree.
\end{shortremark}

\Needspace{10\baselineskip}
\subsection{Simultaneous realization on products}\label{sec:simul}
Each prescribed part $k$ forces $I(g)\ge k$. In each case
below, the least possible $I(g)$ is the maximum of the lower
bound over $\Sigma$ and all prescribed parts. We attain this
minimum while retaining equality in \eqref{product:lower}.

\begin{corollary}\label{simultaneous}
Let $X,N,a$ be as in Theorem~\ref{product}, with $d\ge1$, and
let $\Sigma$ be the simplex of the product construction. For
each degree $D$ specified below choose distinct points
$y_1,\ldots,y_r\in\Sp^n\setminus\Sigma$ and partitions
$\lambda_1,\ldots,\lambda_r$ of $D$. There is a $D$-fold
branched covering $g$ satisfying Theorem~\ref{main} for the
indicated triangulations, with monodromy group $\sym_D$ and
$\lambda_g(y_i)=\lambda_i$ for each $i$. Moreover,
$A=C=g^{-1}(\Sigma)=\{a\}\times N$, so equality holds in
\eqref{product:lower} for $K=C$ in every degree $0\le j\le d$.

\textup{(i)} Keep $\Sigma$ unsubdivided. Fix a balanced PL
triangulation of $N$ with $t$ facets, let $m(v)$ count those
containing $v$, and put $D=4t$. For this triangulation on $C$,
the minimum of $I(g)$ is
\[
         \min_g I(g)=\max\bigl(\{4\max_v m(v)\}
                          \cup\{\lambda_{i,j}:i,j\}\bigr).
\]
Varying the source triangulation realizes every sufficiently large
multiple of eight.
For $N=\Sp^d$ the sphere triangulations constructed at the two
smallest degrees minimize $I(g)$ among all source triangulations
with $\Sigma$ unsubdivided, for each prescribed family of partitions.

\textup{(ii)} For $N=\Sp^d$ allow subdivisions of $\Sigma$. For
every $D=8m$, $m\ge1$, one has
\[
         \min_g I(g)=\max\bigl(\{8\}\cup\{\lambda_{i,j}:i,j\}\bigr).
\]
The minimum is attained with the same target subdivision $T_d$ for
all $m$ and all prescribed partitions.
\end{corollary}

\begin{proof}
Apply Theorem~\ref{profiles} at fixed degree to a product
covering $f_0$ of Theorem~\ref{product:degrees}. This preserves
\eqref{product:fiber}. Since $I(f_0)\ge8$, \eqref{maxindex}
gives the maximum of $I(f_0)$ and all the prescribed parts.

\emph{(i)} For $\Sigma$ unsubdivided the product covering attains
the bound $4\max_v m(v)$ of \eqref{incidence}. Facet replacements
give all sufficiently large multiples of eight. For $N=\Sp^d$,
Theorem~\ref{product:degrees}\textup{(ii)} gives optimality among
all source triangulations at the two least degrees. Taking the
maximum with the prescribed parts preserves optimality.

\emph{(ii)} Lemma~\ref{product:ridge} gives $I(g)\ge8$ for
every subdivision. The product covering over
$T_d$ attains eight for all $m$. Now apply \eqref{maxindex}.
\end{proof}

\Needspace{10\baselineskip}

\section*{Acknowledgments}

During the preparation of this manuscript, the authors used ChatGPT 6 (OpenAI) to assist in checking the mathematical proofs and improving the language and clarity of the exposition. The authors critically reviewed all AI-generated suggestions and independently checked the mathematical arguments. The authors take full responsibility for the correctness of the mathematical results and the accuracy and integrity of the final manuscript.

\Needspace{10\baselineskip}
\begingroup
\linespread{1}\small
\pdfbookmark[1]{References}{map.5400}%

\endgroup
\end{document}